\documentclass[11pt]{amsart}
\usepackage[utf8]{inputenc}
\usepackage[T1]{fontenc}
\usepackage{amsmath, palatino, mathpazo, amsfonts, amssymb, mathtools}
\usepackage[mathscr]{eucal}
\usepackage[all]{xy}
\usepackage{datetime}
\usepackage{amsthm}
\usepackage{comment}
\usepackage{multicol}
\usepackage{graphicx}
\usepackage{xcolor}
\usepackage{tikz}
\usepackage{tikz-cd}
\usepackage{subcaption}
\usepackage{enumitem}
\usetikzlibrary{calc}
 \usepackage{todonotes}
\usepackage[hidelinks,backref=page]{hyperref}

\usetikzlibrary{decorations.markings, arrows.meta, calc}
\usepackage{marginnote}

\usepackage[font=footnotesize]{caption}

\newtheorem{theorem}{Theorem}[section]
\newtheorem{lemma}[theorem]{Lemma}
\newtheorem{proposition}[theorem]{Proposition}
\newtheorem{corollary}[theorem]{Corollary}

\theoremstyle{remark}
\newtheorem{conjecture}[theorem]{Conjecture}
\newtheorem{remark}[theorem]{Remark}
\newtheorem{example}[theorem]{Example}
\newtheorem{definition}[theorem]{Definition}

\numberwithin{equation}{section}

\newcommand{\p}{\partial}

\renewcommand{\Im}{\operatorname{Im}}

\title[Moduli of unitary integral Lam\'e equations]{Hemisphere rigidity and moduli of \\unitary integral Lam\'e equations}

\author{You-Cheng Chou}
\address{June E Huh Center for Mathematical Challenge}
\email{bensonchou72@gmail.com, bensonchou@kias.re.kr}

\author{Chin-Lung Wang}
\address{Taida Institute for Mathematical Sciences (TIMS), Department of Mathematics, National Taiwan University}
\email{dragon@math.ntu.edu.tw}

\author{Po-Sheng Wu}
\address{Institute of Mathematics, Academia Sinica}
\email{pshwu@as.edu.tw}

\date{\today}
\begin{document}
\begin{abstract}
We give a complete description of Lam\'e equations of order $n \in \mathbb{N}$ with \emph{unitary monodromy}, hence settling the corresponding classification problem on spherical structures on one-punctured tori.  

We distinguish the solution families by their \emph{hemisphere attachments}. For each attachment, we prove that the modulus map is globally injective on the corresponding \emph{monodromy triangle} and extends homeomorphically to its \emph{polar compactification}. We give a geometric description of the boundary of each branch image (\emph{moduli triangle}) in terms of three \emph{Lin--Wang curves}. 
We determine their rational horizontal limits at the cusps, any two of which recover the attachment for fixed $n$. The multiplicity on a fixed torus is thus given by the number of overlapping moduli triangles. Our plots of these overlaps support the conjecture that, for $n\geq2$, the sharp upper bound is $2+\lfloor(n-1)/2\rfloor$.

The technical heart of the paper is \emph{hemisphere rigidity}, which yields local injectivity for the more general class of integral Treibich--Verdier equations with nontrivial unitary projective monodromy.
\end{abstract}
\maketitle

\tableofcontents
\section{Introduction}

\subsection{Overview} Which complex tori admit a metric of curvature one with a single conical
singularity of angle $2\pi m$ with $m \in \Bbb N$? For even $m$, every torus admits precisely $m/2$ such metrics, counted with multiplicity, by a classical result of Brioschi, Halphen and Crawford from the late nineteenth century (cf.~\cite[Theorem~0.4.1]{CLW15}). For odd $m=2n+1$, the problem is more subtle and moduli dependent. 

For $n=1$, Lin and Wang \cite[Theorems~1.1--1.3]{LW10} showed that the Green function of a flat torus has either three or five critical points. Such a metric exists precisely when there is a pair $\pm p$ in addition to the three half-periods. In this case the prescribed curvature equation (the mean field equation)
\[
   -\Delta_0 u+e^u=8\pi n\,\delta_0, \qquad \Delta_0 = -4 \partial_z \partial_{\bar{z}} = -(\p_x^2 + \p_y^2)
\]
with $n=1$ has a unique solution up to scaling of the developing map. See \cite[Figure~1]{LW10} for a sketch of $\mathcal M_1=\Omega_3\cup\Omega_5$ and the boundary walls, where $\Omega_j$ denotes the locus of tori with $j$ critical points.

For $n\geq2$, several solution families can occur on the same torus. To distinguish them, we divide the equator of a hemisphere into three labelled sides and attach further hemispheres along these sides. Doubling the resulting \emph{spherical triangle} by gluing two copies along corresponding sides gives a \emph{spherical torus with one conical singularity}. For each choice of attachment numbers, varying the three side lengths gives one \emph{Lam\'e branch}. We show that on each branch the conformal modulus determines the solution family uniquely, and we describe the boundary of the region swept out by the branch. The number of families on a given torus is then the number of these regions that contain its modulus, as Figure~1 illustrates.

\par\smallskip\noindent\begin{minipage}{\linewidth}
\centering
\includegraphics[width=.9\linewidth]{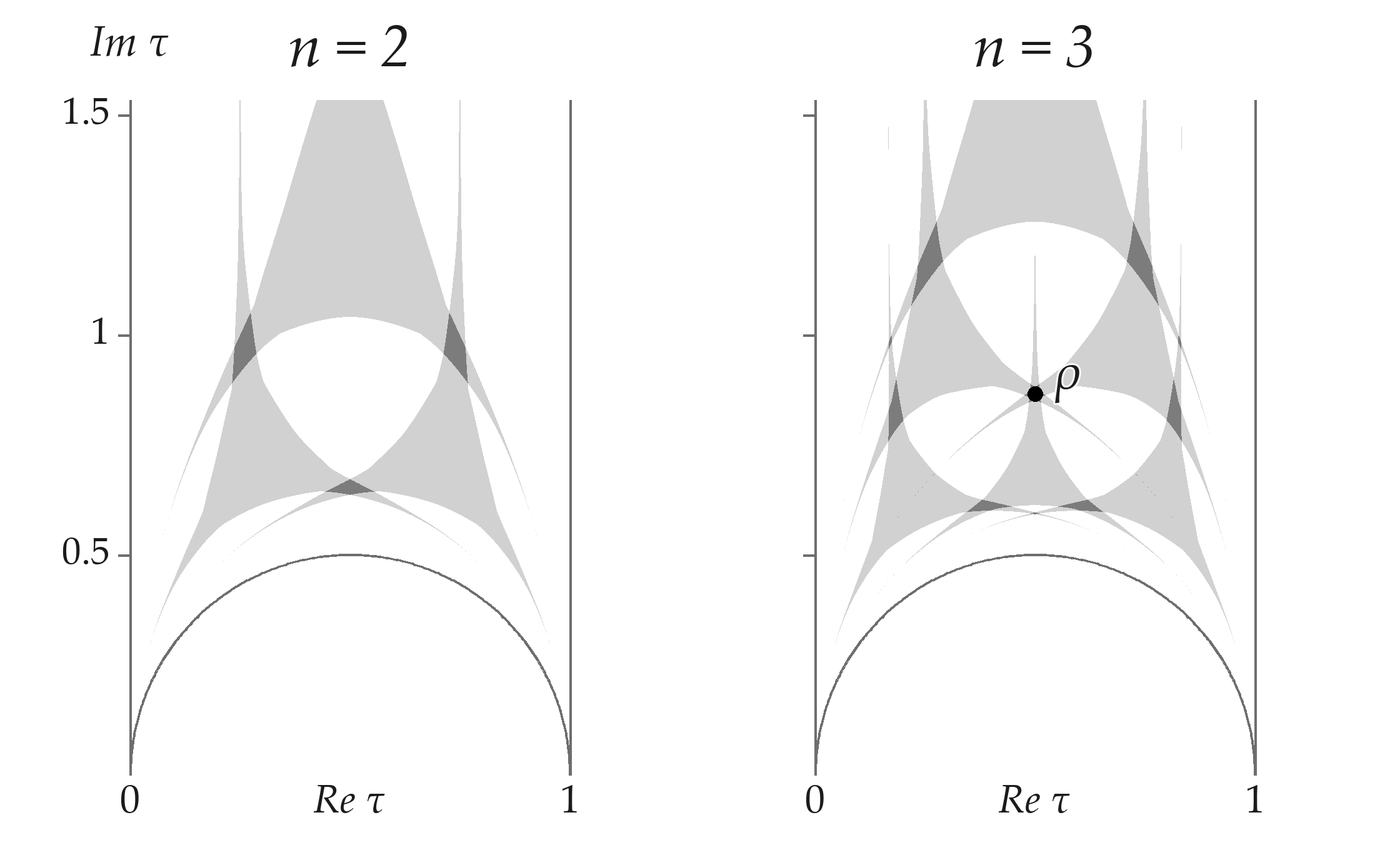}
\captionof{figure}{Branch images (the \emph{moduli triangles} of \S\ref{subsec:intro_main_results}) in a fundamental domain for $\Gamma_0(2)$, shaded by the number of solution families. For $n=3$, the torus of modulus $\rho=\tfrac12(1+\sqrt3\,i)$ has three solution families.}
\label{fig:opening_branch_regions}
\end{minipage}\par\medskip

For a general cone angle $2\pi(2\nu+1)$, $\nu>0$, the mean field equation becomes $-\Delta_0 u+e^u=8\pi\nu\,\delta_0$. For $\nu\notin\mathbb N$, Chen and Lin \cite[Theorem~1.1]{CL15} computed its Leray--Schauder degree to be $\lfloor\nu\rfloor+1$. Thus the degree jumps by one at each positive integer. Solutions may bifurcate as $\nu$ varies and blow up as $\nu\to n\in\mathbb N$. Our description of the branches at $\nu=n$ provides \emph{wall-crossing data} for the study of the nonintegral case.

\subsection{Statements of main results}\label{subsec:intro_main_results}

Let $E_\tau=\mathbb C/(\mathbb Z+\tau\mathbb Z)$ with $\tau$ in the upper half-plane $\mathbb H$. For an integer $n\geq1$, the classical Lam\'e equation is
\[
   y''(z)=\bigl(n(n+1)\wp(z;\tau)+B\bigr)y(z).
\]
Here $\wp$ is the Weierstrass function of the lattice and $B\in\mathbb C$ is the accessory parameter. The monodromy is \emph{unitary} if a common eigenbasis $y_1,y_2$ puts both period matrices in $\mathrm{SU}(2)$. For fixed $\tau$, such values of $B$ correspond bijectively to the solution families in \S1.1 \cite[\S0.2]{CLW15}. Each family consists of the pullbacks of the round metric by $rf$, where $f=y_1/y_2$ and $r>0$.

For the hemisphere attachments and doubling in \S1.1 we follow Chou--Wang--Wu \cite{CWW25}. Their construction uses the decomposition of spherical tori into balanced triangles by Eremenko, Mondello and Panov \cite{EMP23}. The basic lengths $\ell_i>0$ satisfy $\sum_i\ell_i=2\pi$ and the attachment numbers $a,b,c\in\mathbb Z_{\geq0}$ satisfy $a+b+c=n-1$. With the positively oriented homology basis given by the side labels, the spherical torus determines a unique pair $(\tau,B)$ (\S\ref{sec:attachments}).

Fix $(a,b,c)$ and vary the basic lengths. Let the periods $1,\tau$ act on $y_1$ by $e^{-2\pi i s},e^{2\pi i t}$, respectively. The real \emph{monodromy parameters} $(t,s)$ are defined up to integral translations and a simultaneous change of sign. With the choices in \S\ref{subsec:character_triangles}, the length triples correspond bijectively to the points of an open \emph{monodromy triangle} $\triangle_\kappa$, where $\kappa=\kappa(a,b,c)$. Different attachments can give the same triangle. Write $\Omega_{(a,b,c)}\subset\mathbb H$ for the image of this branch.

\begin{theorem}[Branchwise global injectivity, Theorem~\ref{thm:branchwise_global_injectivity}]\label{thm:branchwise_global_injectivity_intro}\label{cor:branchwise_global_injectivity}
For each of the $\binom{n+1}{2}$ ordered attachment labels $(a,b,c)$, the modulus map
\[
   \tau_{(a,b,c)}\colon\triangle_\kappa\longrightarrow\Omega_{(a,b,c)}
\]
is a real-analytic diffeomorphism.
\end{theorem}

Lin showed that the Leray-Schauder degree of each branch has absolute value one \cite[(5.10) and Lemma~5.10]{Lin26}. By Theorem~\ref{thm:Jacobian_nonvanishing}, the Jacobian never vanishes, so the local degrees on a branch have the same sign. Thus a generic modulus in the image has one preimage, and local invertibility gives uniqueness throughout the image (\S\ref{subsec:branchwise_global_injectivity}).

The regions $\Omega_{(a,b,c)}$ lie in the interior of a fundamental domain for $\Gamma_0(2)$,
\[
   \mathcal F_0=\{\tau\in\mathbb H:0<{\rm Re}\,\tau<1,\ |\tau-\tfrac12|>\tfrac12\}.
\]
We take closures in $\mathcal F_0^*=\mathcal F_0\cup\{0,1,\infty\}$, keeping the three cusps distinct.

As $(t,s)$ approaches an open side of $\triangle_\kappa$, one basic length shrinks and $\tau$ tends to a cusp. At a vertex, two lengths shrink. A positive finite limit of their ratio determines a flat triangle whose filled double is the limiting torus. Varying the ratio traces the \emph{Lin--Wang curve} of that vertex (Definition~\ref{def:attachment_lin_wang_curves}).

To record the limiting ratio, we replace each vertex by its closed interval of inward directions. Collapsing each original closed side to a point gives the \emph{polar compactification} $\widehat{\triangle}_\kappa$ (Figure~\ref{fig:lame_truncated_character}).

\begin{theorem}[Boundary extension, Theorem~\ref{thm:lin_wang_boundary} and Corollary~\ref{cor:branch_closure_homeomorphism}]\label{thm:lin_wang_boundary_intro}
For each attachment $(a,b,c)$, the modulus map extends to a homeomorphism
\[
   \widehat{\tau}_{(a,b,c)}\colon\widehat{\triangle}_\kappa\longrightarrow\overline{\Omega}_{(a,b,c)}.
\]
It maps each collapsed side to its labelled cusp and each open interval of directions onto the corresponding Lin--Wang curve.
\end{theorem}

We call $\Omega_{(a,b,c)}$ a \emph{moduli triangle}. Its vertices $0,1,\infty$ are fixed, but the horizontal limits of its sides depend on the attachment (Figure~\ref{fig:lame_overlap_even_odd}). We send $0$ and $1$ to $\infty$ by $1-1/\tau$ and $1/(1-\tau)$, respectively.

\begin{theorem}[Branchwise cusp limits, Theorem~\ref{thm:marked_boundary_cusp_limits}]\label{thm:lin_wang_asymptotics}
Fix $(a,b,c)$. At each cusp the two incident Lin--Wang curves have the same horizontal limit, given by
\[
\begin{aligned}
   \lim_{\tau\to\infty}{\rm Re}\,\tau
   &=\frac{2c+1}{2(b+c+1)},\\
   \lim_{\tau\to0}{\rm Re}\left(1-\frac1\tau\right)
   &=\frac{2a+1}{2(c+a+1)},\\
   \lim_{\tau\to1}{\rm Re}\left(\frac1{1-\tau}\right)
   &=\frac{2b+1}{2(a+b+1)}.
\end{aligned}
\]
\end{theorem}

\par\smallskip\noindent\begin{minipage}{\linewidth}
\centering
\includegraphics[width=.86\linewidth]{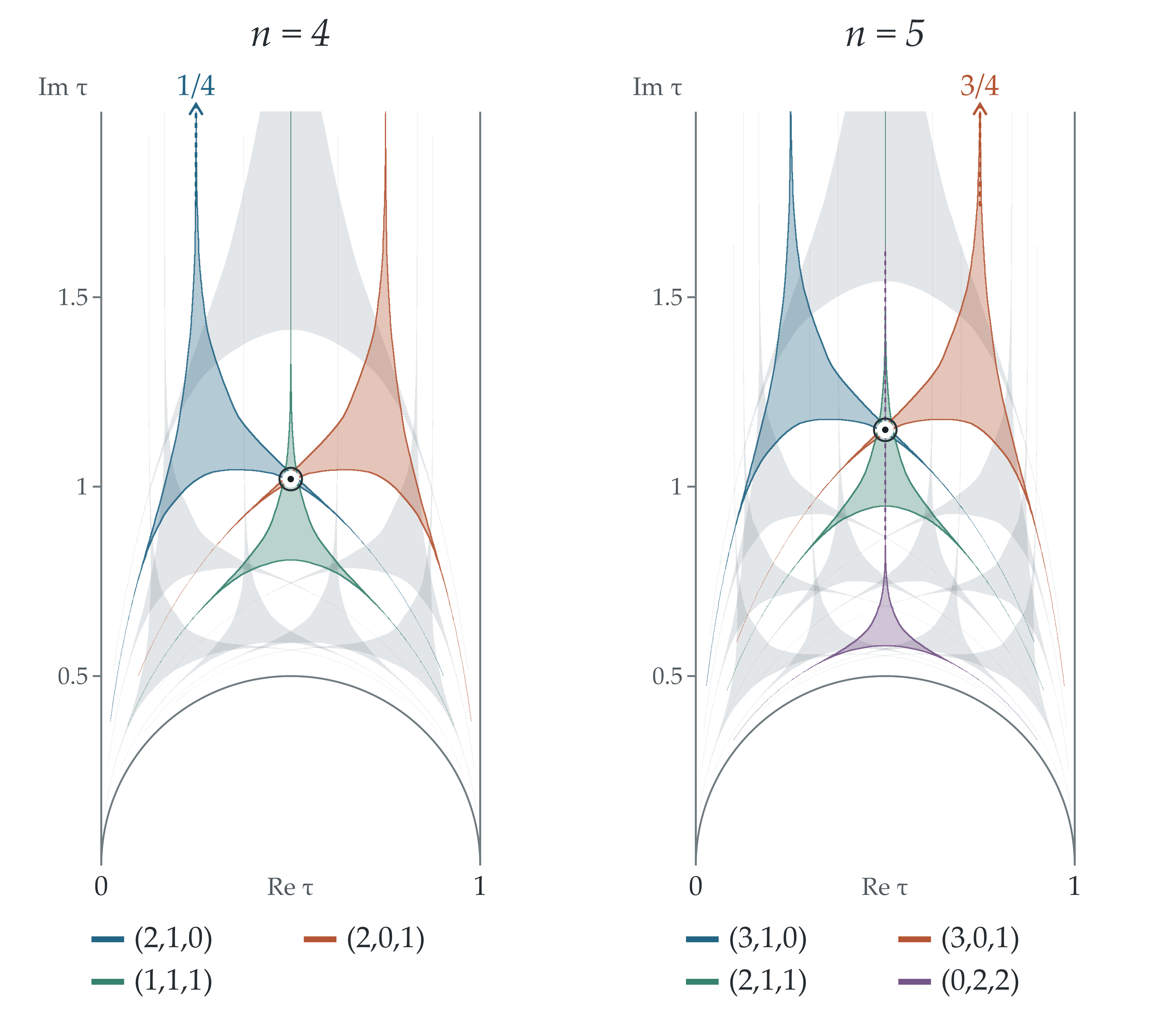}
\captionof{figure}{Moduli triangles in the fundamental domain for $\Gamma_0(2)$. The keys give the labels of the regions containing each dot. The other regions are gray. The arrows mark the horizontal limits at $\infty$ of the blue branch $(2,1,0)$ on the left and the orange branch $(3,0,1)$ on the right.}\label{fig:lame_overlap_even_odd}
\end{minipage}\par\smallskip

Any two limits in Theorem~\ref{thm:lin_wang_asymptotics} determine the attachment. Indeed, they determine the ratio $(2a+1):(2b+1):(2c+1)$, and the three entries sum to $2n+1$.

By Theorem~\ref{thm:branchwise_global_injectivity_intro}, each moduli triangle containing $\tau$ contributes exactly one solution family. How many such triangles can overlap?

\begin{conjecture}[Maximum number of solution families]\label{conj:maximal_solution_count}
Let $M_n$ be the maximum, over $\tau\in\mathcal F_0$, of the number of accessory parameters $B$ for which the Lam\'e equation on $E_\tau$ has unitary monodromy. For every $n\geq2$,
\[
    M_n=2+\left\lfloor\frac{n-1}{2}\right\rfloor
    =\begin{cases}
        \lfloor n/2\rfloor+2, & n\ \text{odd},\\
        \lfloor n/2\rfloor+1, & n\ \text{even}.
    \end{cases}
\]
\end{conjecture}

Chen and Lin proved $M_n\leq n$, with equality for $n=2,3$ \cite[Corollary~1.3 and Remark~1.2(3)]{CL26}. For $n=4,\ldots,8$, the dots in Figures~\ref{fig:lame_overlap_even_odd} and~\ref{fig:lame_solution_multiplicity} lie in $3,4,4,5,5$ moduli triangles, respectively. These counts give strong numerical evidence for the conjecture (see \S\ref{subsec:maximal_solution_count}).

\begin{remark}
The Lin--Wang curves first arose in the study of degenerate trivial critical points of the multiple Green function \cite{LW20}. Eremenko, Gabrielov, Mondello and Panov \cite{EGMP22} gave the curves their name and characterized them in terms of Abelian differentials with collinear periods.

Around 2012, the second named author plotted these curves for $n=2,3,4$. The plots for $n=2,3$ were first presented publicly at ICCM 2017 \cite{Wang21}. The shaded moduli triangles were introduced in the third named author's 2021 master's thesis \cite{Wu22}.
\end{remark}

\subsection{Hemisphere rigidity and local injectivity}\label{subsec:intro_hemisphere_rigidity}
The key to local injectivity in Theorem~\ref{thm:branchwise_global_injectivity_intro} is \emph{hemisphere rigidity}. Our argument applies to integral Treibich--Verdier equations~\eqref{eqn:TV} with potential
\[
    \sum_{i=0}^3 n_i(n_i+1)\wp(z-p_i;\tau)+B,\qquad 0\neq\mathbf n=(n_0,\ldots,n_3)\in\mathbb Z_{\geq0}^4,
\]
where the $p_i$'s are $0,1/2,\tau/2,(1+\tau)/2$ in that order. We recover the classical Lam\'e equation when $\mathbf n=(n,0,0,0)$. 

Assume the projective monodromy is nontrivial and unitary. Choose a common eigenbasis with $y_2(z)=y_1(-z)$ as in Lemma~\ref{lem:reflected_eigenfunctions}. The periods act on $f=y_1/y_2$ by rotations of $\mathbb P^1\simeq\mathbb S^2$ fixing the vertical axis. Thus the pullback $g_f$ of the round metric descends to $E_\tau$. Of the three spherical coordinates, only the height $\phi_3=(|f|^2-1)/(|f|^2+1)$ descends to the torus, giving a $2$-eigenfunction of $g_f$ (\S\ref{subsec:eigenvalue_problem}).

\begin{theorem}[Hemisphere rigidity, \S\ref{subsec:hemisphere_energy}]\label{thm:hemisphere_rigidity}
For an integral Treibich--Verdier equation~\eqref{eqn:TV} with nontrivial unitary projective monodromy, the real eigenspace of the Friedrichs Laplacian of $g_f$ at eigenvalue $2$ is $\mathbb R\phi_3$.
\end{theorem}

The inverse image of the equator cuts $E_\tau$ into open round hemispheres. For a $2$-eigenfunction $u$, the integrals of $|\nabla_{g_f} u|_{g_f}^2-2u^2$ over these hemispheres are nonnegative by Lemma~\ref{lem:hemisphere_energy_rigidity} and sum to zero. Equality forces $u$ to be a linear combination of spherical coordinates on each hemisphere. Thus the associated quadratic differential vanishes, so $u\in\mathbb R\phi_3$ by Lemma~\ref{lem:jacobi_quadratic_differential}.

\begin{theorem}[Local injectivity, \S\ref{subsec:hemisphere_energy}]\label{thm:Jacobian_nonvanishing}
Under the assumptions of Theorem~\ref{thm:hemisphere_rigidity}, the modulus map $(t,s)\mapsto\tau(t,s)$ on each local branch in real monodromy parameters satisfies
\[
    J_{\mathbf n}(t,s):=\det\frac{\partial({\rm Re}\,\tau,{\rm Im}\,\tau)}{\partial(t,s)}\neq0.
\]
\end{theorem}

The starting point is a \emph{period interpretation of the Jacobian}. Let $I_j=\int_{\gamma_j}\Phi\,dz$ be the periods of $\Phi=y_1y_2$ and $W$ the Wronskian of $y_1,y_2$. Using the Kawai--Goldman formula $d\tau\wedge dB=8\pi^2\,dt\wedge ds$ (Lemma~\ref{p:KG-form}), we obtain the variation of $\tau$ for complex $(t,s)$ and hence the Jacobian for real $(t,s)$ (Lemma~\ref{lem:period_variation} and Corollary~\ref{cor:jacobian_period_formula}),
\[
    d\tau=\frac{4\pi i}{W}(I_1\,dt+I_2\,ds),\qquad J_{\mathbf n}=\frac{16\pi^2}{|W|^2}{\rm Im}\!\left(\overline{I_1}I_2\right).
\]

Thus $J_{\mathbf n}$ vanishes precisely when the two periods are collinear. Using the eigenfunction criterion of Karpukhin and Zhu \cite[Theorem~3.6]{KZ22}, we show in Proposition~\ref{prop:even_eigenfunction_jacobian} that collinearity would give a nonzero \emph{even} $2$-eigenfunction. This contradicts Theorem~\ref{thm:hemisphere_rigidity}, since $f(-z)=1/f(z)$ makes $\phi_3$ odd.

\medskip
\noindent\textit{AI disclosure.}\enspace
The first named author used GPT Pro in the summer of 2026. It suggested the period interpretation of the Jacobian for \emph{Lam\'e equation} for $n=2$ with an ad hoc proof (Example \ref{e:n=2}), and the use of Karpukhin and Zhu's eigenfunction criterion to prove local injectivity for $n = 2$. The extension to \emph{any Treibich--Verdier equations} is due to the authors, done in August.

During finalization of the paper, GPT Pro pointed the authors to Chen--Lin \cite{CL26} for another proof of local injectivity in the classical Lam\'e case, though not explicitly stated there. They used \emph{finite part integrals} to prove $J_n(t,s) < 0$. Our proof uses \emph{energy inequality on each hemisphere}, which also applies when some half periods are singular.   

\par\medskip

\section{Monodromy and periods of Treibich-Verdier equations}\label{sec:monodromy}

\subsection{Spectral curve and monodromy}
Let
\[
    \mathbb H=\{\tau\in\mathbb C:\Im\tau>0\},\qquad
    \Lambda_\tau=\mathbb Z+\tau\mathbb Z,\qquad
    E_\tau=\mathbb C/\Lambda_\tau.
\]
Put $(\omega_0,\omega_1,\omega_2,\omega_3)=(0,1,\tau,1+\tau)$ and $p_i=\omega_i/2$ in $E_\tau$. 

We suppress the lattice from the notation for the Weierstrass functions $\wp,\zeta$ when $\tau$ is fixed. Write 
\[
    \eta_j=\zeta(z+\omega_j)-\zeta(z)=2\zeta(\omega_j/2),\qquad j=1,2.
\]
Primes denote derivatives in $z$. For $z=x+iy$, we use
\[
    \partial_z=\tfrac12(\partial_x-i\partial_y),\qquad
    \partial_{\bar z}=\tfrac12(\partial_x+i\partial_y),\qquad
    \partial u=u_z\,dz.
\]

For a nonzero vector $\mathbf n=(n_0,n_1,n_2,n_3)\in\mathbb Z_{\geq0}^4$ and an accessory parameter $B\in\mathbb C$, consider the Treibich--Verdier equation
\begin{equation}\label{eqn:TV}
    y''(z)=I_{\mathbf n}(z;B,\tau)y(z),\qquad
    I_{\mathbf n}(z;B,\tau)=\sum_{i=0}^3 n_i(n_i+1)\wp(z-p_i)+B.
\end{equation}
For $\mathbf n=(n,0,0,0)$ this is the classical Lam\'e equation
\begin{equation}\label{eqn:Lame}
    \frac{d^2y}{dz^2}=\bigl(n(n+1)\wp(z)+B\bigr)y(z).
\end{equation}

Choose a regular base point with lift $z_0\in\mathbb C$. For $j=1,2$, let $\gamma_j$ be a based period loop whose chosen lift joins $z_0$ to $z_0+\omega_j$ and avoids the singularities. We use the same symbols for the corresponding homology cycles when integrating elliptic differentials. In a solution basis $y_1,y_2$, the monodromy matrix $M_j$ acts on the column $(y_1,y_2)^T$ by analytic continuation along $\gamma_j$. For any solutions $a,b$, the Wronskian $W(a,b)=a'b-ab'$ is constant, since its derivative is $a''b-ab''=0$. In particular, $M_j\in\mathrm{SL}_2(\mathbb C)$.

At $p_i$ the local exponents are $-n_i$ and $n_i+1$. As in the Lam\'e case, the Frobenius method gives two linearly independent meromorphic solutions without logarithmic terms. Thus the local monodromies are trivial, and $M_1,M_2$ commute since $\pi_1(E_\tau)=\mathbb Z^2$ is abelian.

We call the monodromy \emph{completely reducible} if these matrices are simultaneously diagonalizable, and \emph{unitary} if, in addition, all their eigenvalues have absolute value one.

We follow the classical symmetric-product construction for the Lam\'e equation as presented by Whittaker and Watson \cite[\S23.7]{WW27}. The same argument applies to the Treibich--Verdier equation \eqref{eqn:TV}.
The product $\Phi=y_1y_2$ of two solutions of \eqref{eqn:TV} satisfies the symmetric-product equation
\[
    \Phi'''-4I_{\mathbf n}\Phi'-2I_{\mathbf n}'\Phi=0.
\]
Fix an even elliptic solution $\Phi_{\mathbf n}(z;B,\tau)$ that is polynomial in $B$ and not identically zero in $z$ for any $B$ \cite[Proposition~3.5]{Tak03}. The spectral curve $\Gamma_{\mathbf n}(\tau)$ is given by
\[
    W^2=Q_{\mathbf n}(B,\tau),\qquad
    Q_{\mathbf n}=(\Phi_{\mathbf n}')^2-2\Phi_{\mathbf n}\Phi_{\mathbf n}''+4I_{\mathbf n}\Phi_{\mathbf n}^2.
\]
This expression is independent of $z$ and equals $W(y_1,y_2)^2$ when $\Phi_{\mathbf n}=y_1y_2$.

For the Lam\'e case, write $Q_n=Q_{(n,0,0,0)}$. For the spectral polynomial and the monodromy dichotomy below, see \cite[\S7, especially Theorem~7.3 and Remark~7.3.3]{CLW15}.

\begin{lemma}[Monodromy and choice of eigenfunctions]\label{lem:reflected_eigenfunctions}
The period matrices $M_1,M_2$ of \eqref{eqn:TV} cannot both be scalar. The two possibilities are as follows.
\begin{enumerate}[label=\textup{(\roman*)}]
\item If $Q_{\mathbf n}\neq0$, one can choose a common monodromy eigenbasis $y_1,y_2$ with
\[
    y_1(z)=y_2(-z),\qquad y_1y_2=\Phi_{\mathbf n}.
\]
The constant Wronskian $W=y_1'y_2-y_1y_2'$ then satisfies $W^2=Q_{\mathbf n}$.
\item If $Q_{\mathbf n}=0$, the monodromy has a unique common eigenline, spanned by a solution $v$ with $v^2=\Phi_{\mathbf n}$. Its monodromy factors are signs, and the monodromy is not completely reducible.
\end{enumerate}
\end{lemma}
\begin{proof}
\emph{Claim. The two period matrices cannot both be scalar.} Let $R$ denote reflection on the solution space, $(Ry)(z)=y(-z)$. For any solution basis $a,b$, the chain rule and the constancy of the Wronskian give
\[
    W(Ra,Rb)(z)=-\begin{vmatrix} a(-z)&b(-z)\\-a'(-z)&-b'(-z) \end{vmatrix}=-W(a,b)(-z)=-W(a,b)(z).
\]
Since $W(Ra,Rb)=(\det R)W(a,b)$, we have $\det R=-1$. Together with $R^2=I$, this allows us to choose a basis consisting of an even solution $a$ and an odd solution $b$.

Suppose now that both period matrices are scalar. Since they have determinant one, every solution has the same monodromy factors $\varepsilon_j\in\{1,-1\}$. Thus $ab$ is an odd elliptic function. At each half-period $p_i$,
\[
    (ab)(p_i-z)=(ab)(-p_i-z)=-(ab)(p_i+z).
\]
By the local exponents, the possible orders of $ab$ at $p_i$ are
\[
    -2n_i,\qquad 1,\qquad 2n_i+2.
\]
Only the second is odd. Hence $ab$ is a holomorphic elliptic function with a simple zero at each $p_i$, a contradiction.

\emph{The product used in both cases.} The products $a^2,ab,b^2$ form a basis of the solution space of the third-order equation. Since $\Phi_{\mathbf n}$ is even, we may write
\[
    \Phi_{\mathbf n}=\alpha^2a^2-\beta^2b^2,\qquad \alpha,\beta\in\mathbb C.
\]
Put
\[
    y_1=\alpha a+\beta b,\qquad y_2=\alpha a-\beta b.
\]
Then $y_1(z)=y_2(-z)$ and
\[
    y_1y_2=\Phi_{\mathbf n},\qquad W(y_1,y_2)^2=Q_{\mathbf n}(B,\tau).
\]

\emph{The case $Q_{\mathbf n}\neq0$.} The Wronskian is nonzero, so $y_1,y_2$ are linearly independent. Moreover,
\[
    \frac{y_1'}{y_1}=\frac{\Phi_{\mathbf n}'+W}{2\Phi_{\mathbf n}},\qquad
    \frac{y_2'}{y_2}=\frac{\Phi_{\mathbf n}'-W}{2\Phi_{\mathbf n}}.
\]
Both logarithmic derivatives are elliptic. Hence $y_1,y_2$ are common monodromy eigenfunctions, proving (i).

\emph{The case $Q_{\mathbf n}=0$.} The Wronskian vanishes, so $y_2=cy_1$ for some $c\neq0$. Taking $v=\sqrt{c}\,y_1$ gives $v^2=\Phi_{\mathbf n}$. Since $v^2$ is elliptic, each monodromy factor of $v$ is a sign. Since $\det M_j=1$, both eigenvalues of $M_j$ are the same sign. A second common eigenline would therefore force both matrices to be scalar, a contradiction. This proves (ii).
\end{proof}

Throughout the paper, whenever $Q_{\mathbf n}\neq0$, we choose an ordered common eigenbasis as in Lemma~\ref{lem:reflected_eigenfunctions} with
\[
    y_1(z)=y_2(-z),\qquad y_1y_2=\Phi_{\mathbf n}.
\]
At a spectral root $B_0$, we choose a solution $v$ with $v^2=\Phi_{\mathbf n}(\,\cdot\,;B_0,\tau)$. In the classical case, a nonzero solution of \eqref{eqn:Lame} whose square is elliptic is called a \emph{Lam\'e function}.

Suppose $Q_{\mathbf n}\neq0$. By Lemma~\ref{lem:reflected_eigenfunctions}, at least one period matrix has distinct eigenvalues, so the two eigenlines vary locally holomorphically in $(\tau,B)$. For fixed $\tau$, we may choose the above basis holomorphically in $B$ by taking a local square root. The quotient $y_1/y_2$ is independent of the common scale. In this basis the period matrices are
\[
    M_1 = \begin{pmatrix}
        e^{-2\pi i s} & 0 \\
        0 & e^{2\pi i s}
    \end{pmatrix}, \qquad M_2 = \begin{pmatrix}
        e^{2\pi i t} & 0 \\
        0 & e^{-2\pi i t}
    \end{pmatrix},
\]
where the monodromy parameters $(t,s)\in\mathbb C^2$ are determined modulo $\mathbb Z^2$ for the chosen ordering. Exchanging the eigenlines sends $(t,s)$ to $(-t,-s)$. If both $t$ and $s$ were half-integers, these diagonal matrices would both be scalar signs, contrary to Lemma~\ref{lem:reflected_eigenfunctions}. Thus $(t,s)\notin\tfrac12\mathbb Z^2$. We call $\rho\colon(\tau,B)\mapsto(t,s)$ the local monodromy map. The monodromy is unitary if and only if $(t,s)\in\mathbb R^2$.

The study of symplectic structures on moduli spaces of flat connections was pioneered by Atiyah and Bott and further developed by Goldman for representation spaces of surface groups \cite{Goldman84}. Kawai related the canonical symplectic form on the space of projective connections to Goldman's form via the monodromy map \cite{Kawai96,Kawai03}. Kawai's argument applies to our setting as well. Since the formula for abelian monodromy is not explicitly stated in his theorems, we include the proof for completeness.

\begin{lemma}\label{p:KG-form}
For Treibich--Verdier equations with $Q_{\mathbf n}\neq0$, the monodromy map pulls back Goldman's $2$-form in $(t,s)$ to the Kawai--Goldman $2$-form in $(\tau,B)$. More precisely, we have
\begin{equation}\label{eqn:tv_symplectic_law}
    d\tau\wedge dB=8\pi^2\,dt\wedge ds.
\end{equation}
\end{lemma}
\begin{proof}
We compute Goldman's form $\omega_G$ on both sides of the monodromy map using the trace pairing $(X,Y)\mapsto\operatorname{tr}(XY)$ \cite[\S1]{Goldman84}.

\emph{On the equation side,} write $z=x_1+\tau x_2$ on the unit square. The first-order system for $(y,y')^T$ has matrix one-form $\mathcal A=L\,dz$, where
\[
    L=\begin{pmatrix}0&1\\ I_{\mathbf n}&0\end{pmatrix},\qquad
    E=\partial_B L=\begin{pmatrix}0&0\\1&0\end{pmatrix}.
\]
At fixed $(x_1,x_2)$ its variations are $\partial_B\mathcal A=E\,dz$ and $\partial_\tau\mathcal A=(\partial_\tau I_{\mathbf n})E\,dz+L\,dx_2$. Since $\operatorname{tr}(EL)=1$, the trace pairing gives
\[
    \int_{[0,1]^2}\operatorname{tr}(\partial_B\mathcal A\wedge\partial_\tau\mathcal A)
    =\int_{[0,1]^2}dz\wedge dx_2
    =\int_{[0,1]^2}dx_1\wedge dx_2=1.
\]

We check that the apparent poles give no boundary term in this integral. At $p_i$, put $w=z-p_i$ and choose local Frobenius solutions $g,h$ of orders $-n_i,n_i+1$, with leading coefficients one.

Since $\partial_\tau w={\rm Im}\,w/{\rm Im}\,\tau=O(|w|)$, the derivatives $\partial_\tau g,\partial_\tau h$ satisfy the same order bounds. Let $Y$ have columns $(g,g')^T,(h,h')^T$ and set $T=(\partial_\tau Y)Y^{-1}$. Differentiating $dY=\mathcal A Y$ with respect to $\tau$ gives $\partial_\tau\mathcal A=dT-[\mathcal A,T]$, so $T$ is a local primitive for this variation. Its upper right entry is
\[
    T_{12}=\frac{g\,\partial_\tau h-h\,\partial_\tau g}{\det Y}=O(|w|),
\]
since $\det Y$ is a nonzero constant. Cutting off this primitive near $p_i$ gives, by Stokes' theorem, a boundary integral of $\operatorname{tr}(T\,\partial_B\mathcal A)=T_{12}\,dw$, which tends to zero. Thus the pullback of Goldman's form is $dB\wedge d\tau$.

\emph{On the monodromy side,} since $Q_{\mathbf n}\neq0$, we use the common eigenbasis $y_1,y_2$ of Lemma~\ref{lem:reflected_eigenfunctions}. The ordered period cycles have intersection number $+1$, so Goldman's form is
\[
    \omega_G=\operatorname{tr}\bigl(M_1^{-1}dM_1\wedge M_2^{-1}dM_2\bigr)=2(-2\pi i\,ds)\wedge(2\pi i\,dt)=8\pi^2\,ds\wedge dt,
\]
which gives \eqref{eqn:tv_symplectic_law}.
\end{proof}

The nonzero complex Jacobian in \eqref{eqn:tv_symplectic_law} gives a local holomorphic inverse to the monodromy map,
\[
    (t,s)\longmapsto\bigl(\tau(t,s),B(t,s)\bigr).
\]
Its restriction to real $(t,s)$ is a \emph{local real monodromy branch}, with modulus map $(t,s)\mapsto\tau(t,s)$.

\subsection{Period variations and the Jacobian}\label{subsec:product_periods}

Throughout this subsection, we assume $Q_{\mathbf n}\neq0$ and work with the local holomorphic inverse above.

The elliptic differential $\Phi_{\mathbf n}\,dz$ has zero residues. Indeed, $\Phi_{\mathbf n}$ is even about every half-period and has no poles elsewhere. Its integrals depend only on the homology classes of the paths. Write
\[
    I_j:=\int_{\gamma_j}\Phi_{\mathbf n}(z)\,dz,\qquad j=1,2.
\]

\begin{lemma}[Variation of the modulus]\label{lem:period_variation}
For complex monodromy parameters $(t,s)$, we have
\[
    d\tau=\frac{4\pi i}{W}\left(I_1\,dt+I_2\,ds\right).
\]
\end{lemma}
\begin{proof}
At fixed $\tau$, let $\lambda_j$ be the monodromy factor of $y_1$ along $\gamma_j$. Set
\[
    \dot y_1:=\partial_B y_1,\qquad G:=W(\dot y_1,y_2)=\dot y_1'y_2-\dot y_1y_2'.
\]
Differentiating \eqref{eqn:TV} gives $\dot y_1''=I_{\mathbf n}\dot y_1+y_1$. Hence
\[
    G'=\dot y_1''y_2-\dot y_1y_2''=y_1y_2=\Phi_{\mathbf n},
\]
so $G$ is a primitive of $\Phi_{\mathbf n}$.

Differentiate $y_1(z+\omega_j) = \lambda_j y_1(z)$ with respect to $B$ gives
\[
    \dot y_1(z+\omega_j)=\lambda_j\dot y_1(z)+(\partial_B\lambda_j)y_1(z).
\]
Since $y_2$ has the reciprocal monodromy factor, integration along $\gamma_j$ yields
\[
    I_j=G(z_0+\omega_j)-G(z_0)=W\,\frac{\partial_B\lambda_j}{\lambda_j}.
\]
Thus
\[
    I_1=-2\pi i\,s_BW,\qquad I_2=2\pi i\,t_BW.
\]
By the Kawai--Goldman symplectic formula \eqref{eqn:tv_symplectic_law}, the first row of the inverse Jacobian matrix is
\[
    (\tau_t,\tau_s)=8\pi^2(s_B,-t_B)=\frac{4\pi i}{W}(I_1,I_2),
\]
which gives the stated differential.
\end{proof}

\begin{definition}\label{def:modulus_jacobian}
On the real slice $(t,s)\in\mathbb R^2\setminus\tfrac12\mathbb Z^2$, define the Jacobian of the modulus map by
\[
    J_{\mathbf n}(t,s):=\det\frac{\partial({\rm Re}\,\tau,{\rm Im}\,\tau)}{\partial(t,s)}={\rm Im}(\overline{\tau_t}\tau_s).
\]
\end{definition}

Lemma~\ref{lem:period_variation} immediately gives the following corollary.

\begin{corollary}\label{cor:jacobian_period_formula}
For $(t,s)\in\mathbb R^2\setminus\tfrac12\mathbb Z^2$, we have
\[
    J_{\mathbf n}=\frac{16\pi^2}{|W|^2}{\rm Im}\!\left(\overline{I_1}I_2\right).
\]
\end{corollary}

\begin{example}[Lam\'e with $n=2$, suggested by GPT]\label{e:n=2}
Recall from \cite{LW17} the pre-modular form
\[
    Z_2=Z_2(t,s;\tau)=Z^3-3\wp(\sigma)Z-\wp'(\sigma),
\]
where $\sigma=t+s\tau$ and $Z=\zeta(\sigma;\tau)-t\eta_1(\tau)-s\eta_2(\tau)$ is the Hecke function.

In this case, the elliptic symmetric product is
\[
    \Phi=\wp^2-\tfrac13 B\wp+\tfrac19 B^2-\tfrac14 g_2.
\]
Since $\int_{\gamma_j}\wp\,dz=-\eta_j$ and $\int_{\gamma_j}\wp^2\,dz=\tfrac{g_2}{12}\omega_j$, we obtain
\[
    I_j=\frac19\left[\left(B^2-\frac32g_2\right)\omega_j+3B\eta_j\right],\qquad j=1,2.
\]
At $Z_2(t,s;\tau)=0$, using $B=3(Z^2-\wp(\sigma))$, direct differentiation gives
\[
    I_1=-\tfrac13\partial_t Z_2,\qquad I_2=-\tfrac13\partial_s Z_2.
\]
Implicit differentiation of $Z_2(t,s;\tau)=0$ then gives
\[
    J_2(t,s)=\frac{9}{|\partial_\tau Z_2|^2}{\rm Im}\!\left(\overline{I_1}I_2\right).
\]
Comparing with Lemma~\ref{lem:period_variation} also gives \(W=\tfrac{4\pi i}{3}\,\partial_\tau Z_2\).
\end{example}

It is unclear whether the above ad hoc derivation can be extended to Lam\'e equations with $n\geq3$. In particular, it would be interesting to extend the Wronskian identity to $n\geq3$.

\subsection{Developing maps and comparison of periods}\label{subsec:two_periods}

In the Lam\'e case, Lin and Wang \cite[\S3]{LW20} studied the periods of $dz/\Phi$ at a spectral root in their analysis of bubbling solutions. We consider these periods for general $B$ and compare them with the product periods of \S\ref{subsec:product_periods}.

Throughout this subsection, we fix $\tau$ and write
\[
    Q(B)=Q_{\mathbf n}(B,\tau),\qquad \Phi(z;B)=\Phi_{\mathbf n}(z;B,\tau).
\]
We now allow $B$ to vary over $\mathbb C$, including the spectral roots. The product $\Phi$ and its periods $I_j$ are polynomial in $B$.

\emph{The projective developing map.} The quotient of two linearly independent solutions of \eqref{eqn:TV} defines a projective developing map. A change of basis acts on the quotient by a M\"obius transformation.

For $Q(B)\neq0$, we take
\[
    f=\frac{y_1}{y_2}\colon\mathbb C\longrightarrow\mathbb P^1(\mathbb C).
\]
Since $y_1(z)=y_2(-z)$ and $y_1y_2=\Phi$, we have
\begin{equation}\label{eqn:developing_quotient}
    f(-z)=\frac1{f(z)},\qquad \frac{df}{f}=\frac{y_1'y_2-y_1y_2'}{y_1y_2}\,dz=\frac W\Phi\,dz.
\end{equation}
The projective monodromy acts on $f$ by multiplication. The logarithmic derivative in \eqref{eqn:developing_quotient} leads us to consider, for every $B\in\mathbb C$, the integrals
\[
    K_j(B):=\int_{\gamma_j}\frac{dz}{\Phi(z;B)},\qquad j=1,2.
\]
Locally in $B$, we fix paths avoiding the zeros and poles of $\Phi$, so $K_j$ is holomorphic in $B$.

\begin{lemma}[Comparison of periods]\label{lem:product_flat_periods}
For every $B\in\mathbb C$ and $j=1,2$,
\[
    I_j=\frac{\partial_B Q}{4}K_j+\frac Q2\,\partial_B K_j.
\]
In particular, at every spectral root $B_0$, we have
\[
    I_j(B_0)=\frac14\partial_B Q(B_0)K_j(B_0).
\]
\end{lemma}
\begin{proof}
Suppose first that $Q(B)\neq0$. Integrating $df/f$ along the two period paths gives
\begin{equation}\label{eqn:projective_period_factors}
    e^{WK_1}=\frac{f(z_0+1)}{f(z_0)}=e^{-4\pi i s},\qquad e^{WK_2}=\frac{f(z_0+\tau)}{f(z_0)}=e^{4\pi i t}.
\end{equation}
Logarithmic differentiation and the proof of Lemma~\ref{lem:period_variation} give
\begin{equation}\label{eqn:reciprocal_variation}
    \partial_B(WK_1)=-4\pi i s_B=\frac{2I_1}{W},\qquad \partial_B(WK_2)=4\pi i t_B=\frac{2I_2}{W}.
\end{equation}
These derivatives are independent of the choice of paths, since changing a path in its homology class changes $WK_j$ by a locally constant integral multiple of $2\pi i$.

Since $W^2=Q$, we obtain
\[
    I_j=\frac W2\,\partial_B(WK_j)=\frac{\partial_B Q}{4}K_j+\frac Q2\,\partial_B K_j.
\]
Both sides of the resulting identity are holomorphic in $B$ on the chosen paths, so the identity extends to every spectral root.
\end{proof}

\emph{The flat developing map.} At a spectral root $B_0$, recall that $v^2=\Phi(\,\cdot\,;B_0)$ by Lemma~\ref{lem:reflected_eigenfunctions}. Reduction of order gives a second solution $w$ with
\[
    f_{\mathrm{flat}}(z)=\frac{w(z)}{v(z)}=\int_{z_0}^z\frac{d\xi}{v(\xi)^2}=\int_{z_0}^z\frac{d\xi}{\Phi(\xi;B_0)}.
\]
The quotient is meromorphic on $\mathbb C$, so its differential has zero residues. Thus $K_j(B_0)$ depends only on the homology class.

The metric $|df_{\mathrm{flat}}|^2$ is flat at regular points. Since $df_{\mathrm{flat}}$ is elliptic, the projective monodromy now acts by translations with \emph{flat periods}
\[
    K_j=K_j(B_0)=f_{\mathrm{flat}}(z+\omega_j)-f_{\mathrm{flat}}(z).
\]
They cannot both vanish, since then both period matrices would be scalar, contrary to Lemma~\ref{lem:reflected_eigenfunctions}. Lemma~\ref{lem:product_flat_periods} therefore gives
\[
\begin{aligned}
    B_0\text{ is a simple root}
    &\quad\Longrightarrow\quad [I_1(B_0):I_2(B_0)]=[K_1:K_2],\\
    B_0\text{ is a multiple root}
    &\quad\Longrightarrow\quad I_1(B_0)=I_2(B_0)=0.
\end{aligned}
\]
In the Lam\'e case, collinearity of the flat periods in the first case leads to the Lin--Wang curves. Multiple roots occur at only finitely many moduli. Those outside the Lin--Wang curves are isolated in the degeneracy locus. See Proposition~\ref{prop:green_flat_locus}.

\begin{remark}
The flat developing map can also be obtained directly from the projective developing map $f$ as $B\to B_0$ along the spectral curve. On a fixed path avoiding the zeros and poles of $\Phi(\,\cdot\,;B_0)$,
\[
    \frac{f(z)/f(z_0)-1}{W}=\frac{\displaystyle\exp\!\left(W\int_{z_0}^z\frac{d\xi}{\Phi(\xi;B)}\right)-1}{W}\longrightarrow f_{\mathrm{flat}}(z).
\]
At a simple root, $W$ is a local coordinate on the spectral curve. Setting $z=z_0+\omega_j$ gives
\[
    K_j=\left.\frac{d}{dW}\left(\frac{f(z_0+\omega_j)}{f(z_0)}\right)\right|_{W=0}.
\]
\end{remark}
In \S\ref{subsec:lin_wang_boundary} we compute these periods from a flat triangle.

\section{Hemisphere rigidity and local injectivity}\label{sec:rigidity}

Assume throughout this section that the period monodromy is unitary. By Lemma~\ref{lem:reflected_eigenfunctions}, $Q_{\mathbf n}\neq0$ and the monodromy parameters satisfy $(t,s)\in\mathbb R^2\setminus\tfrac12\mathbb Z^2$.

Composing the projective developing map $f$ with inverse stereographic projection, we obtain the spherical developing map
\begin{equation}\label{eqn:stereo_map}
\begin{aligned}
    \phi=\operatorname{st}^{-1}\circ f
    &\colon\mathbb C\longrightarrow\mathbb S^2\subset\mathbb R^3,\\
    \phi(z)&=\frac{1}{1+|f(z)|^2}\bigl(2{\rm Re}\,f(z),\ 2{\rm Im}\,f(z),\ |f(z)|^2-1\bigr).
\end{aligned}
\end{equation}
Indeed, by \eqref{eqn:projective_period_factors}, the two periods act on $\mathbb S^2$ by rotations through angles $-4\pi s$ and $4\pi t$, respectively. Both rotations fix the third coordinate axis pointwise, and at least one is nontrivial.

\subsection{Hemisphere decomposition}\label{subsec:developing_map}

Write $[p_i]$ for the point divisor of $p_i$. Set
\[
    D=\sum_{i=0}^3n_i[p_i],\qquad N=\deg D=\sum_{i=0}^3n_i,\qquad P=\operatorname{supp}D,\qquad M=E_\tau\setminus P.
\]
We write $\operatorname{div}_{E_\tau}$ for the zero divisor minus the pole divisor. A divisor is reduced if all its nonzero multiplicities are one.

\begin{lemma}\label{lem:eigenfunction_divisors}
The divisors of $y_1$ and $y_2$ descend to $E_\tau$ and have the form
\[
    \operatorname{div}_{E_\tau}(y_j)=Z_j-D,\qquad j=1,2,
\]
where $Z_1,Z_2$ are reduced, disjoint zero divisors of degree $N$. In particular,
\[
    \operatorname{div}_{E_\tau}\left(\frac{df}{f}\right)=2D-Z_1-Z_2.
\]
\end{lemma}
\begin{proof}
By quasi-periodicity, the zeros and poles of $y_1$ and $y_2$ descend to the torus. At each $p_i\in P$, the two eigenfunctions have the same local order since $y_2(z)=y_1(-z)$ and $-p_i=p_i$ in $E_\tau$. Their nonzero Wronskian excludes a common zero, so both have local exponent $-n_i$ and hence pole divisor $D$.

At an ordinary point, uniqueness for the differential equation makes each zero simple, and $W\neq0$ excludes a common zero. Applying the residue theorem to the elliptic logarithmic derivative $y_j'/y_j$ gives $\deg Z_j=\deg D=N$ for $j=1,2$. The last assertion follows from \eqref{eqn:developing_quotient}.
\end{proof}

Since $|f|$ is periodic, we define the height function
\[
    h=\log|f|\colon E_\tau\longrightarrow\mathbb R\cup\{\pm\infty\}.
\]
By \eqref{eqn:developing_quotient},
\[
    h(-z)=-h(z),\qquad h(p_i)=0,\quad i=0,1,2,3.
\]
The set $\{h=0\}$ is the inverse image of the equator $\{|w|=1\}$.

\begin{proposition}[Hemisphere decomposition]\label{prop:hemisphere_decomposition}
Each of $\{h>0\}$ and $\{h<0\}$ consists of $N$ open disks. A positive disk contains exactly one pole of $f$, where $h=+\infty$, and a negative disk exactly one zero, where $h=-\infty$. On each disk a branch of $f$ is a biholomorphism onto the corresponding open round hemisphere.
\end{proposition}
\begin{proof}
Away from the zeros and poles of $f$, the function $h$ is harmonic and satisfies
\[
    2\partial h=\frac{df}{f}.
\]
By Lemma~\ref{lem:eigenfunction_divisors}, its critical points lie in $P$, where $h=0$. Thus $h$ has no critical point at positive or negative height.

For sufficiently large $c$, the level $\{h=c\}$ consists of $N$ circles, one around each pole, since $1/f$ is a local coordinate there and $h$ is bounded above outside small neighborhoods of the poles. The gradient flow identifies any two positive levels, since the strip between them is compact and contains no critical point. Each circle thus sweeps out a cylinder over $(0,\infty)$. Adding its pole gives an open disk.

On a positive disk $U$, a branch of $g=1/f$ is a proper holomorphic map to the unit disk, since $|g|=e^{-h}\to1$ at $\partial U$. Its unique simple zero gives degree one, so $g$ is biholomorphic and $f$ maps $U$ biholomorphically onto the hemisphere $|w|>1$ containing $\infty$. The negative disks follow by reflection.
\end{proof}

Let $g_{\mathrm{FS}}$ be the Fubini--Study metric scaled to have Gaussian curvature one. Under the identification with $\mathbb S^2$ this is the unit round metric. In the affine coordinate $w$, we have
\[
    g_{\mathrm{FS}}=\frac{4|dw|^2}{(1+|w|^2)^2},\qquad g_f=f^*g_{\mathrm{FS}}=\frac{4|df|^2}{(1+|f|^2)^2}.
\]
Since the projective monodromy preserves $g_{\mathrm{FS}}$, the metric $g_f$ descends to the torus. With this metric, the biholomorphisms in Proposition~\ref{prop:hemisphere_decomposition} are isometries onto open round hemispheres. Different boundary arcs of one hemisphere can be identified in the torus, so its closure need not be an embedded closed hemisphere.

\subsection{Even eigenfunctions and the period determinant}
\label{subsec:eigenvalue_problem}

In this subsection, We use the Karpukhin--Zhu criterion to show that
\[
    {\rm Im}(\overline{I_1}I_2)=0
    \ \Longleftrightarrow\
    g_f\text{ admits a nonzero even Friedrichs }2\text{-eigenfunction}.
\]

The divisor of $df/f$ shows that $g_f$ has cone angle $2\pi(2n_i+1)$ at each $p_i\in P$ and is smooth elsewhere. The involution $\iota(z)=-z$ is an isometry of $g_f$, since $f(-z)=1/f(z)$ and $w\mapsto1/w$ is a spherical isometry.

For a metric $g$, let $dA_g$ be its area measure and $\nabla_g u$ the gradient of $u$. We use the positive Laplacian
\[
    \Delta_g=-\operatorname{div}_g\nabla_g=-4e^{-2\lambda}\partial_z\partial_{\bar z},\qquad g=e^{2\lambda}|dz|^2.
\]
All eigenspaces and Sobolev spaces below are real unless otherwise specified.

Since each branch of $\phi$ on $M$ is a local isometry, its coordinate functions satisfy
\[
    \Delta_{g_f}\phi_j=2\phi_j,\qquad j=1,2,3.
\]

We use the standard Friedrichs realization of the Laplacian.

\begin{definition}[Friedrichs eigenspace]\label{def:friedrichs_domains}
For a metric $g$ with conical singularities, the \emph{Friedrichs form domain} is given by
\[
    \mathcal V_g=\overline{C_c^\infty(M;\mathbb R)}^{\|\cdot\|_{\mathcal V_g}},
    \qquad
    \|u\|_{\mathcal V_g}^2=\int_M\bigl(u^2+|\nabla_g u|_g^2\bigr)\,dA_g.
\]

A function $u\in\mathcal V_g$ belongs to $\ker_F(\Delta_g-2)$ if and only if 
\[
    \int_M\langle\nabla_g u,\nabla_g\psi\rangle_g\,dA_g
    = 2 \int_M u\psi\,dA_g
    \qquad\text{for every }\psi\in\mathcal V_g.
\]
\end{definition}

We use the terminology of \cite[Definition~1.1]{KZ22}.

\begin{definition}\label{def:friedrichs_eigenfunction}
Let $\pi:\mathbb C\to E_\tau$ be the quotient map. A Friedrichs $2$-eigenfunction $u \in \ker_F(\Delta_{g_f}-2)$ is called \emph{extra} if there are no $c_1,c_2,c_3\in\mathbb R$ such that
\[
    u\circ\pi=\sum_{i=1}^3c_i\phi_i.
\]
It is \emph{even} if $u\circ\iota=u$.
\end{definition}

\begin{lemma}[Spherical coordinate functions and symmetry]\label{lem:spherical_coordinates_symmetry}
Let
\[
    u=\sum_{i=1}^3c_i\phi_i,\qquad c_i\in\mathbb R.
\]
Then $u$ descends to the torus if and only if $c_1=c_2=0$. Moreover,
\[
    \phi_3\in\ker_F(\Delta_{g_f}-2),\qquad \phi_3\circ\iota=-\phi_3.
\]
Consequently, every nonzero even Friedrichs $2$-eigenfunction is extra.
\end{lemma}
\begin{proof}
Write $c=(c_1,c_2,c_3)$. Under analytic continuation along a period, $\phi$ transforms into $A\phi$ for some $A\in\mathrm{SO}(3)$. The corresponding periodicity condition for $u$ is
\[
    c\cdot A\phi=c\cdot\phi,\qquad\text{or equivalently}\qquad (A^Tc-c)\cdot\phi=0.
\]
Since $\phi$ has open image on each regular chart, this is equivalent to $A^Tc=c$. Both period rotations fix the third coordinate axis pointwise. Since at least one is nontrivial, their common fixed space is precisely this axis. Thus $c_1=c_2=0$, with $c_3$ arbitrary.

The function $\phi_3$ is smooth in the underlying torus coordinate and belongs to the Friedrichs domain. Moreover, $f(-z)=1/f(z)$ gives $\phi_3\circ\iota=-\phi_3$, so its only even multiple is zero.
\end{proof}

\begin{remark}[Monodromy terminology]\label{rem:monodromy_terminology}
We follow Chou--Wang--Wu \cite{CWW25} in distinguishing \emph{monodromy} and \emph{projective monodromy}. The latter is called ``monodromy'' in Karpukhin--Zhu \cite[Remark~2.4]{KZ22}. The projective action gives the double cover $\mathrm{SU}(2)\to\mathrm{SO}(3)$ with kernel $\{\pm I\}$, so a monodromy matrix and its negative induce the same rotation of the sphere.
\end{remark}

Karpukhin--Zhu's criterion \cite[Theorem~3.6]{KZ22} allows arbitrary positive cone angles. We state it in our setting, where all cone angles are integral multiples of $2\pi$.

The developing map $f$ is meromorphic on $\mathbb C$, so its local projective monodromy at each point of $P$ is trivial. For a loop $\gamma$ in $M$ based at $\pi(z_0)$, let $\widetilde\gamma$ be its lift starting at $z_0$ and $A_\gamma\in\mathrm{SO}(3)$ its projective monodromy. Then
\[
    \widetilde\gamma(1)=z_0+\ell,\qquad \phi(z+\ell)=A_\gamma\phi(z),\qquad \ell\in\Lambda_\tau.
\]

\begin{theorem}[Karpukhin--Zhu]\label{thm:karpukhin_zhu_criterion}
The metric $g_f$ has an extra Friedrichs $2$-eigenfunction if and only if there is a nonzero meromorphic $1$-form $\omega$ on $\mathbb C$ satisfying the following conditions.
\begin{enumerate}
    \item[(a)] The forms $\omega$ and $f^2\omega$ have poles only at lifts of $P$.

    \item[(b)] Define the vector-valued $1$-form
    \begin{equation}\label{eqn:kz_vector_differential}
        \eta=\frac12(1-f^2,\ i(1+f^2),\ 2f)\omega.
    \end{equation}
    There is a vector $X_0\in\mathbb R^3$ such that, for every $[\gamma]\in\pi_1(M,\pi(z_0))$,
    \begin{equation}\label{eqn:kz_period_condition}
        {\rm Re}\int_{\widetilde\gamma}\eta=(A_\gamma-\operatorname{Id})X_0.
    \end{equation}

    \item[(c)] The quadratic differential $\sigma=\omega\,df$ descends to $E_\tau$ and is meromorphic with at most simple poles at the points of $P$ and no other poles.
\end{enumerate}
\end{theorem}

Following Karpukhin and Zhu \cite[pp.~3332--3333]{KZ22}, we associate to each Friedrichs $2$-eigenfunction $u$ the vector-valued map
\[
    X=u\phi+d\phi(\nabla_{g_f}u).
\]
For $u=\langle c,\phi\rangle$ as in Lemma~\ref{lem:spherical_coordinates_symmetry}, the two terms are precisely the normal and tangential components of $c$ at $\phi(z)$, so $X=c$. For an extra eigenfunction, the theorem gives
\[
    X(z)=X_0+{\rm Re}\int_{z_0}^z\eta,\qquad u=\langle X,\phi\rangle.
\]

Condition~(a) locates the possible singularities of $\eta$. Conditions~(b) and~(c) ensure that $X$ and $\phi$ transform by the same rotations, so their scalar product descends to the torus. The simple-pole bound in~(c) gives the Friedrichs regularity of $u$.

We now study the quadratic differential $\sigma_u=\omega\,df$ under the involution $\iota$, taking $\omega=0$ for spherical-coordinate eigenfunctions.

\begin{lemma}[The quadratic differential of an eigenfunction]\label{lem:jacobi_quadratic_differential}
The quadratic differential associated with a Friedrichs $2$-eigenfunction has the local expression
\begin{equation}\label{eqn:jacobi_quadratic_formula}
    \sigma_u=2(u_{zz}-2\lambda_z u_z)\,dz^2,\qquad g_f=e^{2\lambda}|dz|^2.
\end{equation}
The assignment $u\mapsto\sigma_u$ is real-linear and satisfies
\begin{equation}\label{eqn:jacobi_involution}
    \sigma_{u\circ\iota}=\iota^*\sigma_u.
\end{equation}
The differential $\sigma_u$ vanishes identically if and only if $u=c\phi_3$ for some $c\in\mathbb R$.
\end{lemma}
\begin{proof}
\emph{The local formula.} By the definition of $X$, on each regular chart we have
\[
    u=X\cdot\phi,\qquad du=X\cdot d\phi.
\]
Where $f$ is finite, put $F=(1-f^2,i(1+f^2),2f)$ and write $\omega=a\,dz$. Differentiating \eqref{eqn:stereo_map} gives
\[
    F\cdot\phi_z=2f',\qquad \phi_{zz}=2\lambda_z\phi_z,
\]
where the dot product is extended complex-bilinearly. Since $dX={\rm Re}\,\eta$ and $\eta=\tfrac12 F\omega$ by \eqref{eqn:kz_vector_differential}, we have
\[
    X_z=\tfrac14 aF,\qquad u_{zz}-2\lambda_z u_z=X_z\cdot\phi_z=\tfrac14 aF\cdot\phi_z=\tfrac12 af'.
\]
This proves \eqref{eqn:jacobi_quadratic_formula}, since $\sigma_u=\omega\,df=af'\,dz^2$. At regular poles of $f$ the identity follows by continuity.

\smallskip
\emph{Symmetry and vanishing.} The expression in \eqref{eqn:jacobi_quadratic_formula} is twice the $(2,0)$ part of the Hessian of $u$. It is therefore real-linear in $u$ and commutes with pullback by the holomorphic isometry $\iota$, proving \eqref{eqn:jacobi_involution}.

For an extra eigenfunction, $\omega$ is nonzero and $f$ is nonconstant, so $\sigma_u=\omega\,df$ cannot vanish identically. Thus, by Lemma 3.5, \(\sigma_u\) vanishes identically if and only if \(u=c\phi_3\) for some \(c\in\mathbb R\).
\end{proof}

The possible poles of $\sigma_u$ are simple and lie at half-periods,
all fixed by $\iota$. Evenness of $u$ therefore forces $\sigma_u$
to be holomorphic.

\begin{proposition}[Even eigenfunctions and the period determinant]\label{prop:even_eigenfunction_jacobian}
The metric $g_f$ has a nonzero even Friedrichs $2$-eigenfunction if and only if
\[
    {\rm Im}(\overline{I_1}I_2)=0.
\]
Equivalently, such an eigenfunction exists if and only if $J_{\mathbf n}=0$.
\end{proposition}
\begin{proof}
Suppose first that $u$ is a nonzero even Friedrichs $2$-eigenfunction. By Lemmas~\ref{lem:spherical_coordinates_symmetry} and~\ref{lem:jacobi_quadratic_differential}, $u$ is extra and
\[
    0\neq\sigma_u=\iota^*\sigma_u.
\]
By condition~(c) of Theorem~\ref{thm:karpukhin_zhu_criterion}, the only possible poles of $\sigma_u$ are simple poles at half-periods. In the local coordinate $\xi=z-\omega_i/2$, invariance under $\xi\mapsto-\xi$ excludes the term $\xi^{-1}d\xi^2$. Thus $\sigma_u$ is holomorphic on $E_\tau$. Since $W\neq0$, we may write
\[
    \sigma_u=\mu W\,dz^2,\qquad\mu\in\mathbb C^*.
\]

Recall that $f'=W/y_2^2$ and $y_1y_2=\Phi_{\mathbf n}$. The identity $\sigma_u=\omega\,df$ gives
\[
    \omega=\mu y_2^2\,dz,\qquad f\omega=\mu\Phi_{\mathbf n}\,dz,\qquad f^2\omega=\mu y_1^2\,dz.
\]
Since every $A_\gamma$ fixes the third coordinate axis, the third component of condition~(b) along the two period loops gives
\begin{equation}\label{eqn:axial_periods_zero}
    0={\rm Re}\int_{\gamma_j}f\omega={\rm Re}(\mu I_j),\qquad j=1,2.
\end{equation}
Since $\mu\neq0$, the two periods are collinear, so ${\rm Im}(\overline{I_1}I_2)=0$.

Conversely, suppose ${\rm Im}(\overline{I_1}I_2)=0$.

\smallskip
\emph{Step 1. Choose the one-form.} Choose $\mu\in\mathbb C^*$ satisfying \eqref{eqn:axial_periods_zero} and set
\[
    \omega=\mu y_2^2\,dz.
\]
Both $\omega$ and $f^2\omega=\mu y_1^2\,dz$ have poles only at lifts of $P$ by Lemma~\ref{lem:eigenfunction_divisors}, so condition~(a) of Theorem~\ref{thm:karpukhin_zhu_criterion} holds. The quadratic differential $\omega\,df=\mu W\,dz^2$ is holomorphic and nonzero on the torus, giving~(c).

\smallskip
\emph{Step 2. Construct a primitive with the required periods.} To verify~(b), we construct a primitive $X$ of ${\rm Re}\,\eta$ that transforms by the same rotations as $\phi$.

Recall $G=W(\partial_B y_1,y_2)$ from Lemma~\ref{lem:period_variation} and set
\[
    H_j=W(\partial_B y_j,y_j)=y_j^2\partial_B\left(\frac{y_j'}{y_j}\right),\qquad j=1,2.
\]
The same computation gives
\[
    G'=\Phi_{\mathbf n},\qquad H_j'=y_j^2.
\]
These primitives are meromorphic on $\mathbb C$, since the poles of $y_j$ and their orders are fixed as $B$ varies.

Substituting $\omega=\mu y_2^2\,dz$ into \eqref{eqn:kz_vector_differential} gives
\[
    \eta=\frac{\mu}{2}\bigl(y_2^2-y_1^2,\ i(y_2^2+y_1^2),\ 2\Phi_{\mathbf n}\bigr)\,dz.
\]
Hence $dX={\rm Re}\,\eta$ for
\begin{equation}\label{eqn:kz_wronskian_primitive}
    X_1+iX_2=\tfrac12\bigl(\overline{\mu H_2}-\mu H_1\bigr),\qquad X_3={\rm Re}(\mu G).
\end{equation}

Since $y_j'/y_j$ is elliptic for every nearby $B$, the function $H_j$ has the same monodromy factors as $y_j^2$. By unitarity, both $\overline{H_2}$ and $H_1$ therefore have the same monodromy factors as $f$, and so does $X_1+iX_2$. On the other hand, \eqref{eqn:axial_periods_zero} gives
\[
    X_3(z+\omega_j)-X_3(z)={\rm Re}(\mu I_j)=0,\qquad j=1,2.
\]
Thus for every based loop $\gamma$, we have
\[
    {\rm Re}\int_{\widetilde\gamma}\eta=X(z_0+\ell)-X(z_0)=(A_\gamma-\operatorname{Id})X(z_0).
\]
This verifies~(b) with $X_0=X(z_0)$.

\smallskip
\emph{Step 3. Show that the even part is nonzero.} Theorem~\ref{thm:karpukhin_zhu_criterion} gives the Friedrichs $2$-eigenfunction
\[
    u=X\cdot\phi,\qquad \sigma_u=\mu W\,dz^2.
\]
Since $\iota$ is an isometry, $u_{\rm ev}=\tfrac12(u+u\circ\iota)$ belongs to $\ker_F(\Delta_{g_f}-2)$. By Lemma~\ref{lem:jacobi_quadratic_differential},
\[
    \sigma_{u_{\rm ev}}=\tfrac12(\sigma_u+\iota^*\sigma_u)=\mu W\,dz^2\neq0.
\]
Thus $u_{\rm ev}$ is nonzero, as required.

Since $W\neq0$, Corollary~\ref{cor:jacobian_period_formula} gives the equivalence with $J_{\mathbf n}=0$.
\end{proof}

\subsection{Hemisphere energy and local injectivity}\label{subsec:hemisphere_energy}

The weak eigenfunction identity on the torus splits into one energy integral per open hemisphere. We first study the energy on a single hemisphere.

For a domain $U\subset\mathbb S^2$, the Sobolev space $H^1(U)$ consists of square-integrable functions with square-integrable weak gradient, with norm
\[
    \|u\|_{H^1(U)}^2=\int_U\bigl(u^2+|\nabla_U u|^2\bigr)\,dA.
\]
Here $\Delta_U$, $\nabla_U$, $\langle\cdot,\cdot\rangle$, and $dA$ refer to the round metric on $U$. The space $H_0^1(U)$ is the closure of $C_c^\infty(U;\mathbb R)$ in this norm. For a closed hemisphere, both spaces are understood on its interior.

For $u,w\in H^1(U)$, define
\[
    Q_U(u,w)=\int_U\bigl(\langle\nabla_U u,\nabla_U w\rangle-2uw\bigr)\,dA,\qquad Q_U(u)=Q_U(u,u).
\]
The equation $(\Delta_U-2)u=0$ weakly in the interior means
\[
    Q_U(u,\psi)=0\qquad\text{for every }\psi\in H_0^1(U).
\]

\begin{lemma}[Hemisphere rigidity]\label{lem:hemisphere_energy_rigidity}
Let $H$ be a round hemisphere and suppose that
\[
    u\in H^1(H),\qquad (\Delta_H-2)u=0
\]
weakly in its interior. Then
\[
    Q_H(u)\geq0.
\]
Equality holds if and only if $u$ is the restriction of a linear function on $\mathbb R^3$,
\[
    u=c_1x_1+c_2x_2+c_3x_3.
\]
\end{lemma}
\begin{proof}
After a rotation, take $H=\{x_3\geq0\}\subset\mathbb S^2$ and put $\psi=x_3|_H$. Since $\psi$ is a Dirichlet $2$-eigenfunction, testing the equations for $u$ and $\psi$ against $\psi$ gives
\[
    Q_H(u,\psi)=Q_H(\psi)=0.
\]
Thus we may choose $c\in\mathbb R$ so that $w=u-c\psi$ has mean zero and $Q_H(w)=Q_H(u)$.

Extend $w$ evenly across the equator to $\widetilde w\in H^1(\mathbb S^2)$. Since the first positive eigenvalue of the unit sphere is $2$, the Poincar\'e inequality gives
\[
    2Q_H(u)=Q_{\mathbb S^2}(\widetilde w)\geq0,
\]
with equality precisely when $\widetilde w\in\operatorname{span}_{\mathbb R}\{x_1,x_2,x_3\}$. Since $\widetilde w$ is even under reflection in the equator and both $x_1,x_2$ have mean zero on $H$, we obtain
\[
    Q_H(u)=0
    \quad\Longleftrightarrow\quad w\in\operatorname{span}_{\mathbb R}\{x_1,x_2\}
    \quad\Longleftrightarrow\quad u\in\operatorname{span}_{\mathbb R}\{x_1,x_2,x_3\}.
\]
\end{proof}

To pass from hemisphere rigidity to rigidity on the torus, we use
the quadratic differential $\sigma_u$ of
Lemma~\ref{lem:jacobi_quadratic_differential}.

\begin{proof}[Proof of Theorem~\ref{thm:hemisphere_rigidity}]
\leavevmode\hypertarget{proof.hemisphere-rigidity}{}Put $g=g_f$ and take $u\in\ker_F(\Delta_g-2)$. By Proposition~\ref{prop:hemisphere_decomposition}, the complement of $\Gamma=\{h=0\}$ consists of $2N$ open hemispheres. On $\Gamma\setminus P$, $2\partial h=df/f$ is nonzero by Lemma~\ref{lem:eigenfunction_divisors}. There $\Gamma$ is locally a smooth curve, so it has area zero.

On each component $U$, choose a branch of the spherical developing map
\[
    \phi_U:U\longrightarrow\operatorname{int}H_U
\]
and put $u_U=u\circ\phi_U^{-1}$. Since $\phi_U$ is an isometry, $u_U\in H^1(H_U)$ and satisfies $(\Delta_{H_U}-2)u_U=0$ weakly in the interior. Using $u$ itself as a test function on the torus gives
\begin{equation}\label{eqn:global_hemisphere_energy}
    0=\int_{E_\tau}\bigl(|\nabla_g u|_g^2-2u^2\bigr)\,dA_g=\sum_U Q_{H_U}(u_U).
\end{equation}
By Lemma~\ref{lem:hemisphere_energy_rigidity}, every term is nonnegative and hence vanishes. The equality case gives
\[
    u|_U=b_U\cdot\phi_U,\qquad b_U\in\mathbb R^3.
\]

By the local formula \eqref{eqn:jacobi_quadratic_formula}, $\sigma_u$ vanishes on every $U$ and hence on $M$ by continuity. Lemma~\ref{lem:jacobi_quadratic_differential} gives $u\in\mathbb R\phi_3$. Together with Lemma~\ref{lem:spherical_coordinates_symmetry}, this proves
\[
    \ker_F(\Delta_g-2)=\mathbb R\phi_3.
\]
Since $\phi_3$ is odd under $\iota$, we also have
\begin{equation}\label{eqn:even_friedrichs_kernel_zero}
    \{u\in\ker_F(\Delta_g-2):u\circ\iota=u\}=\{0\}.
\end{equation}
\end{proof}

\begin{proof}[Proof of Theorem~\ref{thm:Jacobian_nonvanishing}]
\leavevmode\hypertarget{proof.local-injectivity}{}Proposition~\ref{prop:even_eigenfunction_jacobian} and \eqref{eqn:even_friedrichs_kernel_zero} give
\[
    J_{\mathbf n}(t,s)\neq0.
\]
The map $(t,s)\mapsto\tau(t,s)$ is real-analytic, as the restriction of the local holomorphic inverse monodromy map in \S\ref{sec:monodromy}. The inverse function theorem therefore gives a local real-analytic diffeomorphism.
\end{proof}

\section{Hemisphere attachments and Lam\'e branches}\label{sec:attachments}

From now on $\mathbf n=(n,0,0,0)$ with $n\geq1$. In \S\ref{subsec:attachment_labels}--\ref{subsec:character_triangles} we recall the hemisphere attachment construction and monodromy calculation used by Wu \cite[\S2--3]{Wu22} and Chou--Wang--Wu \cite[\S2]{CWW25}. The hemispheres in this construction coincide with those of Proposition~\ref{prop:hemisphere_decomposition} (see Remark~\ref{prop:hemisphere_attachment_compatibility}).

\subsection{Hemisphere attachments and branch labels}\label{subsec:attachment_labels}

\begin{definition}[Balanced spherical triangle]\label{def:balanced_spherical_triangle}
A spherical triangle is an oriented closed disk with three labelled boundary vertices, geodesic sides and a smooth metric of curvature $1$ away from the vertices. Write $\pi\theta_1,\pi\theta_2,\pi\theta_3$ for its interior angles, $\theta_i>0$. The triangle is \emph{balanced} if the angles satisfy the triangle inequalities, and \emph{strictly balanced} if all inequalities are strict. An angle $\pi\theta_i$ is \emph{integral} if $\theta_i\in\mathbb Z_{>0}$.
\end{definition}

In the Lam\'e case, the metric $g_f$ has a single conical singularity of angle $2\pi(2n+1)$ at the origin. By the decomposition theorem \cite[Theorem~E]{EMP23}, the torus decomposes into two isometric balanced spherical triangles with integral angles. Summing the angles at the conical singularity and applying Gauss--Bonnet to either triangle $T$ give
\begin{equation}\label{eqn:integral_triangle_angles_area}
    \theta_1+\theta_2+\theta_3=2n+1,\qquad \operatorname{Area}(T)=2n\pi.
\end{equation}
Since the sum of the three integers $\theta_i$ is odd, the triangle is strictly balanced.

Conversely, gluing two copies of $T$ along corresponding sides with opposite boundary directions gives a spherical torus of area $4n\pi$. The six vertices are identified to the conical singularity $O$, taken as the origin.

When $n=1$, \eqref{eqn:integral_triangle_angles_area} gives $\theta_1=\theta_2=\theta_3=1$. Thus the boundary of $T$ is a smooth closed geodesic, and doubling $T$ along its boundary gives the unit sphere. We call this round hemisphere the \emph{basic triangle} $T_0$.

Label its vertices $P_1,P_2,P_3$ clockwise and let $L_i$ be the side opposite $P_i$. The side lengths $\ell_i=|L_i|$ satisfy
\begin{equation}\label{eqn:basic_hemisphere_lengths}
    \ell_1,\ell_2,\ell_3>0,\qquad \ell_1+\ell_2+\ell_3=2\pi.
\end{equation}
Note that a side length may exceed $\pi$.

A hemisphere with two distinct boundary vertices is called a \emph{digon}. Attaching a digon along a side of length $\ell$ replaces it by a boundary side of length $2\pi-\ell$, increases each adjacent angle by $\pi$ and adds $2\pi$ to the area (Figure~\ref{fig:digon_attachment}). Every balanced spherical triangle with integral angles arises uniquely by successive attachments to a basic triangle.

\smallskip
\noindent\begin{minipage}{\linewidth}
\centering
\begin{tikzpicture}[font=\small,line cap=round,line join=round,
    edge/.style={draw=black!85,line width=.72pt},
    glued edge/.style={draw=black!65,line width=.48pt},
    joining/.style={draw=blue!52!teal!85!black,line width=1.2pt}]
  \def\layer#1#2{(210:.84) .. controls (-#1,#2) and (#1,#2) .. (330:.84)}
  \foreach \offset/\finished in {0/0,6.85/1}{
    \begin{scope}[xshift=\offset cm]
      \draw[glued edge] (330:.84) arc[start angle=330,end angle=570,radius=.84];
      \foreach \rotation/\numdigons in {-120/3,120/2}{
        \begin{scope}[rotate=\rotation]
          \foreach \j in {1,...,\numdigons}{
            \pgfmathsetmacro{\widthctl}{.76+.17*(\j-1)}
            \pgfmathsetmacro{\heightctl}{-1.32-.39*(\j-1)}
            \ifnum\j=\numdigons\relax
              \draw[edge] \layer{\widthctl}{\heightctl};
            \else
              \draw[glued edge] \layer{\widthctl}{\heightctl};
            \fi
          }
        \end{scope}
      }
      \ifnum\finished=0
        \draw[joining] (210:.84) arc[start angle=210,end angle=330,radius=.84];
        \node at (0,0) {$T_0$};
        \node[below=1pt] at (0,-.84) {$\ell$};
      \else
        \draw[joining,dash pattern=on 2.8pt off 2pt]
          (210:.84) arc[start angle=210,end angle=330,radius=.84];
        \draw[edge] \layer{.84}{-1.76};
        \node[above=2pt] at (-1.00,1.27) {$a=3$};
        \node[above=2pt] at (1.00,1.16) {$b=2$};
        \node[right=2pt] at (.70,-1.11) {$c=1$};
        \node[below=1pt] at (0,-1.425) {$2\pi-\ell$};
      \fi
      \foreach \angle in {90,210,330}
        \fill (\angle:.84) circle[radius=1.55pt];
    \end{scope}
  }
  \node at (2.02,0) {$+$};
  \begin{scope}[xshift=3.12cm]
    \draw[edge] (150:.65) arc[start angle=150,end angle=390,radius=.65];
    \draw[joining] (30:.65) arc[start angle=30,end angle=150,radius=.65];
    \foreach \angle in {30,150}
      \fill (\angle:.65) circle[radius=1.55pt];
    \node at (0,-.04) {digon};
  \end{scope}
  \draw[-{Stealth[length=4pt]},line width=.65pt] (4.02,0) -- (4.88,0);
\end{tikzpicture}
\captionsetup{skip=2pt}

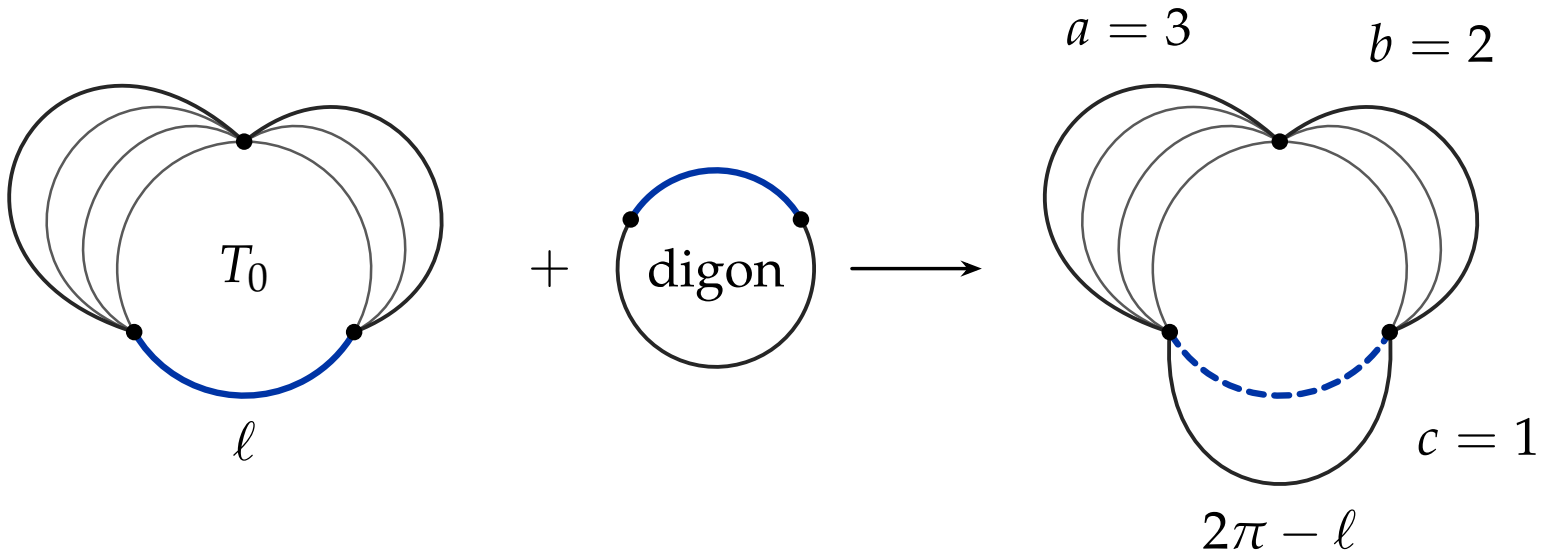
\captionof{figure}{The dashed arc is the glued edge. The triangle on the right has $a,b,c$ digons along $L_1,L_2,L_3$, respectively.}
\label{fig:digon_attachment}
\end{minipage}\par\smallskip

\begin{lemma}[Ordered attachment labels]\label{lem:attachment_labels}
Let $a,b,c$ count the attachments along $L_1,L_2,L_3$, respectively. For triangles satisfying \eqref{eqn:integral_triangle_angles_area}, the set of ordered attachment labels is
\begin{equation}\label{eqn:attachment_labels}
    \mathcal A_n=\{(a,b,c)\in\mathbb Z_{\geq0}^3:a+b+c=n-1\},\qquad \#\mathcal A_n=\binom{n+1}{2}.
\end{equation}
The angles and counts determine each other by
\begin{equation}\label{eqn:attachment_angles}
\begin{aligned}
    \theta_1&=b+c+1=n-a,\\
    \theta_2&=c+a+1=n-b,\\
    \theta_3&=a+b+1=n-c.
\end{aligned}
\end{equation}
\end{lemma}
\begin{proof}
Since $T_0$ has area $2\pi$ and each attachment adds $2\pi$, \eqref{eqn:integral_triangle_angles_area} gives $a+b+c=n-1$. Every such triple is possible, giving $\binom{n+1}{2}$ choices. Counting the attachments adjacent to each vertex gives \eqref{eqn:attachment_angles}.
\end{proof}

\subsection{The monodromy triangle of an attachment}\label{subsec:character_triangles}

Recall from \S\ref{sec:monodromy} that exchanging the eigenlines sends $(t,s)$ to $(-t,-s)$ modulo $\mathbb Z^2$. Throughout this section, we choose the representative satisfying
\[
    t,s>0,\qquad t+s<1.
\]
For the monodromy calculation, we first order the eigenlines so that $f$ sends the center of the basic triangle $T_0$ to zero.

\smallskip
\noindent\begin{minipage}{\linewidth}
\centering
\begin{tikzpicture}[
    x=1.04cm,y=.86cm,font=\small,
    line cap=round,line join=round,
    guide/.style={draw=black!68,line width=.52pt},
    route/.style={line width=1.25pt},
    direction/.style={
        postaction={decorate},
        decoration={
            markings,
            mark=at position .57 with {
                \arrow{Stealth[length=4.6pt,width=4.3pt]}
            }
        }
    },
    measure/.style={font=\small,inner sep=1.1pt}
]
  \definecolor{firstperiod}{HTML}{A83B29}
  \definecolor{secondperiod}{HTML}{235F91}
  \foreach \j/\offset/\ink in {1/0/firstperiod,2/5.15/secondperiod}{
    \begin{scope}[shift={(\offset,0)}]
      \coordinate (bl) at (0,.03);
      \coordinate (tl) at (.68,1.91);
      \coordinate (br) at (3.04,.03);
      \coordinate (tr) at (3.72,1.91);
      \def\shared{(tl) .. controls (1.04,.48) and (2.66,1.46) .. (br)}
      \def\leftside{(bl) .. controls (-.01,.84) and (.25,1.52) .. (tl)}
      \def\rightside{(br) .. controls (3.47,.42) and (3.73,1.10) .. (tr)}
      \def\bottomside{(bl) .. controls (.82,-.43) and (2.12,-.46) .. (br)}
      \def\topside{(tl) .. controls (1.60,2.40) and (2.90,2.37) .. (tr)}
      \draw[guide] \leftside;
      \draw[guide] \rightside;
      \draw[guide] \topside;
      \draw[guide] \bottomside;
      \draw[guide] \shared;
      \node at (1.02,.48) {$T_0$};
      \node[text=black!65] at (2.76,1.54) {$T'_0$};
      \ifnum\j=1
        \coordinate (start) at (.3202,1.4473);
        \coordinate (finish) at (3.6695,1.2768);
        \draw[route,\ink] (start) .. controls (.4202,1.6281) and (.5413,1.7842) .. (tl);
        \draw[route,\ink,direction] \shared;
        \draw[route,\ink] (br) .. controls (3.3522,.3131) and (3.5748,.7491) .. (finish);
        \node[measure,left=2pt,text=\ink] at (.49,1.70) {$\delta_2$};
        \node[measure,right=2pt,text=\ink] at (3.44,.56) {$\ell_2-\delta_2$};
        \node[above left=1.5pt,inner sep=1pt] at (tl) {$P_1$};
        \node[below right=1.5pt,inner sep=1pt] at (br) {$P_2$};
        \node[below left=1.5pt,inner sep=1pt] at (bl) {$P_3$};
      \else
        \tikzset{route/.append style={dash pattern=on 3pt off 2pt}}
        \coordinate (start) at (2.1412,-.2715);
        \coordinate (finish) at (2.8239,2.2148);
        \draw[route,\ink] (start) .. controls (2.4593,-.2154) and (2.7665,-.1157) .. (br);
        \draw[route,\ink,direction] (br) .. controls (2.66,1.46) and (1.04,.48) .. (tl);
        \draw[route,\ink] (tl) .. controls (1.3087,2.2448) and (2.1148,2.3369) .. (finish);
        \node[measure,above=2.5pt,text=\ink] at (1.72,2.24) {$\ell_1-\delta_1$};
        \node[measure,below=2.5pt,text=\ink] at (2.61,-.15) {$\delta_1$};
      \fi
      \node[measure,above,text=\ink] at (1.80,1.04) {$\ell_3$};
      \fill[\ink] (start) circle[radius=1.9pt];
      \draw[draw=\ink,fill=white,line width=.85pt] (finish) circle[radius=1.9pt];
      \node[font=\small] at (1.75,-.92) {$\gamma_{\j}$};
    \end{scope}
  }
\end{tikzpicture}
\captionsetup{skip=2pt}

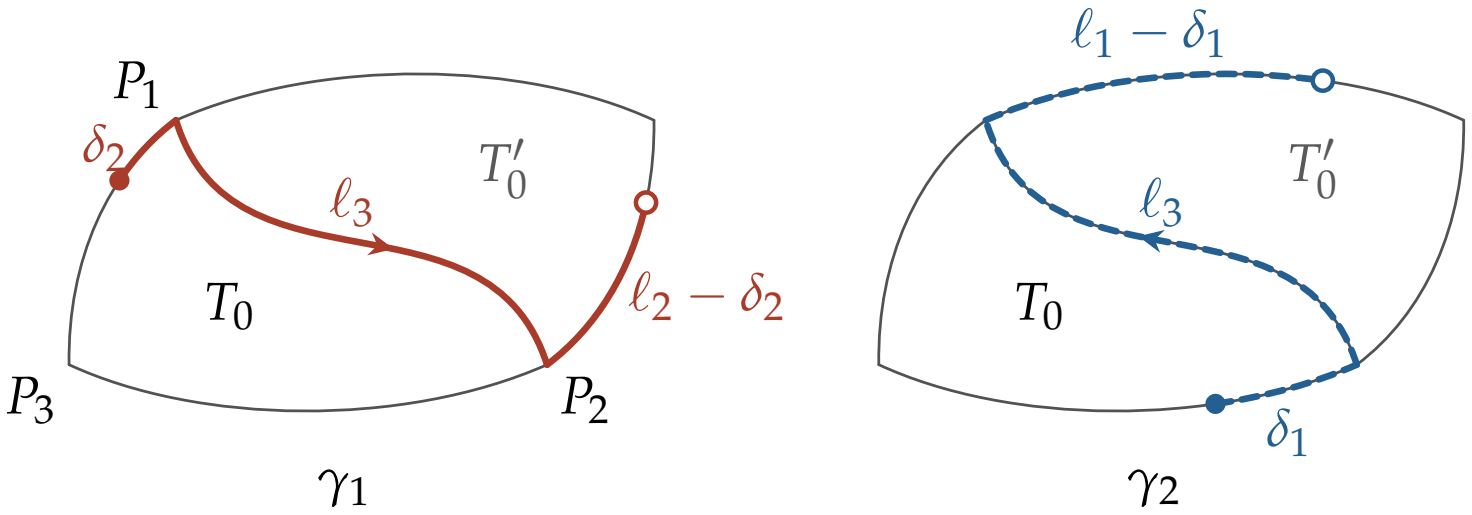
\captionof{figure}{The paths for $1$ (left) and $\tau$ (right).}
\label{fig:basic_period_loops}
\end{minipage}\par\smallskip

The two dots in each panel represent the same point after gluing. The two outer portions of $\gamma_1$ together cover $L_2$ once, and those of $\gamma_2$ cover $L_1$ once. Both paths also traverse $L_3$, so their images under $f$ are equatorial arcs of lengths $\ell_2+\ell_3$ and $\ell_1+\ell_3$, respectively. Small detours around the vertices do not affect the monodromy, since the local monodromy at the conical singularity is trivial.

The two paths form a positively oriented homology basis. Since the three sides bound $T_0$, each path is homologous to the remaining side. Orienting $L_1,L_2$ from $P_3$ to $P_2,P_1$, respectively, and $L_3$ from $P_2$ to $P_1$, we have
\begin{equation}\label{eqn:side_homology_classes}
    [L_1]=\gamma_1,\qquad [L_2]=\gamma_2,\qquad [L_3]=\gamma_2-\gamma_1=:\gamma_3.
\end{equation}
These classes are unchanged by attachments, since the two sides of a digon are homotopic relative to their endpoints.

\begin{lemma}[The basic monodromy triangle]\label{lem:basic_character_triangle}
Order the eigenlines so that $f$ sends the center of $T_0$ to zero. The monodromy parameters of the basic triangle are
\begin{equation}\label{eqn:basic_character_lengths}
    t_0=\frac{\ell_1+\ell_3}{4\pi},\qquad s_0=\frac{\ell_2+\ell_3}{4\pi}.
\end{equation}
These linear formulas give a bijection from the length simplex \eqref{eqn:basic_hemisphere_lengths} onto the central triangle $\triangle_0$ in Figure~\ref{fig:character_triangles}. Its inverse is
\begin{equation}\label{eqn:lengths_from_basic_character}
    \ell_1=2\pi-4\pi s_0,\qquad \ell_2=2\pi-4\pi t_0,\qquad \ell_3=4\pi(t_0+s_0)-2\pi.
\end{equation}
\end{lemma}
\begin{proof}
The linear monodromy along the two paths in Figure~\ref{fig:basic_period_loops} is given by
\[
    y_1(z+\omega_1)=e^{-i(\ell_2+\ell_3)/2}y_1(z),\qquad y_1(z+\omega_2)=e^{i(\ell_1+\ell_3)/2}y_1(z).
\]
Comparing with $e^{-2\pi i s_0}$ and $e^{2\pi i t_0}$ gives \eqref{eqn:basic_character_lengths}. Solving \eqref{eqn:basic_character_lengths} using \eqref{eqn:basic_hemisphere_lengths} gives \eqref{eqn:lengths_from_basic_character}, where positivity of the three lengths describes precisely $\triangle_0$.
\end{proof}

We now attach a digon along a side of length $\ell$ (Figure~\ref{fig:digon_attachment}). With the same starting point and endpoint, the complementary arc has signed angle $-(2\pi-\ell)=\ell-2\pi$. The half-angle formula gives
\[
    e^{i(\ell-2\pi)/2}=-e^{i\ell/2},\qquad e^{i(\ell-2\pi)}=e^{i\ell}.
\]
Thus each attachment changes the sign of the linear monodromy along a period using that side and leaves the projective monodromy unchanged. By Figure~\ref{fig:basic_period_loops}, the two period matrices acquire the signs $(-1)^{b+c}$ and $(-1)^{a+c}$, respectively.

\begin{corollary}[The attachment parity rule]\label{cor:attachment_character_parity}
Fix $(a,b,c)\in\mathcal A_n$. With the eigenlines ordered as in Lemma~\ref{lem:basic_character_triangle}, the monodromy parameters satisfy
\begin{equation}\label{eqn:attachment_character_shift}
    (\widetilde t,\widetilde s)\equiv(t_0,s_0)+\tfrac12(a+c,b+c)\pmod{\mathbb Z^2}.
\end{equation}
Taking the representative $(t,s)$ with $t,s>0$ and $t+s<1$ gives a bijection from the basic length simplex onto the triangle in Figure~\ref{fig:character_triangles} specified by
\begin{equation}\label{eqn:four_character_triangles}
    \begin{array}{c|cccc}
        \text{parities of }(a+c,b+c)&(0,0)&(1,1)&(0,1)&(1,0)\\ \hline
        \triangle_{\kappa(a,b,c)}&\triangle_0&\triangle_1&\triangle_2&\triangle_3
    \end{array}
\end{equation}
\end{corollary}

\smallskip
\noindent\begin{minipage}{\linewidth}
\centering
\begin{tikzpicture}[x=3.8cm,y=3.8cm,>=Stealth,
    line width=.5pt,draw=black,text=black]
    \draw[->] (0,0)--(1.055,0);
    \draw[->] (0,0)--(0,1.055);
    \draw (0,1)--(1,0);
    \draw (0,.5)--(.5,.5)--(.5,0);
    \draw (0,.5)--(.5,0);
    \node at ({1/6},{2/3}) {$\triangle_3$};
    \node at ({1/3},{1/3}) {$\triangle_0$};
    \node at ({1/6},{1/6}) {$\triangle_1$};
    \node at ({2/3},{1/6}) {$\triangle_2$};
    \node[below left] at (0,0) {$0$};
    \foreach \a in {.5,1} {
       \draw (\a,0)--(\a,-.014);
       \draw (0,\a)--(-.014,\a);
    }
    \node[below] at (.5,-.014) {$\tfrac12$};
    \node[left] at (-.014,.5) {$\tfrac12$};
    \node[below] at (1,-.014) {$t=1$};
    \node[left] at (-.014,1) {$s=1$};
\end{tikzpicture}
\captionsetup{skip=2pt}

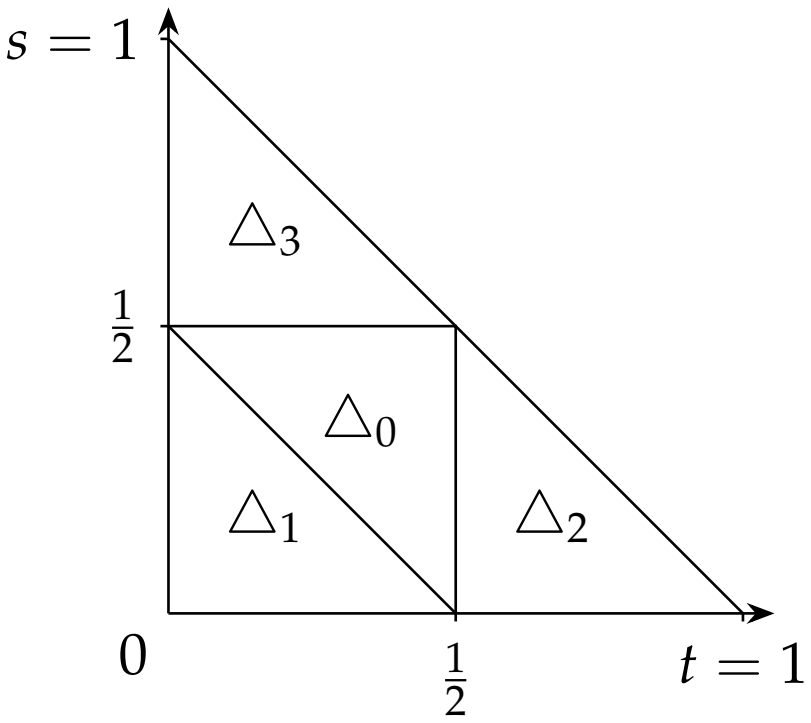
\captionof{figure}{The four monodromy triangles in $t,s>0$, $t+s<1$, cut by $t=\tfrac12$, $s=\tfrac12$ and $t+s=\tfrac12$.}
\label{fig:character_triangles}
\end{minipage}\par\smallskip

\subsection{The modulus map and the fundamental domain for \texorpdfstring{$\Gamma_0(2)$}{Gamma0(2)}}\label{subsec:marked_modulus}

Fix an attachment $(a,b,c)$ and monodromy parameters $(t,s)\in\triangle_{\kappa(a,b,c)}$. Corollary~\ref{cor:attachment_character_parity} recovers $(t_0,s_0)$, and \eqref{eqn:lengths_from_basic_character} gives the three lengths of the basic hemisphere. Make the prescribed attachments and glue the two copies along corresponding sides. This gives a spherical torus $E$ with the homology basis $(\gamma_1,\gamma_2)$ of \S\ref{subsec:character_triangles}.

We recall the correspondence between spherical tori and Lam\'e equations with unitary monodromy in Chou--Wang--Wu \cite[Proposition~2.3]{CWW25}.
\begin{lemma}[The Lam\'e parameters of an attachment]\label{lem:glued_torus_parameters}
For each attachment $(a,b,c)$, the spherical torus $E$ with origin $O$ and homology basis $(\gamma_1,\gamma_2)$ determines a unique pair $(\tau,B)\in\mathbb H\times\mathbb C$. The corresponding Lam\'e equation~\eqref{eqn:Lame} has monodromy parameters $(t,s)$.
\end{lemma}
\begin{proof}
\emph{The complex structure.} Away from $O$, stereographic projection gives holomorphic coordinates, unfolding the two adjacent pieces at each glued edge. In spherical polar coordinates $(r,\theta)$ centered at $O$, the angle $\theta$ has period $2\pi m$, where $m=2n+1$. After a rotation sending the developed vertex to zero in $\mathbb P^1$, the developing map is
\[
    F=\tan(r/2)e^{i\theta}=\xi^m,\qquad
    \xi=\bigl(\tan(r/2)\bigr)^{1/m}e^{i\theta/m}.
\]
Thus $\xi$ extends the complex structure over $O$.

\smallskip
\emph{The modulus.} Let $\varpi$ be the holomorphic one-form on $E$ normalized by $\int_{\gamma_1}\varpi=1$. By the Abel--Jacobi theorem, $E$ is identified with $E_\tau$ via
\[
    \tau=\int_{\gamma_2}\varpi\in\mathbb H,\qquad z(x)=\int_O^x\varpi\pmod{\Lambda_\tau}.
\]

\smallskip
\emph{The accessory parameter.} By M\"obius invariance, the Schwarzian derivative of $F$ is elliptic and independent of the choice of developing map. Since $F=\xi^{2n+1}$ up to rotation at $O$, its only pole is a double pole at $O$ with leading coefficient $-2n(n+1)$. Hence
\[
    -\tfrac12\{F,z\}=n(n+1)\wp(z;\tau)+B
\]
for a unique $B\in\mathbb C$. Locally where $F$ is finite and regular, the functions
\[
    \frac{F}{\sqrt{F'}},\qquad \frac{1}{\sqrt{F'}}
\]
are two independent solutions of \eqref{eqn:Lame} with quotient $F$. Finally, Corollary~\ref{cor:attachment_character_parity} gives the monodromy parameters $(t,s)$.
\end{proof}

For each attachment $(a,b,c)$, we thus obtain a map
\[
\begin{aligned}
    \triangle_{\kappa(a,b,c)} &\longrightarrow \mathbb H\times\mathbb C,\\
    (t,s) &\longmapsto \bigl(\tau_{(a,b,c)}(t,s),B_{(a,b,c)}(t,s)\bigr).
\end{aligned}
\]
We call its first component the \emph{modulus map} of the attachment.

Let $\Gamma_0(2)$ be the subgroup of $\mathrm{SL}_2(\mathbb Z)$ consisting of matrices with even lower-left entry. We use the interior of its fundamental domain bounded by the lines ${\rm Re}\,\tau=0,1$ and the semicircle joining $0$ to $1$,
\begin{equation}\label{eqn:marked_modulus_region}
    \mathcal F_0=
    \left\{\tau\in\mathbb H:
    0<{\rm Re}\,\tau<1,\quad
    \left|\tau-\tfrac12\right|>\tfrac12\right\},
\end{equation}
an open ideal triangle in $\mathbb H$. We distinguish its ideal vertices $0,1,\infty$ throughout. Translation by $1$ identifies $0$ and $1$ on the modular quotient.

Write $\tau=\tau_{(a,b,c)}(t,s)$. By the homology computation in \S\ref{subsec:character_triangles},
\[
    \int_{\gamma_1}\varpi=1,\qquad
    \int_{\gamma_2}\varpi=\tau,\qquad
    \int_{\gamma_3}\varpi=\tau-1.
\]

\begin{lemma}[Pinching a basic side]\label{lem:basic_side_pinching}
Let $\ell_i=\varepsilon$ and let $\ell_j,\ell_k$ be the other two basic lengths. Put $r_0=\tfrac14\min\{1,\ell_j,\ell_k\}$. For $2\varepsilon<r_0$, there is a constant $C_n$ depending only on $n$ such that
\[
    \frac{\bigl|\int_{\gamma_i}\varpi\bigr|^2}{{\rm Im}\,\tau}
    \leq \frac{C_n}{\log(r_0/(2\varepsilon))}.
\]
If $\ell_i/r_0\to0$, then $\tau$ tends to $\infty$, $0$, or $1$ for $i=1$, $2$, or $3$, respectively.
\end{lemma}
\begin{proof}
After the first attachment along $L_i$, the basic side becomes a glued edge of length $\varepsilon$, while the new boundary side has length $2\pi-\varepsilon$ (Figure~\ref{fig:lame_pinching_side}).

On each hemisphere let $d$ be the spherical distance to the nearest vertex. Along a glued edge it is arclength to the nearer endpoint, so these functions give a $1$-Lipschitz function on the torus. Fix a regular level $2\varepsilon<r<r_0$.

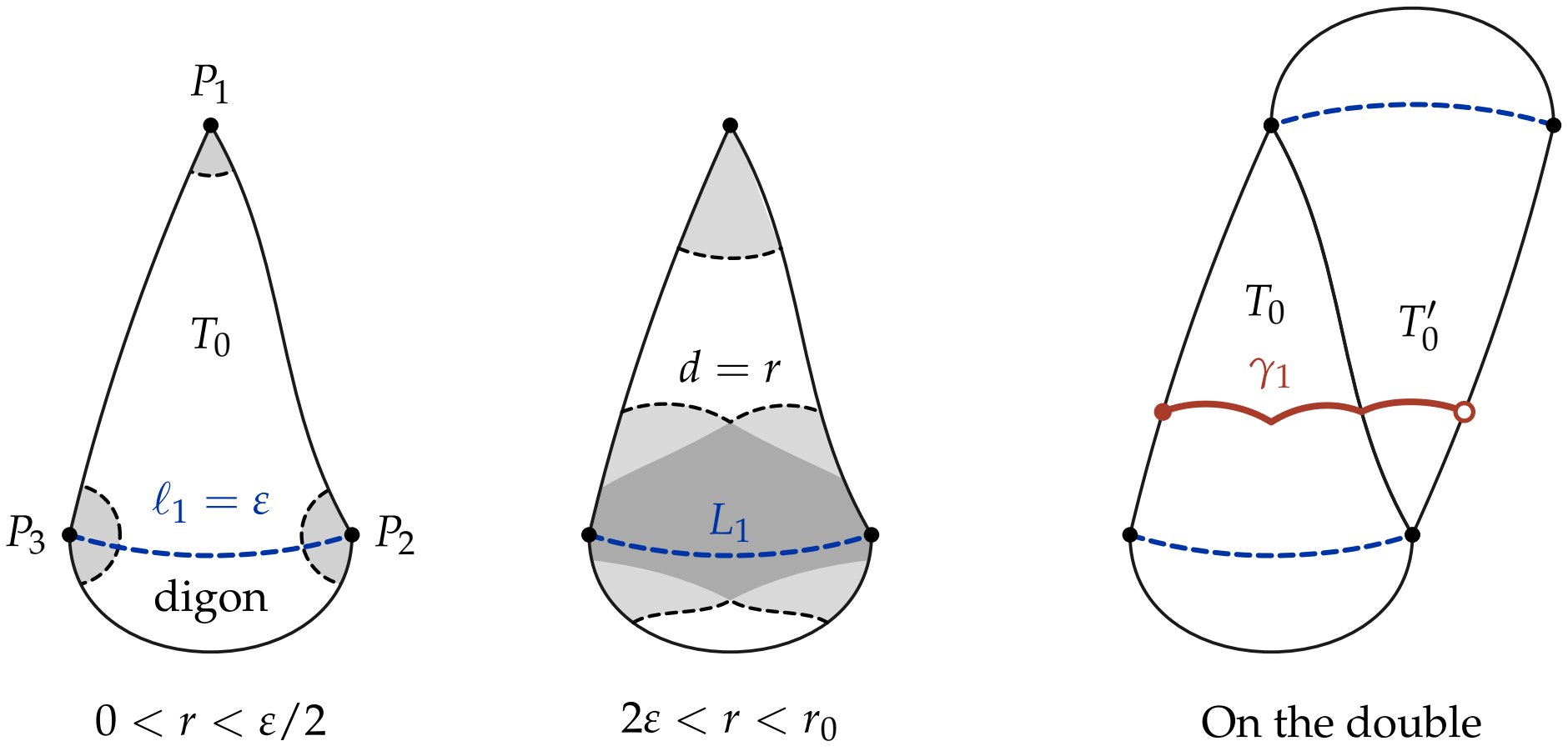
\begin{figure}[ht]
\centering
\begin{tikzpicture}[font=\small,line join=round,line cap=round,
  edge/.style={draw=black!90,line width=.72pt},
  glued/.style={draw=blue!52!teal!85!black,line width=1.14pt,dash pattern=on 3pt off 1.9pt},
  level/.style={draw=black,line width=.81pt,dash pattern=on 2.25pt off 1.68pt}]
\definecolor{firstperiod}{HTML}{A83B29}

\def\face{(0,0) .. controls (.25333,1.08333) and (.62667,2.16667) .. (1.12,3.25)
      .. controls (1.76,2.16667) and (1.6,1.08333) .. (2.24,0)
      .. controls (2.24,-1.24) and (0,-1.24) .. (0,0) -- cycle}
\def\caparc{(.7084,2.275) .. controls (.952,2.168) and (1.328,2.168) .. (1.5232,2.275)}
\def\upperarc{(.2604,.975) .. controls (.518,1.081) and (.864,1.055) .. (1.12,.894)
      .. controls (1.345,1.041) and (1.619,1.063) .. (1.8368,.975)}
\def\lowerarc{(.35,-.6975) .. controls (.53,-.58) and (.91,-.65) .. (1.12,-.52)
      .. controls (1.33,-.65) and (1.71,-.58) .. (1.89,-.6975)}
\def\outline{%
  \draw[edge] \face;
  \draw[glued] (0,0) .. controls (.68,-.22) and (1.56,-.22) .. (2.24,0);
  \foreach \p in {(0,0),(1.12,3.25),(2.24,0)}
    \fill \p circle[radius=1.75pt];}
\def\early{%
  \begin{scope}
  \clip \face;
  \foreach \p in {(0,0),(2.24,0),(1.12,3.25)}
    \filldraw[fill=black!18,level] \p circle[radius=.40];
  \end{scope}}

\def\late{%
  \begin{scope}
  \clip \face;
  \fill[black!15] \caparc
    .. controls (1.368,2.60) and (1.312,2.925) .. (1.12,3.25)
    .. controls (.972,2.925) and (.8348,2.6) .. (.7084,2.275) -- cycle;
  \fill[black!15] \upperarc
    .. controls (1.976,.65) and (2.048,.325) .. (2.24,0)
    .. controls (2.24,-.31) and (2.1,-.5425) .. (1.89,-.6975)
    .. controls (1.71,-.58) and (1.33,-.65) .. (1.12,-.52)
    .. controls (.91,-.65) and (.53,-.58) .. (.35,-.6975)
    .. controls (.14,-.5425) and (0,-.31) .. (0,0)
    .. controls (.076,.325) and (.1628,.65) .. (.2604,.975) -- cycle;
  \fill[black!33] (1.12,.894)
    .. controls (.65,.615) and (.31,.52) .. (0,.31)
    -- (0,-.20)
    .. controls (.48,-.25) and (.86,-.38) .. (1.12,-.52)
    .. controls (1.38,-.38) and (1.76,-.25) .. (2.24,-.20)
    -- (2.24,.31)
    .. controls (1.93,.52) and (1.59,.615) .. (1.12,.894) -- cycle;
  \end{scope}}
\def\dashes{%
  \draw[level] \caparc;
  \draw[level] \upperarc;
  \draw[level] \lowerarc;}
\def\letters{%
  \node[above=1pt] at (1.12,3.25) {$P_1$};
  \node[left=1pt] at (0,0) {$P_3$};
  \node[right=1pt] at (2.24,0) {$P_2$};}

\def\pair{%
  \outline
  \begin{scope}[shift={(3.36,3.25)},rotate=180]
    \outline
  \end{scope}
  \node at (1.07,1.83) {$T_0$};
  \node at (2.29,1.66) {$T'_0$};
  \draw[firstperiod,line width=1.5pt] \upperarc;
  \begin{scope}[shift={(3.36,3.25)},rotate=180]
    \draw[firstperiod,line width=1.5pt] \caparc;
  \end{scope}
  \fill[firstperiod] (.2604,.975) circle[radius=2pt];
  \draw[firstperiod,fill=white,line width=1pt] (2.6516,.975) circle[radius=2pt];}

\begin{scope}
  \early\outline\letters
  \node at (1.12,1.57) {$T_0$};
  \node[blue!52!teal!85!black] at (1.12,.26) {$\ell_1=\varepsilon$};
  \node at (1.12,-.526) {digon};
  \node at (1.12,-1.48) {$0<r<\varepsilon/2$};
\end{scope}

\begin{scope}[xshift=4.12cm]
  \late\outline\dashes
  \node[blue!52!teal!85!black] at (1.12,.095) {$L_1$};
  \node at (1.12,1.34) {$d=r$};
  \node at (1.12,-1.48) {$2\varepsilon<r<r_0$};
\end{scope}

\begin{scope}[xshift=8.41cm]
  \pair
  \node[text=firstperiod,inner sep=1pt] at (1.12,1.28) {$\gamma_1$};
  \node at (1.68,-1.48) {On the double};
\end{scope}
\end{tikzpicture}
\caption{One digon attached along $L_1$ (blue). The black dashed arcs show $d=r$. Dark gray marks the overlap of the two endpoint neighborhoods, which first meet at $2r=\varepsilon$. On the double, the middle arc of $T_0$ joins the top arc of $T'_0$. Identifying the two marked points closes the red curve in the class $\gamma_1$.}
\label{fig:lame_pinching_side}
\end{figure}

Since $r<\pi/2$, moving points along meridians toward the equator preserves each vertex half-disk of radius $r$ and fixes the glued edges. This retracts $\{d\leq r\}$ onto its equatorial arcs. Every side of length $\varepsilon$ lies entirely in this set. By \eqref{eqn:basic_hemisphere_lengths}, all other sides have length at least $4r_0$ and contribute only two end segments each.

Contracting these segments leaves a union of short loops based at $O$, including $L_i$. By \S\ref{subsec:character_triangles}, each represents $\gamma_i$ up to orientation. Thus the image of the sublevel set in torus homology is $\mathbb Z\gamma_i$. A handle would give two classes of intersection number one in this image, so the sublevel set has genus zero. Its boundary classes therefore generate its homology. Hence some component of $\{d=r\}$ represents a nonzero multiple of $\gamma_i$.

Each hemisphere vertex contributes an angle $\pi$ at $O$ and at most $\pi\sin r$ to the length of $\{d=r\}$. Summing over all vertices gives
\[
    \operatorname{Length}\{d=r\}
    \leq 2\pi(2n+1)\sin r
    \leq (4n+2)\pi r=:C_n r.
\]
Write $|\varpi|=\rho\,ds$ in spherical arclength. Cauchy--Schwarz on the component just found gives
\[
    \left|\int_{\gamma_i}\varpi\right|^2
    \leq C_n r\int_{\{d=r\}}\rho^2\,ds.
\]
Divide by $r$ and integrate. Since $d$ is 1-Lipschitz, the coarea formula gives
\[
    \left|\int_{\gamma_i}\varpi\right|^2
    \log\frac{r_0}{2\varepsilon}
    \leq C_n\operatorname{Area}_{|\varpi|^2}(E_\tau)
    =C_n\,{\rm Im}\,\tau.
\]
For $i=1$ this gives ${\rm Im}\,\tau\to\infty$ as $\varepsilon/r_0\to0$. 

For $i=2,3$, the same conclusion holds after the M\"obius transformation $\tau\mapsto 1-1/\tau$ and $\tau\mapsto 1/(1-\tau)$ respectively.

\end{proof}

\begin{lemma}[The modulus of an attachment]\label{lem:attachment_period_marking}
For every attachment $(a,b,c)$, the modulus map
\[
    \tau_{(a,b,c)}\colon\triangle_{\kappa(a,b,c)}\longrightarrow\mathcal F_0
\]
is real analytic.
\end{lemma}
\begin{proof}
\emph{Step 1. Continuity.}
As the basic lengths vary, the gluings vary smoothly and the local model at the conical singularity remains unchanged by Lemma~\ref{lem:glued_torus_parameters}. Thus we may identify nearby tori by diffeomorphisms preserving the chosen homology basis and regard their complex structures as a smooth family on a fixed differentiable torus.

By Hodge theory, the holomorphic one-form $\varpi$ with first period one depends smoothly on the parameters, and hence so does the modulus,
\[
    \int_{\gamma_1}\varpi=1,\qquad \tau=\int_{\gamma_2}\varpi.
\]
Thus the modulus varies continuously with $(t,s)$ by Corollary~\ref{cor:attachment_character_parity}.

\emph{Step 2. Exclusion of the rectangular tori.}
By \S\ref{subsec:character_triangles}, the periods $1,\tau,\tau-1$ have monodromy exponents $-s,t,t+s$, respectively. None is half-integral in the interior of any of the four triangles in Figure~\ref{fig:character_triangles}.

Suppose $\tau$ lies on one of the three sides of $\mathcal F_0$. Then two of these periods form a rectangular basis. Rescale these periods to $1,iR$ with $R>0$. The Weierstrass function $\wp$ is real and smooth on $iR/2+\mathbb R$, since
\[
    \overline{\wp(x+iR/2)}=\wp(x-iR/2)=\wp(x+iR/2).
\]
Integrating the equation against $\bar y$ for a common eigenfunction $y$ along one horizontal period shows that the accessory parameter in this basis is real. The boundary term vanishes by unitarity.

Let $(\lambda,\mu)$ be the two monodromy factors of $y$. Then $z\mapsto\overline{y(\bar z)}$ is another solution, with monodromy factors
\[
    (\bar\lambda,\overline{\mu^{-1}})=(\lambda^{-1},\mu).
\]
Since $\lambda\neq\lambda^{-1}$, this solution belongs to the other eigenline. Hence $\mu=\mu^{-1}$, a contradiction.

\emph{Step 3. Identification of the branch.}
By Lemma~\ref{lem:basic_side_pinching}, the closure of the image contains all three cusps $0,1,\infty$. Since the image is connected and avoids the three sides, it lies in $\mathcal F_0$, the only complementary component with all three cusps in its closure.

For fixed monodromy parameters the moduli in $\mathcal F_0$ are the distinct values of finitely many real-analytic branches \cite[Corollary~2.1]{Lin26}. In the rectangular convention used there, the representative is $(t,s)$ on $\triangle_0,\triangle_1,\triangle_2$ and $(1-t,1-s)$ on $\triangle_3$. By continuity and distinctness, the branch index of our attachment is locally constant, hence constant on the connected triangle.
\end{proof}

By Theorem~\ref{thm:Jacobian_nonvanishing}, each modulus map is a local real-analytic diffeomorphism. In particular, its image
\[
    \Omega_{(a,b,c)}:=\tau_{(a,b,c)}\bigl(\triangle_{\kappa(a,b,c)}\bigr)
\]
is open in $\mathcal F_0$.

\begin{remark}[Compatibility of the decompositions]\label{prop:hemisphere_attachment_compatibility}
The hemisphere decomposition in Proposition~\ref{prop:hemisphere_decomposition} agrees with the attachment construction. Indeed, choose a spherical developing map $F$ that takes one basic hemisphere onto $\{|w|<1\}$. Adjacent hemispheres develop onto opposite sides of the same equator. Thus the union of all glued edges is $\{|F|=1\}$.

By Corollary~\ref{cor:attachment_character_parity} and Lemma~\ref{lem:glued_torus_parameters}, the projective monodromy of $F$ fixes $0$ and $\infty$ and is nontrivial. Thus, after ordering the eigenlines, $F=\lambda f$ for some $\lambda\in\mathbb C^*$. Since $|F(0)|=|f(0)|=1$, we have $|\lambda|=1$. Hence
\[
    \{|F|=1\}=\{|f|=1\}=\{h=0\}.
\]

Conversely, in the unique balanced decomposition recalled in \S\ref{subsec:attachment_labels}, the homology classes $\gamma_1,\gamma_2,\gamma_3$ identify the three sides by \S\ref{subsec:character_triangles}. The opposite angles then recover the ordered attachment label by Lemma~\ref{lem:attachment_labels},
\[
    (a,b,c)=(n-\theta_1,n-\theta_2,n-\theta_3).
\]
\end{remark}

\section{Global injectivity and the boundary of a branch image}\label{sec:branch_images}

\subsection{Branchwise global injectivity}\label{subsec:branchwise_global_injectivity}

We use the Leray--Schauder degree for even solutions computed by Lin \cite{Lin26}. Write $g=\tfrac12 e^U g_0$, where $g_0=|dz|^2$ on $E_\tau$ and $\Delta_0=\Delta_{g_0}$. The curvature equation becomes
\[
    -\Delta_0 U+e^U=8\pi n\delta_0,\qquad U(z)=4n\log|z|+O(1)\quad(z\to0),
\]
where $\delta_0$ is unit mass for flat area. We take the degree on even functions after subtracting the prescribed logarithmic singularity.

By Lemma~\ref{lem:attachment_period_marking}, each attachment determines a single analytic branch over its monodromy triangle. For fixed $(\tau,t,s)$ on this branch, the scaling family of solutions is unique \cite[Theorem~0.4]{LW17}. Since $f(-z)=1/f(z)$,
\[
    \iota^*(rf)^*g_{\mathrm{FS}}=(r^{-1}f)^*g_{\mathrm{FS}},\qquad r>0.
\]
Thus the metric is even precisely when $r=1$. By Remark~\ref{prop:hemisphere_attachment_compatibility}, the even solutions with attachment $(a,b,c)$ are therefore in one-to-one correspondence with the points of $\tau_{(a,b,c)}^{-1}(\tau)$.

\begin{theorem}\label{thm:branchwise_global_injectivity}
On each branch $(a,b,c)\in\mathcal A_n$, the modulus map $\tau_{(a,b,c)}$ is a real-analytic diffeomorphism from $\triangle_{\kappa(a,b,c)}$ onto $\Omega_{(a,b,c)}$.
\end{theorem}
\begin{proof}
Fix $(a,b,c)$. By Theorem~\ref{thm:Jacobian_nonvanishing}, it suffices to prove injectivity.

The linearized equation is $\Delta_0\psi=e^U\psi$, or equivalently $\Delta_g\psi=2\psi$. By \eqref{eqn:even_friedrichs_kernel_zero}, every even solution is nondegenerate. Hence the local Leray--Schauder degrees are locally constant and have the same sign $\varepsilon\in\{+1,-1\}$ on the connected monodromy triangle.

On the open dense subset of $\Omega_{(a,b,c)}$ where the trivial critical configurations of the multiple Green function are nondegenerate, Lin's degree formula \cite[(5.10) and Lemma~5.10]{Lin26} gives
\begin{equation}\label{eqn:branch_even_degree_formula}
    1=|D_{(a,b,c)}|
    =\Big|\sum_{p\in\tau_{(a,b,c)}^{-1}(\tau)}\varepsilon\,\Big|
    =\#\tau_{(a,b,c)}^{-1}(\tau).
\end{equation}
If two distinct points had the same image, local invertibility would give two preimages throughout an open neighborhood, contradicting \eqref{eqn:branch_even_degree_formula} by density.
\end{proof}

\subsection{From spherical triangles to flat triangles}\label{subsec:flat_rescaling}

Fix an attachment $(a,b,c)$ and put $\kappa=\kappa(a,b,c)$. As we approach an interior point of an edge of $\triangle_\kappa$, exactly one basic length tends to zero. By Lemma~\ref{lem:basic_side_pinching}, shrinking $\ell_1,\ell_2,\ell_3$ gives the cusps $\infty,0,1$, respectively.

At a vertex, two basic lengths tend to zero simultaneously. Up to cyclic permutation, suppose that $\ell_1,\ell_2\to0$. Put
\[
    r=\ell_1+\ell_2,\qquad u_r=\frac{\ell_1}{r}\longrightarrow u\in[0,1].
\]
We call $u$ the \emph{direction} at the vertex. If $u=0$ or $1$, one shrinking length is negligible compared with the other, and Lemma~\ref{lem:basic_side_pinching} again gives the cusp corresponding to the shorter side.

Suppose now that $0<u<1$. Measuring equatorial arclength in units of $r$, we have
\[
    \left(\frac{\ell_1}{r},\frac{\ell_2}{r},\frac{\ell_3}{r}\right)
    \longrightarrow (u,1-u,\infty).
\]
Thus, starting at $P_2$ and following the equator clockwise, the three vertices $P_2,P_3,P_1$ have rescaled coordinates $0,u_r,1$, respectively.

This suggests replacing the basic hemisphere by the lower half-plane with boundary vertices $0,u,1$ in clockwise order. The third side consists of the two exterior rays joined at infinity.

We carry out the same attachment construction as in \S\ref{subsec:attachment_labels}, replacing each digon by a half-plane with two boundary vertices. The resulting flat triangle has the same angles \eqref{eqn:attachment_angles} as its spherical counterpart.

Write $x_i$ for the developed value of $P_i$ and use the same developed coordinates on both copies of the flat triangle. We glue the corresponding sides with endpoints $P_i,P_j$ by the Euclidean half-turn
\[
    x\longmapsto x_i+x_j-x.
\]
As in Lemma~\ref{lem:glued_torus_parameters}, unfolding the faces gives a flat developing map $f_{\mathrm{flat}}$. At a Euclidean end and at the common vertex $O$, the local coordinates are respectively
\[
    \frac{1}{f_{\mathrm{flat}}},\qquad
    \bigl(f_{\mathrm{flat}}-f_{\mathrm{flat}}(O)\bigr)^{1/(2n+1)}.
\]
Filling in the ends gives a compact torus with the same two faces, three edges and one vertex as the spherical double. Thus the same paths $\gamma_1,\gamma_2$ of \S\ref{subsec:character_triangles} give a homology basis.

For each fixed attachment and vertex, we obtain a map
\[
        (0,1)\longrightarrow\mathbb H,\qquad
        u\longmapsto\text{the modulus of the flat double}.
\]
Figure~\ref{fig:lame_direction_to_lw} illustrates this construction
for $n=1$.

\begin{center}
\begin{minipage}{\linewidth}
\centering
\begin{tikzpicture}[scale=1.2,font=\small,
    line cap=round,line join=round,
    maparrow/.style={
        -{Stealth[length=4pt,width=3.8pt]},
        line width=.55pt}]
  \definecolor{directionOne}{HTML}{235F91}
  \definecolor{directionTwo}{HTML}{A83B29}

  \node at (.92,2.96) {Basic hemisphere};
  \node at (4.74,2.96) {Rescaled half-plane};
  \node at (8.08,2.96) {Lin--Wang curve};

  \foreach \row/\idx/\ink in {1.96/1/directionOne,.24/2/directionTwo}{

    \begin{scope}[shift={(.50,\row)}]
      \fill[black!4] (0,0) circle[radius=.62];
      \draw[black!55,line width=.65pt]
          (0,0) circle[radius=.62];

      \pgfmathsetmacro{\midangle}{237+22*\idx}

      \draw[black,line width=.95pt]
          (237:.62) arc (237:303:.62);
      \draw[\ink,line width=1.40pt]
          (237:.62) arc (237:\midangle:.62);

      \foreach \t in {237,303}
        \fill (\t:.62) circle[radius=1.2pt];

      \ifnum\idx=1
        \fill[\ink] (\midangle:.62) circle[radius=1.8pt];
        \node[right,text=\ink,inner sep=1pt]
            at (.75,-.09) {$1:2$};
      \else
        \draw[\ink,fill=white,line width=.8pt]
            (\midangle:.62) circle[radius=1.8pt];
        \node[right,text=\ink,inner sep=1pt]
            at (.75,-.09) {$2:1$};
      \fi
    \end{scope}

    \begin{scope}[shift={(4.74,\row)}]
      \shade[top color=black!11,bottom color=white]
          (-1.55,-.51) rectangle (1.55,.14);

      \draw[{Stealth[length=3pt,width=2.6pt]}-{Stealth[length=3pt,width=2.6pt]},
          black!65,line width=.55pt]
          (-1.64,.14)--(1.64,.14);

      \draw[black,line width=.9pt]
          (-1,.14)--(1,.14);

      \pgfmathsetmacro{\middle}{-1+2*\idx/3}

      \draw[\ink,line width=1.40pt]
          (-1,.14)--(\middle,.14);

      \foreach \x/\lab in {-1/0,1/1}{
        \fill (\x,.14) circle[radius=1.2pt];
        \node[above,inner sep=3pt] at (\x,.14) {$\lab$};
      }

      \ifnum\idx=1
        \fill[\ink] (\middle,.14) circle[radius=1.9pt];
        \node[above,text=\ink,inner sep=3pt]
            at (\middle,.14) {$1/3$};
      \else
        \draw[\ink,fill=white,line width=.85pt]
            (\middle,.14) circle[radius=1.9pt];
        \node[above,text=\ink,inner sep=3pt]
            at (\middle,.14) {$2/3$};
      \fi
    \end{scope}
  }

  \draw[maparrow] (1.82,1.11)--(2.84,1.11)
      node[midway,above=3pt] {$\times\,1/r$};
  \draw[maparrow] (6.49,1.11)--(7.27,1.11)
      node[midway,above=3pt] {glue};

  \begin{scope}[shift={(7.36,-.33)},x=1.55cm,y=1.49cm]
    \draw[black!36,line width=.5pt]
        (0,1.96)--(0,0)
        arc[start angle=180,end angle=0,radius=.5]
        -- (1,1.96);

    \node[below,inner sep=2pt] at (0,0) {$0$};
    \node[below,inner sep=2pt] at (1,0) {$1$};

    \draw[line width=.85pt,-{Stealth[length=4pt,width=3.7pt]}]
      plot[smooth,tension=.8] coordinates {
        (0,0) (.011314,.15) (.031750,.25)
        (.063014,.35) (.104500,.45)
        (.153012,.55) (.178339,.60)
        (.228114,.70) (.278112,.809503)
        (.314473,.90) (.349137,1)
        (.379601,1.104911) (.402513,1.20)
        (.438577,1.40) (.462095,1.60)
        (.478144,1.82) (.484341,1.95)
      };

    \node[right,inner sep=2pt] at (.49,1.94) {$\infty$};

    \fill[directionOne]
        (.379601,1.104911) circle[radius=2pt];
    \draw[directionTwo,fill=white,line width=.85pt]
        (.278112,.809503) circle[radius=2pt];
  \end{scope}
\end{tikzpicture}

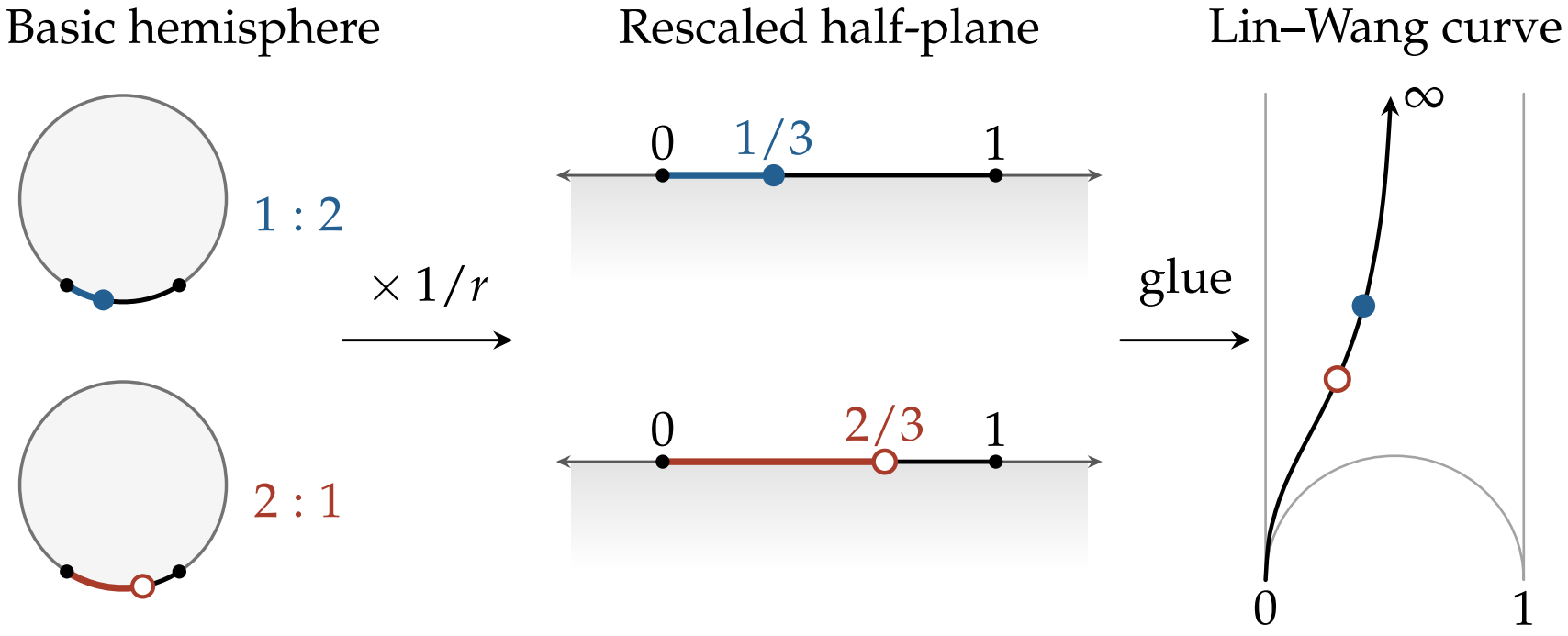
\captionof{figure}{Two directions at the same vertex for $n=1$.
The side ratios $\ell_1:\ell_2=1:2$ and $2:1$ give $u=1/3$ and
$u=2/3$, respectively. Matching symbols indicate the corresponding
moduli of the flat doubles, computed from
\cite[\S11]{EGMP22}.}\label{fig:lame_direction_to_lw}
\end{minipage}
\end{center}

We now show that the modulus obtained by this flat construction agrees with the limit of the spherical moduli.

\begin{lemma}[The flat limit at a vertex]\label{lem:flat_vertex_limit}
Suppose that
\[
    \ell_1,\ell_2\longrightarrow0,\qquad
    \frac{\ell_1}{\ell_1+\ell_2}\longrightarrow u\in(0,1).
\]
Then the modulus converges to that of the corresponding flat double.
\end{lemma}
\begin{proof}
We first show that the spherical gluings converge to the flat gluings after a suitable conformal change of coordinates.

\emph{Step 1. Rescaling the gluings.}
On each hemisphere take clockwise arclength $\theta$ on the equator, starting at $P_2$ on the basic hemisphere and at a fixed endpoint on each digon. Each digon has a short arc of length $\ell_1,\ell_2$ or $r$. Thus the vertex coordinates $\theta$ can be chosen $O(r)$ with distinct limits on each face after division by $r$.

In the unit disk with $w=e^{-i\theta}$ on its boundary, the map
\[
    x=\frac{2i}{r}\frac{w-1}{w+1}
     =\frac{2}{r}\tan\frac{\theta}{2}
     \quad\text{on the circle}
\]
takes the disk conformally onto the lower half-plane. On the basic hemisphere the three vertices tend to $0,u,1$.

Each gluing reverses arclength, say $\theta'=\delta_r-\theta$. The tangent subtraction formula gives
\[
    x'=J_r(x)=\frac{a_r-x}{1+r^2a_rx/4},
    \qquad a_r=\frac{2}{r}\tan\frac{\delta_r}{2}.
\]
Since $\delta_r$ is the sum of two matched endpoint coordinates, $a_r$ has a finite limit $a_0$. Thus $J_r$ converges smoothly as a M\"obius transformation to the half-turn $J_0(x)=a_0-x$. These are precisely the flat gluings.

\emph{Step 2. Convergence of the moduli.}
The convergence of the M\"obius gluings gives convergent local charts by unfolding, using $1/x$ at infinity and the $(2n+1)$-st root of the centered developing map at $O$.

With the same homology basis $(\gamma_1,\gamma_2)$, the period integrals converge by the Hodge theory argument in Lemma~\ref{lem:attachment_period_marking}.
\end{proof}

\subsection{The boundary extension and the three Lin--Wang curves}\label{subsec:lin_wang_boundary}

\begin{definition}[Lin--Wang curves of an attachment]\label{def:attachment_lin_wang_curves}
At each vertex of $\triangle_\kappa$, the moduli of the flat doubles in Lemma~\ref{lem:flat_vertex_limit} as $u$ varies over $(0,1)$ form a \emph{Lin--Wang curve} of $(a,b,c)$. Indexing the three curves by the cusp labels of the two incident sides, we write
\[
    \mathrm{LW}_{(a,b,c)}
    =\mathrm{LW}_{(a,b,c)}^{\infty0}
    \cup\mathrm{LW}_{(a,b,c)}^{01}
    \cup\mathrm{LW}_{(a,b,c)}^{1\infty}.
\]
\end{definition}

Replace each vertex of $\triangle_\kappa$ by its closed interval of inward directions $0\leq u\leq1$. By Lemma~\ref{lem:basic_side_pinching}, the limiting modulus is constant along each original side of the resulting hexagon $\widetilde{\triangle}_\kappa$. Collapsing each such side to a point gives the \emph{polar compactification} $\hat{\triangle}_\kappa$ of $\triangle_\kappa$ (Figure~\ref{fig:lame_truncated_character}).

\begin{center}
\begin{minipage}{\linewidth}
\centering
\begin{tikzpicture}[font=\small,line cap=round,line join=round,
    old/.style={line width=.75pt,dash pattern=on 3.25pt off 2.42pt},
    cut/.style={line width=1pt}]

  \coordinate (a) at (0,2.52);
  \coordinate (b) at (1.31,2.52);
  \coordinate (c) at (2.52,1.31);
  \coordinate (d) at (2.52,0);
  \coordinate (e) at (1.31,0);
  \coordinate (f) at (0,1.31);

  \draw[old] (a)--(b)
      node[midway,above=3pt] {cusp $\infty$};
  \draw[old] (c)--(d)
      node[midway,right=4pt] {cusp $0$};
  \draw[old,dash pattern=on 3.25pt off 2.2pt] (e)--(f)
      node[midway,below left=1pt] {cusp $1$};

  \draw[cut] (f)--(a)
      node[midway,left=4pt] {$\mathrm{LW}^{1\infty}$};
  \draw[cut] (b)--(c)
      node[midway,above right=1pt] {$\mathrm{LW}^{\infty0}$};
  \draw[cut] (d)--(e)
      node[midway,below=4pt] {$\mathrm{LW}^{01}$};

  \node at (1.32,1.32) {$\widetilde{\triangle}_0$};

  \draw[->,>=stealth,line width=.7pt] (4.25,1.30)--(5.55,1.30);

  \begin{scope}[shift={(6.12,-.55)},x=2.45cm,y=2.45cm]

    \draw[black!40,line width=.5pt] (0,1.5)--(0,0)
        arc[start angle=180,end angle=0,radius=.5]--(1,1.5);

    \def\LWpath{(.45163,1.5)
      .. controls (0.43607,1.36667) and (0.41375,1.23333) .. (0.3783,1.1)
      .. controls (0.34463,0.97333) and (0.29771,0.84667) .. (0.23768,0.72)
      .. controls (0.20766,0.65667) and (0.17458,0.59333) .. (0.14298,0.53)
      .. controls (0.10806,0.46) and (0.07592,0.39) .. (0.05249,0.32)
      .. controls (0.0168,0.21333) and (0,0.10667) .. (0,0)
      .. controls (0,0.11667) and (0.02065,0.23327) .. (0.05958,0.33954)
      .. controls (0.08739,0.41545) and (0.1251,0.48636) .. (0.17385,0.54449)
      .. controls (0.2109,0.58867) and (0.25425,0.62512) .. (0.30049,0.65138)
      .. controls (0.33457,0.67072) and (0.37008,0.68458) .. (0.40514,0.69322)
      .. controls (0.43757,0.70121) and (0.46958,0.70476) .. (0.5,0.70476)}

    \foreach \dirsign/\xbase in {1/0,-1/1}{
      \begin{scope}[shift={(\xbase,0)},xscale=\dirsign]
        \fill[black!12] \LWpath -- (.5,1.5) -- cycle;
        \draw[line width=1pt] \LWpath;
      \end{scope}
    }

    \node[below=1pt] at (0,0) {$0$};
    \node[below=1pt] at (1,0) {$1$};

    \draw[line width=.75pt] (.477,1.526)--(.523,1.526);
    \node[above=1.7pt] at (.5,1.526) {$\infty$};

  \end{scope}
\end{tikzpicture}

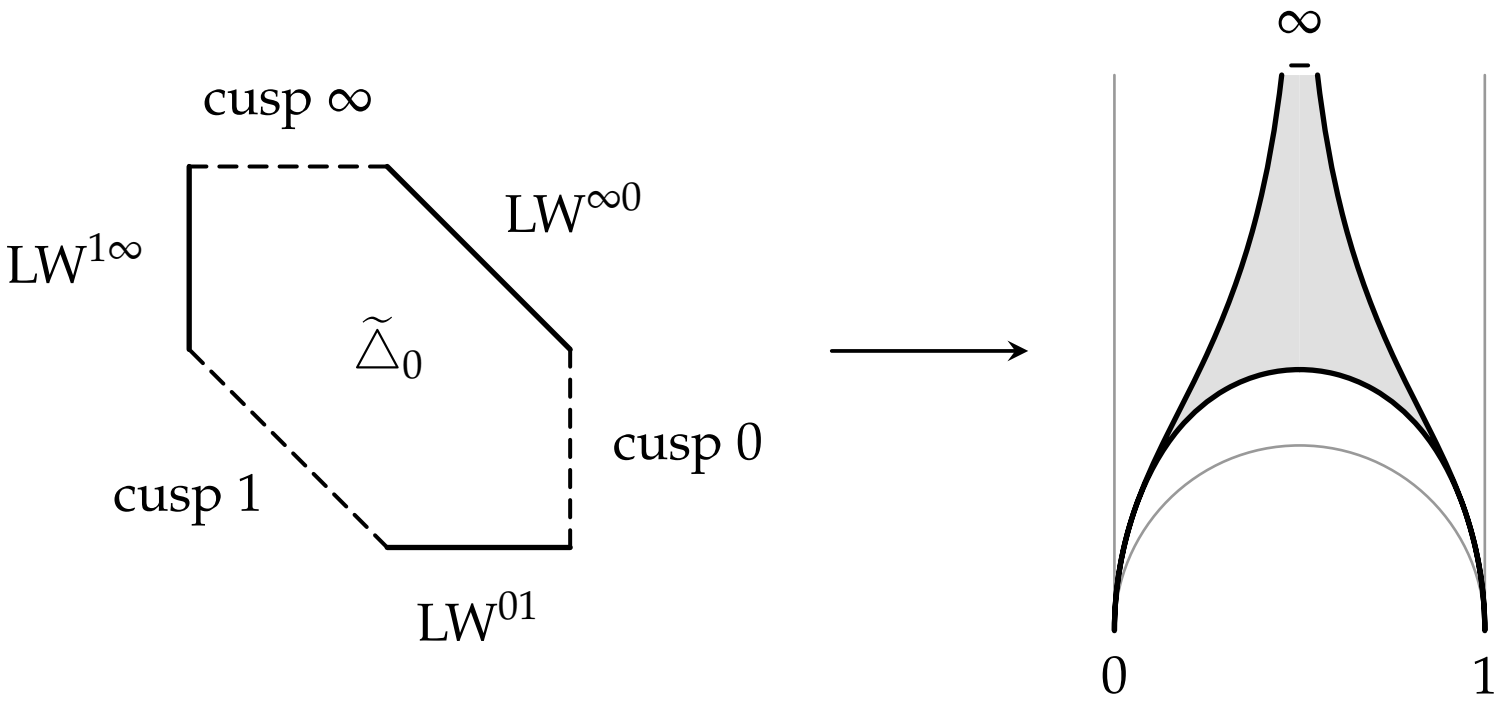
\captionof{figure}{The truncated monodromy triangle and its image for $n=1$. Each dashed side collapses to a cusp. The interiors of the three solid segments map onto the Lin--Wang curves bounding the shaded moduli triangle.}\label{fig:lame_truncated_character}
\end{minipage}
\end{center}

We first identify the developing map of the flat double with the flat developing map constructed in \S\ref{subsec:two_periods}, up to translation and scaling.

A closed path on the flat double crosses between the two copies an even number of times. For two successive crossings along $P_iP_j$ and $P_jP_k$, the corresponding half-turns give
\[
    x\longmapsto x_i+x_j-x\longmapsto x+x_k-x_i.
\]
Thus the monodromy of $f_{\mathrm{flat}}$ consists of translations, and $df_{\mathrm{flat}}$ is elliptic.

By the Schwarzian calculation of Lemma~\ref{lem:glued_torus_parameters}, the function $1/\sqrt{f_{\mathrm{flat}}'}$ solves the Lam\'e equation with monodromy factors in $\{1,-1\}$. Thus $B$ is a spectral root by Lemma~\ref{lem:reflected_eigenfunctions}, and this solution is a constant multiple of $v$. Consequently,
\[
    df_{\mathrm{flat}}=A\,\frac{dz}{v^2},\qquad A\in\mathbb C^*,
\]
so its periods agree with $K_1,K_2$ of \S\ref{subsec:two_periods} up to a common factor.

\begin{lemma}[The boundary period coordinate]\label{lem:boundary_period_coordinate}
The period ratio of the flat limit extends to a homeomorphism
\[
    \frac{K_2}{K_1}\colon
    \partial\hat{\triangle}_\kappa
    \longrightarrow\mathbb R\cup\{\infty\},
\]
taking each collapsed side to its labelled cusp. Here $\mathbb R\cup\{\infty\}$ denotes the one-point compactification of $\mathbb R$. For an interior direction at a vertex $(t_*,s_*)$, we have
\begin{equation}\label{eqn:boundary_monodromy_direction}
    \frac{K_2}{K_1}
    =-\lim\frac{t-t_*}{s-s_*}.
\end{equation}
\end{lemma}
\begin{proof}
All three vertices are identified with $O$ on the torus. Lift the two oriented sides from $P_3$ to $P_2$ and $P_1$ to the universal cover $\mathbb C$, starting at $0$. By the homology classes in \eqref{eqn:side_homology_classes}, the lifted vertices are
\[
    \widetilde P_3=0,\qquad \widetilde P_2=1,\qquad \widetilde P_1=\tau.
\]
In the developed coordinates of \S\ref{subsec:flat_rescaling}, we have $x_i=f_{\mathrm{flat}}(\widetilde P_i)$. Hence
\[
    x_2-x_3=AK_1,\qquad x_1-x_3=AK_2,\qquad \frac{K_2}{K_1}=\frac{x_1-x_3}{x_2-x_3}.
\]

When $\ell_1,\ell_2$ shrink, we have $(x_1,x_2,x_3)=(1,0,u)$. Cyclic permutation gives
\begin{equation}\label{eqn:flat_ratio_directions}
    \begin{array}{c|ccc}
        \text{Shrinking sides}&(1,2)&(2,3)&(3,1)\\ \hline
        \displaystyle\frac{K_2}{K_1}
        &-\dfrac{1-u}{u}&u&\dfrac{1}{1-u}\\[6pt]
        \text{Range}&(-\infty,0)&(0,1)&(1,\infty)
    \end{array}
\end{equation}
The three intervals fit together to give the asserted homeomorphism.

Finally, the translations and simultaneous sign change in Corollary~\ref{cor:attachment_character_parity} cancel in the quotient in \eqref{eqn:boundary_monodromy_direction}. The length formulas \eqref{eqn:lengths_from_basic_character} give the same three values as in \eqref{eqn:flat_ratio_directions}.
\end{proof}

Consider $\mathcal F_0^*=\mathcal F_0\cup\{0,1,\infty\}\subset\widehat{\mathbb C}$ and write $\partial_X$ for the boundary relative to $X$.

\begin{theorem}[Boundary extension and the three Lin--Wang curves]\label{thm:lin_wang_boundary}
The modulus map extends continuously to
\[
    \hat{\tau}_{(a,b,c)}\colon\hat{\triangle}_\kappa\longrightarrow\mathcal F_0^*.
\]
It takes each collapsed side to its labelled cusp and each open interval of directions onto its Lin--Wang curve. These curves are pairwise disjoint, and
\[
    \begin{aligned}
        \partial_{\mathcal F_0}\Omega_{(a,b,c)}
        &=\mathrm{LW}_{(a,b,c)},\\
        \partial_{\mathcal F_0^*}\Omega_{(a,b,c)}
        &=\mathrm{LW}_{(a,b,c)}\cup\{0,1,\infty\}.
    \end{aligned}
\]
\end{theorem}
\begin{proof}
\emph{Step 1. Exclusion of the rectangular tori.} By Lemmas~\ref{lem:attachment_period_marking} and~\ref{lem:flat_vertex_limit}, every interior direction gives a finite modulus in $\overline{\mathcal F_0}$. We claim that it lies in $\mathcal F_0$.

Otherwise, two side classes form a rectangular basis. Rescale its periods to $1,iR$, with $R>0$. Horizontal integration as in Lemma~\ref{lem:attachment_period_marking} gives $B\in\mathbb R$ in this basis, since the monodromy factors of $v$ are signs.

Conjugation therefore preserves the unique common eigenline, so $\overline{v(\bar z)}$ is a constant multiple of $v(z)$. Since conjugation fixes the horizontal cycle and reverses the vertical one, the ratio of the corresponding flat periods is purely imaginary. This contradicts Lemma~\ref{lem:boundary_period_coordinate}, since the three side periods $K_1,K_2,K_2-K_1$ are nonzero and collinear.

\smallskip
\emph{Step 2. The boundary image.} Lemmas~\ref{lem:basic_side_pinching} and~\ref{lem:flat_vertex_limit} give a unique limit at every boundary point of $\widetilde{\triangle}_\kappa$. Thus the modulus map extends continuously to the hexagon. Since the extension is constant on each original side, it descends to $\hat{\triangle}_\kappa$.

By compactness and density, its image is $\overline{\Omega}_{(a,b,c)}$. No boundary point can map into $\Omega_{(a,b,c)}$, since the continuous inverse in Theorem~\ref{thm:branchwise_global_injectivity} would then take an approaching sequence back to an interior point. The two boundary formulas now follow from Definition~\ref{def:attachment_lin_wang_curves}.

\smallskip
\emph{Step 3. Disjointness.} Suppose two points on different open intervals have the same image. Joining them by a simple arc through the interior gives a Jordan curve in $\mathcal F_0$ by Theorem~\ref{thm:branchwise_global_injectivity} and Step~2. By openness and interior injectivity, one of the two regions cut off by the arc maps into the bounded component. This is impossible, since each region has a collapsed side in its closure (Figure~\ref{fig:lame_truncated_character}), whereas the bounded component is relatively compact in $\mathbb H$.
\end{proof}

\begin{corollary}[Homeomorphism and boundary regularity]\label{cor:branch_closure_homeomorphism}
The extended modulus map
\[
    \hat{\tau}_{(a,b,c)}\colon\hat{\triangle}_\kappa\longrightarrow\overline{\Omega}_{(a,b,c)}
\]
is a homeomorphism. Its restriction to each open interval of directions is real analytic.
\end{corollary}
\begin{proof}
By Theorem~\ref{thm:lin_wang_boundary}, it suffices to establish injectivity on each open interval of directions. The monodromy parameter of the flat limit is the period ratio $K_2/K_1$. On the branch identified in Lemma~\ref{lem:attachment_period_marking}, Lin \cite[Theorem~1.3]{Lin26} shows that this ratio is a single-valued function of $\tau$ on each arc. Since it is a nonconstant fractional linear function of $u$, the modulus uniquely determines the direction. The homeomorphism follows by compactness.

Since $u$ is a local complex coordinate for the labelled flat triangle and doubling is holomorphic \cite[\S4]{EGMP22}, the modulus $\tau(u)$ is real analytic.
\end{proof}

\begin{remark}[Regularity of the boundary map]\label{rem:branch_boundary_regularity}
At a simple spectral root, $B$ depends holomorphically on $\tau$. By Lemma~\ref{lem:product_flat_periods}, so does
\[
    \frac{K_2}{K_1}=\frac{I_2}{I_1}.
\]
Hence Lemma~\ref{lem:boundary_period_coordinate} gives a real-analytic inverse locally. In fact, the disjointness result announced in Remark~\ref{rem:lw_transcendence}, implies that
\[
    \frac{d\tau}{du}\neq0
\]
on every open interval of directions.
\end{remark}

\subsection{Lin--Wang curves and degeneracy of the multiple Green function}\label{subsec:green_periods}

We have defined the Lin--Wang curves by the geometry of the flat limit. We now compare this description with the degeneracy locus of the multiple Green function.

Let $G$ be the mean-zero Green function on $E_\tau$ with pole at $0$, and put
\[
    G_n(z_1,\ldots,z_n)=n\sum_{i=1}^n G(z_i)-\sum_{i<j}G(z_i-z_j)
\]
for distinct nonzero $z_i$. A critical configuration is \emph{trivial} if negation preserves $\{z_1,\ldots,z_n\}$. For $n=1$ these are the three nonzero half-periods.

Up to permutation, the trivial critical configurations $\mathbf z$ are precisely the zero sets of the Lam\'e functions $v$ at spectral roots \cite[\S2]{LW20}. The integrand defining the primitive $L_{\mathbf z}$ of Lin and Wang and $1/v^2$ are elliptic functions with the same divisor. Thus their quasi-periods $\chi_j$ agree with $K_j$ up to a common factor.

The analytic adjunction formula (Hessian formula) of Lin and Wang, together with their expression for the bubbling invariant \cite[(3.18), Theorem~4.1]{LW20}, gives
\begin{equation}\label{eqn:lw_signed_area}
    \det D^2G_n(\mathbf z)=(-1)^n c_{\mathbf z}\,{\rm Im}(\overline{K_1}K_2),\qquad c_{\mathbf z}\geq0,
\end{equation}
where $c_{\mathbf z}=0$ precisely when the corresponding spectral root is multiple. The opposite sign for $G_n$ in their convention gives the same determinant in real dimension $2n$.

By Lemma~\ref{lem:product_flat_periods}, at a spectral root $B_0$,
\[
    I_j(B_0)=\frac14\partial_B Q(B_0)K_j(B_0).
\]
Combining this with \eqref{eqn:lw_signed_area}, we obtain, at \emph{every} spectral root,
\begin{equation}\label{eqn:green_product_periods}
    \det D^2G_n(\mathbf z)=0
    \quad\Longleftrightarrow\quad
    {\rm Im}\!\left(\overline{I_1(B_0)}I_2(B_0)\right)=0.
\end{equation}
Thus the same period determinant that governs local injectivity in \S\ref{sec:rigidity} also detects degeneracy of the trivial critical configurations.

Since the flat periods cannot both vanish (\S\ref{subsec:two_periods}), the preceding identity and Lemma~\ref{lem:product_flat_periods} give the following descriptions of the degeneracy locus $\mathcal D_n$ and the multiple spectral root locus $\mathcal M_n$, respectively,
\[
\begin{aligned}
    \mathcal D_n&=\left\{\tau\in\mathcal F_0:{\rm Im}\!\left(\overline{I_1}I_2\right)=0\right\},\\
    \mathcal M_n&=\left\{\tau\in\mathcal F_0:I_1=I_2=0\right\},
\end{aligned}
\]
where each condition holds at some spectral root. In the notation of Definition~\ref{def:attachment_lin_wang_curves}, put
\[
    \mathrm{LW}_n:=\bigcup_{(a,b,c)\in\mathcal A_n}\mathrm{LW}_{(a,b,c)}.
\]

\begin{proposition}[Degeneracy locus of the multiple Green function]\label{prop:green_flat_locus}
We have
\[
    \mathcal D_n=\mathcal M_n\cup\mathrm{LW}_n.
\]
Moreover, $\mathcal M_n$ is finite, and every point of $\mathcal M_n\setminus\mathrm{LW}_n$ is isolated in $\mathcal D_n$.
\end{proposition}
\begin{proof}
Since $\mathcal M_n\subseteq\mathcal D_n$ and the two period pairs are proportional at every simple spectral root, it suffices to show that
\[
    \mathrm{LW}_n=\left\{\tau\in\mathcal F_0:{\rm Im}\!\left(\overline{K_1}K_2\right)=0\text{ at some spectral root}\right\}.
\]
One inclusion follows from Lemma~\ref{lem:boundary_period_coordinate}.

Conversely, suppose the flat periods are collinear. By the description of Eremenko et al.~\cite[\S10--11]{EGMP22}, the corresponding flat torus is the double of a balanced flat triangle with integral angles. Such a triangle is obtained by the half-plane attachment of \S\ref{subsec:flat_rescaling}. Since the cyclic labellings of the vertices give all representatives of this torus in $\mathcal F_0$, we may choose a labelling for which the modulus of the flat double is $\tau$. Thus $\tau$ lies on a Lin--Wang curve of the resulting attachment and hence belongs to $\mathrm{LW}_n$.

Finally, $\operatorname{disc}_B Q_n$ is a nonzero modular form by Chai--Lin--Wang~\cite[Theorem~7.4]{CLW15}, so $\mathcal M_n$ is finite. By Corollary~\ref{cor:branch_closure_homeomorphism}, $\mathrm{LW}_n$ is closed in $\mathcal F_0$ since its finitely many arcs end at cusps. Thus every point of $\mathcal M_n\setminus\mathrm{LW}_n$ is isolated in $\mathcal D_n$.
\end{proof}

\begin{remark}[An arithmetic property of the Lin–Wang curves]\label{rem:lw_transcendence}
In subsequent work, assuming the period theorem of OpenAI \cite[Theorem~7.3]{OAI}, we show that every point of a Lin--Wang curve has transcendental modular invariant. More precisely,
\[
    j(\mathrm{LW}_n)\cap\overline{\mathbb Q}=\varnothing.
\]
The argument relies on the period interpretation of the Lin--Wang curves developed above.

On the other hand, the modular invariants of points in $\mathcal M_m$ are algebraic. Hence, for all $m,n\geq1$,
\[
    \mathcal M_m\cap\mathrm{LW}_n=\varnothing.
\]
In particular, when $m=n$, the union in Proposition~\ref{prop:green_flat_locus} is disjoint,
\[
    \mathcal D_n=\mathcal M_n\sqcup\mathrm{LW}_n.
\]

Since the arithmetic of the Lin--Wang curves is beyond the scope of this paper, we postpone the proof, together with further investigations of their geometry, to subsequent work.
\end{remark}

\section{Branchwise cusp limits of the Lin--Wang curves}\label{sec:marked_cusp_limits}

For a generic elliptic curve, there are $2n+1$ Lam\'e functions up to scaling. On the other hand, there are $\binom{n+1}{2}$ hemisphere attachments, each giving two Lin--Wang curves ending at $\infty$. How are these two collections related?

Recall from \S\ref{subsec:lin_wang_boundary} that each flat triangle determines both a modulus and a Lam\'e function. Thus each Lin--Wang end determines a spectral branch near the cusp. Interestingly, several Lin--Wang ends may correspond to the same spectral branch.

More precisely, write $q=e^{\pi i\tau}$ and $X=\wp(z;\tau)$. We will see that a spectral branch $B=B(q)$ on which $f_{\mathrm{flat}}(\tau)-\tau$ has a pole of order $k\geq1$ corresponds to exactly one Lin--Wang end from each of the $k$ attachments
\[
    (n-k,0,k-1),\quad(n-k,1,k-2),\quad\ldots,\quad(n-k,k-1,0).
\]
The same integer admits three interpretations:
\[
    \underbrace{b+c+1}_{\text{Attachment}}
    =
    \underbrace{-\operatorname{ord}_{q=0}\bigl(f_{\mathrm{flat}}(\tau)-\tau\bigr)}_{\text{Flat periods}}
    =
    \underbrace{\operatorname{ord}_{X=-\pi^2/3}\widehat{\Phi}_n(X;B(0),0)}_{\text{Spectral degeneration}}.
\]
The last quantity is the vanishing order of the limiting symmetric product at the node of the degenerating elliptic curve. We establish the second equality in \S\ref{subsec:cusp_angle_coordinates} and the first in \S\ref{subsec:branch_cusp_limits}. The other cusps are treated by a change of homology basis.

\subsection{Spectral degeneration and the flat periods}\label{subsec:cusp_angle_coordinates}

\begin{definition}[The labelled curve of Lam\'e functions]\label{def:labelled_lame_curve}
Write $[v]$ for a Lam\'e function up to scaling and $\mathbf p=(p_1,p_2,p_3)$ for the ordered nonzero half-periods. The moduli space of $(E_\tau;\mathbf p)$ is identified with $\mathbb P^1\setminus\{0,1,\infty\}$ by the modular lambda function.

We denote by $\mathbf H_n$ the smooth compactification of the curve of triples $(E_\tau;\mathbf p,[v])$. In the coordinates of Section~\ref{sec:monodromy}, its defining equation is
\[
    Q_n(B,\tau)=0.
\]
The projection $\sigma_n$ is given away from the cusps by
\begin{equation}\label{eqn:labelled_lame_projection}
    \sigma_n\colon\mathbf H_n\longrightarrow\mathbb P^1,\qquad
    (E_\tau;\mathbf p,[v])\longmapsto(E_\tau;\mathbf p).
\end{equation}
\end{definition}

Each Lin--Wang curve lifts naturally to the labelled curve of Lam\'e functions,
\[
    (0,1)\longrightarrow\mathbf H_n,\qquad
    u\longmapsto\bigl(E_{\tau(u)};\mathbf p,[v_u]\bigr).
\]

By Eremenko, Gabrielov, Mondello and Panov \cite[\S8]{EGMP22}, the projection $\sigma_n$ is unramified over the three cusps. At infinity this also follows directly from Schwarz reflection.

By Proposition~\ref{prop:green_flat_locus}, for sufficiently large $Y$, the $2n+1$ spectral roots are simple and can be labelled holomorphically as $B_j(\tau)$ on the half-plane ${\rm Im}\,\tau>Y$. By the rectangular argument in Theorem~\ref{thm:lin_wang_boundary}, each branch is real on the lines ${\rm Re}\,\tau=0,1$. Schwarz reflection in these two lines gives
\[
    B_j(\tau+2)=B_j(\tau).
\]
Thus each branch is single-valued in $q$. Since $g_2,g_3$ are holomorphic at $q=0$, the monic spectral equation bounds its roots there. Hence each branch extends holomorphically to $q=0$.

Near the cusp, each lifted Lin--Wang end therefore lies on a single spectral branch. We now fix an arbitrary spectral branch $B=B(q)$.

Recall that the symmetric product is a polynomial in $X=\wp(z;\tau)$. Choosing its scale so that this polynomial is monic, we write
\[
    \Phi_n(z;B,\tau)=\widehat{\Phi}_n(X;B,q),\qquad
    \deg_X\widehat{\Phi}_n=n.
\]
We first study its degeneration as $q\to0$.
\begin{lemma}[The nodal limit]\label{lem:lame_nodal_limit}
For $0 \leq k \leq n$, let
\[
    B_k^0=\pi^2\left(\frac{n(n+1)}{3}-k^2\right).
\]
With the symmetric product monic in $X$, the limiting spectral polynomial is
\[
    Q_n^0(B):=\lim_{q\to0}Q_n(B,\tau)
    =\frac{4}{((2n-1)!!)^4}(B-B_0^0)\prod_{k=1}^n(B-B_k^0)^2.
\]
Moreover,
\[
    \operatorname{ord}_{X=-\pi^2/3}\widehat{\Phi}_n(X;B_k^0,0)=k.
\]
\end{lemma}
\begin{proof}
As $q\to0$, we have
\[
    g_2\longrightarrow\frac{4\pi^4}{3},\qquad
    g_3\longrightarrow\frac{8\pi^6}{27}.
\]
Since the coefficients of the monic symmetric product are polynomial in $B,g_2,g_3$, we may specialize to $q=0$. Putting $U=X+\pi^2/3$, the limiting elliptic cubic becomes
\[
    (U')^2=4U^2(U-\pi^2).
\]
Write
\[
    \widehat{\Phi}_n(X;B,0)=\sum_{j=0}^n c_j(B)U^j,\qquad c_n=1.
\]
Substituting into the symmetric-product equation of \S\ref{sec:monodromy} and comparing coefficients gives the Frobenius recurrence
\begin{equation}\label{eqn:nodal_recurrence}
    c_j=-\frac{2(j+1)(B-B_{j+1}^0)}
    {(2j+1)(n-j)(n+j+1)}c_{j+1},\qquad 0\leq j<n.
\end{equation}
In particular,
\[
    c_0(B)=\frac{(-1)^n}{((2n-1)!!)^2}\prod_{k=1}^n(B-B_k^0).
\]
Since both $U'$ and $U''$ vanish at the node, evaluating the spectral identity there gives
\begin{equation}\label{eqn:spectral_polynomial_node}
    Q_n^0(B)=4(B-B_0^0)c_0(B)^2,
\end{equation}
which proves the factorization.

At $B=B_k^0$, the same recurrence gives $c_j=0$ for $j<k$ and $c_k\neq0$, proving the vanishing order.
\end{proof}
We now relate the vanishing order of the symmetric product at the node to the pole order of the flat period ratio.
When $K_1\neq0$, choose the flat developing map of \S\ref{subsec:two_periods} so that
\[
    f_{\mathrm{flat}}(0)=0,\qquad
    f_{\mathrm{flat}}(1)=1,\qquad
    f_{\mathrm{flat}}(\tau)=\frac{K_2}{K_1}.
\]
By Lemma~\ref{lem:product_flat_periods},
\begin{equation}\label{eqn:cusp_period_map}
    f_{\mathrm{flat}}(\tau)-\tau
    =\frac{K_2-\tau K_1}{K_1}
    =\frac{I_2-\tau I_1}{I_1}.
\end{equation}
Integrating $z\Phi_n(z)\,dz$ along the positively oriented boundary of a fundamental parallelogram containing the origin in its interior, we obtain
\begin{equation}\label{eqn:cusp_residue_identity}
    I_2-\tau I_1=2\pi i\,{\rm Res}_{z=0}\bigl(z\Phi_n(z)\,dz\bigr).
\end{equation}
Since $B=B(q)$ extends holomorphically to $q=0$, so does the right-hand side by the Laurent expansion of $\wp$ at the origin. The same holds for $I_1$ by integrating along a fixed horizontal period path avoiding the integers. Thus $f_{\mathrm{flat}}(\tau)-\tau$ is single-valued in $q$ and meromorphic at $q=0$, provided $I_1\not\equiv0$, as we verify below.

\begin{lemma}[Pole at the cusp]\label{lem:cusp_period_extension}
Suppose that $B(0)=B_k^0$ for some $0\leq k\leq n$. If $k=0$, then $f_{\mathrm{flat}}(\tau)-\tau$ extends holomorphically to $q=0$. If $k\geq1$, then
\begin{equation}\label{eqn:cusp_local_degree}
    f_{\mathrm{flat}}(\tau)-\tau
    =iAq^{-k}(1+O(q)),\qquad A\in\mathbb R\setminus\{0\}.
\end{equation}
\end{lemma}
\begin{proof}
Write
\[
    P(X,q)=\widehat{\Phi}_n(X;B(q),q),\qquad
    F(X)=4(X-e_1)(X-e_2)(X-e_3).
\]

\emph{Step 1. The vanishing order of the first period.} Put
\[
    m=\frac{e_2+e_3}{2},\qquad \delta=\frac{e_3-e_2}{2}.
\]
Since the modular lambda function $(e_3-e_2)/(e_1-e_2)$ is a local coordinate at the cusp, so is $\delta$. Write
\[
    P(m+\delta u,q)=\delta^r H(u)+O(\delta^{r+1}),\qquad H\not\equiv0.
\]
By Taylor expansion and Lemma~\ref{lem:lame_nodal_limit},
\[
    d:=\deg H\leq r\leq k,
\]
since the coefficient of $u^j$ is divisible by $\delta^j$ and that of $u^k$ has vanishing order exactly $k$.

Under this rescaling,
\[
    (u')^2=4(u^2-1)(m+\delta u-e_1)
    \longrightarrow4\pi^2(1-u^2).
\]
Comparing the highest powers of $u$ in the leading term of the spectral identity $Q_n(B(q),\tau)=0$ gives
\[
    B(0)=\pi^2\left(\frac{n(n+1)}3-d^2\right)=B_d^0.
\]
Hence $d=r=k$.

To check the nonvanishing of the leading coefficients, it suffices to consider rectangular tori. For $\tau=iy$, we have $e_2<e_3<e_1$ and $P(X,q)$ has real coefficients. Since $P(\wp(z),q)=v(z)^2$, every zero of $P$ away from the roots of $F$ has even multiplicity. Thus $P$ has constant sign on each of the intervals $(e_2,e_3)$ and $(e_3,e_1)$.

Integrating along the horizontal period through $\tau/2$ gives
\[
    I_1=2\int_{e_2}^{e_3}\frac{P(X,q)}{\sqrt{F(X)}}\,dX
    =\int_{-1}^1\frac{P(m+\delta u,q)}
    {\sqrt{(e_1-m-\delta u)(1-u^2)}}\,du.
\]
Consequently,
\[
    \lim_{q\to0}\frac{I_1}{\delta^k}
    =\frac1\pi\int_{-1}^1\frac{H(u)}{\sqrt{1-u^2}}\,du\neq0,
\]
since $H$ inherits the constant-sign property and is not identically zero. Therefore,
\[
    I_1=C_1q^k(1+O(q)),\qquad C_1\in\mathbb R\setminus\{0\}.
\]

\emph{Step 2. Nonvanishing of the numerator.} For $k=0$, the conclusion follows from Step~1 and \eqref{eqn:cusp_residue_identity}.

Suppose $k\geq1$. Then $\tau I_1\to0$ along the imaginary axis. Integrating along the vertical period through $1/2$ gives
\[
    I_2=2i\int_{e_3}^{e_1}\frac{P(X,q)}{\sqrt{-F(X)}}\,dX.
\]
Choose a closed subinterval of $(-\pi^2/3,2\pi^2/3)$ on which $P(X,0)$ does not vanish. The integral over this subinterval is bounded away from zero for sufficiently small positive $q$. By the constant-sign observation in Step~1, there is no cancellation. Hence
\[
    I_2-\tau I_1=C_2+O(q),\qquad C_2\in i\mathbb R\setminus\{0\}.
\]
Substitution into \eqref{eqn:cusp_period_map} completes the proof.
\end{proof}

\subsection{Flat triangles and the branchwise cusp limits}\label{subsec:branch_cusp_limits}

Since $f_{\mathrm{flat}}(\tau)$ is real on the Lin--Wang curves, we have
\[
    |f_{\mathrm{flat}}(\tau)-\tau|\geq{\rm Im}\,\tau.
\]
Thus the spectral branch with $k=0$ contributes no Lin--Wang end at $\infty$ by Lemma~\ref{lem:cusp_period_extension}.

Fix a spectral branch with $k\geq1$. To determine the corresponding attachments, we follow the flat triangle as $\tau$ moves horizontally between the two rectangular edges of $\mathcal F_0$. Away from the Lin--Wang curves, the angles are no longer necessarily integral.

\begin{definition}[Balanced flat triangles]\label{def:balanced_flat_triangle}
A flat triangle is an oriented closed disk with three labelled boundary vertices, geodesic sides and a flat metric away from the vertices and possible simple poles of the developing map. At a pole on an open side, the two rays lie on the same line \cite[Definition~1.1]{EGMP22}.

We use the terminology of Definition~\ref{def:balanced_spherical_triangle}. In our setting, $\theta_1+\theta_2+\theta_3=2n+1$, so the balance condition becomes
\[
    \max_i\theta_i\leq n+\tfrac12.
\]
The triangle is called \emph{marginal} when equality holds.
\end{definition}

In the double, the involution interchanging the two copies reverses each side. We call its fixed point on the open side the \emph{midpoint}. The three midpoints represent the nonzero half-periods of $E_\tau$, even when they are poles. As in \S\ref{sec:attachments}, we label the vertex opposite the side with midpoint $p_i$ by $P_i$.

\phantomsection\label{lem:egmp_labelled_flat_tori}
By \cite[\S8]{EGMP22}, doubling identifies the space of labelled balanced flat triangles with $\mathbf H_n$ away from the cusps, after identifying each marginal triangle with its conjugate. In particular, the strictly balanced triangle is unique and varies continuously with the labelled flat torus.

On the chosen Lin--Wang end, the developed vertices are collinear and the attachment rule \eqref{eqn:attachment_angles} gives
\begin{equation}\label{eqn:cusp_fixed_angles}
    (\theta_1,\theta_2,\theta_3)=(n-a,n-b,n-c).
\end{equation}
In particular, the triangle is strictly balanced. To follow this triangle away from the Lin--Wang curve, we first determine where marginality occurs.

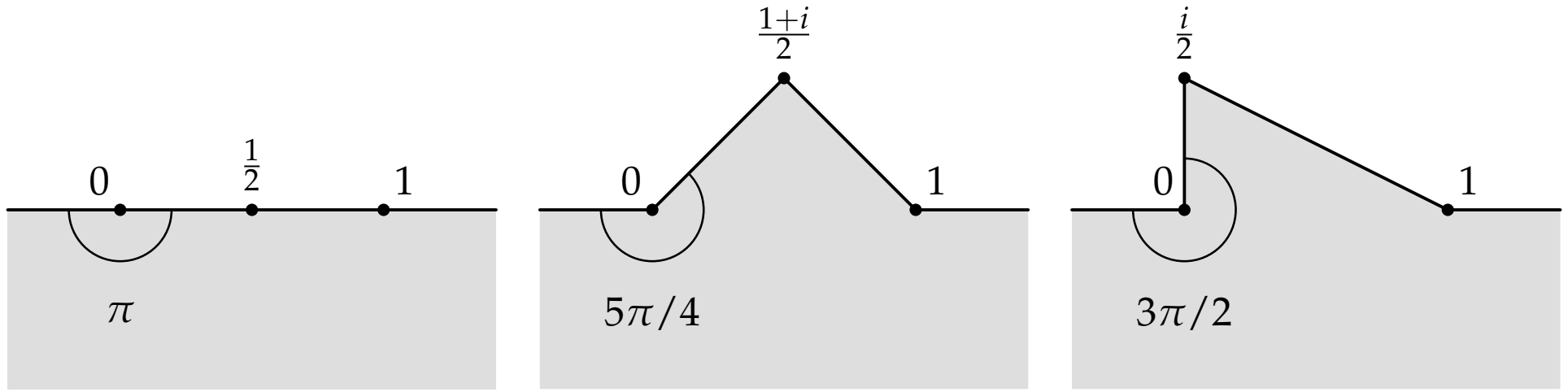
\begin{figure}[htbp]
\centering
\newcommand{\flatpanel}[7]{%
    \begin{scope}[shift={(#1,0)}]
        \coordinate (O) at (0,0);
        \coordinate (M) at (#2,#3);
        \coordinate (I) at (1,0);

        \fill[black!13]
            (-.427,-.68) -- (-.427,0)
            -- (O) -- (M) -- (I)
            -- (1.427,0) -- (1.427,-.68) -- cycle;
        \draw[line width=.77pt]
            (-.427,0) -- (O) -- (M) -- (I) -- (1.427,0);

        \draw[line width=.52pt]
            (-.195,0)
            arc[start angle=180,end angle=#4,radius=.195];

        \foreach \v in {O,M,I}
            \fill (\v) circle[radius=1.52pt];

        \node[above left,inner sep=2.45pt,yshift=1.1pt]
            at (O) {$0$};
        \node[above right,inner sep=2.45pt,yshift=1.1pt]
            at (I) {$1$};
        \node[above,inner sep=4.55pt]
            at (M) {$#5$};

        \node at (0,-.39) {$#6$};
        \node at (.5,-.916) {#7};
    \end{scope}%
}
\resizebox{\linewidth}{!}{%
\begin{tikzpicture}[
    x=65pt,y=65pt,font=\small,
    line cap=round,line join=round]
    \flatpanel{0}{.5}{0}{360}
        {\tfrac12}{\pi}{(a) Strictly balanced}
    \flatpanel{2.02}{.5}{.5}{405}
        {\tfrac{1+i}{2}}{5\pi/4}{(b) Strictly balanced}
    \flatpanel{4.04}{0}{.5}{450}
        {\tfrac i2}{3\pi/2}{(c) Marginal}
\end{tikzpicture}%
}
\caption{Three flat triangles for $n=1$. The shaded regions
represent the developed triangles. The vertices are collinear
in (a), while the triangle is marginal in (c).}
\label{fig:balanced_flat_triangles}
\end{figure}

\phantomsection\label{rem:labelled_flat_conjugation}
Since conjugation reverses the cyclic order of the labels, the triangle is marginal precisely when the labelled flat torus is equivalent to its conjugate. Equivalently, there is an antiholomorphic automorphism $\jmath$ of $E_\tau$ satisfying
\[
    \jmath(p_i)=p_i\quad(i=0,1,2,3),\qquad
    \jmath^*df_{\mathrm{flat}}=\mu\,\overline{df_{\mathrm{flat}}},
    \quad\mu\in\mathbb C^\times.
\]

We now locate the marginal triangles on the chosen spectral branch.

\begin{lemma}[The marginal triangles]\label{lem:cusp_marginal_triangles}
For $0\leq x\leq1$ and $y>Y$, the flat triangle corresponding to $\tau=x+iy$ is marginal precisely on the two rectangular edges $x=0,1$.
\end{lemma}
\begin{proof}
If the triangle is marginal, the antiholomorphic automorphism $\jmath$ lifts to
\[
    z\longmapsto\lambda\bar z,\qquad \lambda\overline{\Lambda_\tau}=\Lambda_\tau.
\]
Comparison of covolumes gives $|\lambda|=1$. Since the only shortest lattice vectors are $1,-1$ for $y>1$, we have $\lambda\in\{1,-1\}$. As $\jmath$ fixes $p_2=\tau/2$,
\[
    \lambda\bar\tau\equiv\tau\pmod{2\Lambda_\tau}
    \quad\Longrightarrow\quad
    2x=\tau+\bar\tau\in2\Lambda_\tau\cap\mathbb R=2\mathbb Z.
\]

Conversely, suppose that $x=0$ or $x=1$. By the rectangular argument in \S\ref{subsec:cusp_angle_coordinates}, the corresponding spectral root is real. Thus conjugation preserves the unique common eigenline and hence the flat differential up to scale. By the normalization $f_{\mathrm{flat}}(0)=0$, $f_{\mathrm{flat}}(1)=1$, we obtain
\[
    f_{\mathrm{flat}}(\bar z)=\overline{f_{\mathrm{flat}}(z)}.
\]
Since conjugation also fixes all three nonzero half-periods, the triangle is marginal.
\end{proof}

\phantomsection\label{rem:egmp_period_coordinate}
In the open strip
\[
    0<{\rm Re}\,\tau<1,\qquad {\rm Im}\,\tau>Y,
\]
the triangle is strictly balanced by Lemma~\ref{lem:cusp_marginal_triangles}. Thus the cut is unique and varies continuously with the modulus. The homology classes of its sides are consequently constant. As in Lemma~\ref{lem:boundary_period_coordinate}, we may therefore lift the triangle to the universal cover of the torus with
\[
    P_3\longmapsto0,\qquad P_2\longmapsto1,\qquad P_1\longmapsto\tau.
\]
On the rectangular edges we take the limiting cut from the interior.

\begin{lemma}[The starting angles]\label{lem:cusp_rectangular_angles}
On the two rectangular edges we have
\[
    {\rm Re}\,f_{\mathrm{flat}}(iy)=0,\qquad
    {\rm Re}\,f_{\mathrm{flat}}(1+iy)=1,
\]
\[
    \theta_3(iy)=\theta_2(1+iy)=n+\frac12.
\]
\end{lemma}
\begin{proof}
For $\tau=x+iy$, $x=0,1$, the conjugation identity in the proof of Lemma~\ref{lem:cusp_marginal_triangles} and the period relations give
\[
    \overline{f_{\mathrm{flat}}(\tau)}
    =f_{\mathrm{flat}}(2x-\tau)
    =2x-f_{\mathrm{flat}}(\tau).
\]
Thus ${\rm Re}\,f_{\mathrm{flat}}(\tau)=x$.

By Lemma~\ref{lem:cusp_marginal_triangles}, one angle is $(n+\frac12)\pi$, so the two incident sides are perpendicular. Among the developed vertices $0,1,f_{\mathrm{flat}}(\tau)$, the perpendicular sides meet at $P_3$ when $x=0$ (Figure~\ref{fig:balanced_flat_triangles}(c)) and at $P_2$ when $x=1$, giving the desired angles.
\end{proof}

\smallskip
\emph{The change of argument.} Fix $y$ sufficiently large and write $\tau=x+iy$. After rescaling, the developed vertices $P_3,P_2,P_1$ are respectively
\[
    0,\quad w(\tau),\quad 1,\qquad
    w(\tau)=\frac{1}{f_{\mathrm{flat}}(\tau)}=\frac{K_1(\tau)}{K_2(\tau)}.
\]
By \eqref{eqn:cusp_local_degree} and logarithmic differentiation, we have uniformly for $0\leq x\leq1$ as $y\to\infty$,
\begin{equation}\label{eqn:cusp_argument_change}
    \frac{\partial}{\partial x}\arg w(x+iy)=k\pi+o(1).
\end{equation}

Write $\Delta$ for the change along a horizontal segment, taking continuous arguments. The cyclic order $P_3,P_2,P_1$ gives
\begin{equation}\label{eqn:cusp_angle_changes}
    \pi\Delta\theta_3=-\Delta\arg w,\qquad
    \pi\Delta\theta_1=\Delta\arg(1-w).
\end{equation}
Indeed, the side directions determine the angles modulo $\pi$, and continuity fixes the integer multiples of $\pi$.
For a geometric interpretation of the following proposition, see Remark~\ref{rem:half_turns}.

\begin{proposition}[Local degree and attachment numbers]\label{prop:cusp_attachment_identification}
For either end of the attachment $(a,b,c)$ at $\infty$, the pole order in Lemma~\ref{lem:cusp_period_extension} satisfies
\[
    k=b+c+1=n-a.
\]
\end{proposition}
\begin{proof}
Write $\tau=x+iy$, $0<x<1$. Since $w\to0$ uniformly, \eqref{eqn:cusp_angle_changes} gives $\Delta\theta_1=o(1)$. By \eqref{eqn:cusp_argument_change}, the angle sum and Lemma~\ref{lem:cusp_rectangular_angles}, we obtain on the chosen end
\begin{equation}\label{eqn:cusp_angle_limits}
\begin{aligned}
    c+\tfrac12&=\theta_3(iy)-\theta_3(\tau)=kx+o(1),\\
    b+\tfrac12&=\theta_2(1+iy)-\theta_2(\tau)=k(1-x)+o(1).
\end{aligned}
\end{equation}
Adding two equations gives $k=b+c+1=n-a$.
\end{proof}

Combining this with Lemmas~6.2--6.3, we obtain the correspondence announced at the beginning of this section,
\[
    b+c+1=-\operatorname{ord}_{q=0}\bigl(f_{\mathrm{flat}}(\tau)-\tau\bigr)
    =\operatorname{ord}_{X=-\pi^2/3}\widehat{\Phi}_n(X;B(0),0).
\]
The branchwise cusp limits now follow immediately from (6.10).

\begin{theorem}[Branchwise cusp limits]\label{thm:marked_boundary_cusp_limits}
Fix an attachment $(a,b,c)\in\mathcal A_n$. At each cusp, the two incident Lin--Wang curves have the same horizontal limit, given by
\[
\begin{aligned}
    \lim_{\tau\to\infty}{\rm Re}\,\tau
    &=\frac{2c+1}{2(b+c+1)},\\[5pt]
    \lim_{\tau\to0}{\rm Re}\left(1-\frac1\tau\right)
    &=\frac{2a+1}{2(c+a+1)},\\[5pt]
    \lim_{\tau\to1}{\rm Re}\left(\frac1{1-\tau}\right)
    &=\frac{2b+1}{2(a+b+1)}.
\end{aligned}
\]
\end{theorem}
\begin{proof}
The first limit follows from \eqref{eqn:cusp_angle_limits} and Proposition~\ref{prop:cusp_attachment_identification}. The other two follow by the M\"obius transformation $\tau\mapsto1-1/\tau$, which cyclically permutes the attachment numbers $(a,b,c)\mapsto(b,c,a)$.
\end{proof}

\smallskip
\begin{remark}[Half turns and attached numbers] \label{rem:half_turns}
We explain geometrically the formula $k=b+c+1$ stated in Proposition~\ref{prop:cusp_attachment_identification}.

Figures~\ref{fig:flat_attachment_transfer_I} and~\ref{fig:flat_attachment_transfer_II} illustrate two successive half-turns of the developed vertex $P_2$ around $P_3$ through the lower and upper half-planes, respectively. The two rays with the same label form a single side.

\begin{figure}[ht]
\centering
\begin{tikzpicture}[x=.86cm,y=.86cm,font=\small,line cap=round,line join=round,
    dot/.style={circle,fill=black,inner sep=1.17pt},
    side/.style={line width=1.08pt},
    glue/.style={densely dotted,line width=.6pt},
    turn/.style={-{Stealth[length=4.5pt,width=4.1pt]},black!85,line width=.7pt}]
  \definecolor{blueH}{HTML}{235F91}
  \definecolor{redH}{HTML}{A83B29}
  \foreach \i/\X/\leftlen/\gap in {0/0/1.64/.74,1/5.70/1.13/.625,2/11.40/1.25/.74}{
    \begin{scope}[shift={(\X+\leftlen,0)}]
      \pgfmathsetmacro{\bx}{.82*(\i-1)}
      \pgfmathsetmacro{\by}{\i==1 ? -.82 : 0}
      \pgfmathsetmacro{\rt}{4.14-\leftlen}
      \coordinate (A) at (1.64,0);
      \coordinate (B) at (\bx,\by);
      \coordinate (C) at (0,0);

      \fill[blueH!11] (-\leftlen,.74) rectangle (\rt,1.46);
      \draw[blueH,line width=.76pt] (-\leftlen,.74)--(\rt,.74);

      \pgfmathsetmacro{\yl}{\by*(1.64+\leftlen)/(1.64-\bx)-\gap}
      \pgfmathsetmacro{\yr}{\by*(1.64-\rt)/(1.64-\bx)-\gap}
      \fill[redH!11] (-\leftlen,\yl)--(\rt,\yr)--(\rt,-2.34)--(-\leftlen,-2.34)--cycle;
      \draw[redH,line width=.76pt] (-\leftlen,\yl)--(\rt,\yr);

      \ifcase\i
        \draw[side] (\bx,-.74)--(0,-.74);
        \draw[side,blueH] (0,.74)--(1.64,.74) (0,-.74)--(1.64,-.74);
        \foreach \pos in {.48,.82,1.16}
          \draw[glue,blueH!78] (\pos,.72)--(\pos,-.72);
        \node[dot] at (0,-.74) {};
        \foreach \pos/\idx in {-.82/2,0/3,1.64/1}
          \node at (\pos,-.395) {$P_{\idx}$};
        \node at (-.41,-1.10) {$a$};
        \node[blueH] at (.82,1.06) {$b\!+\!1$};
      \or
        \fill[black!22] (C)--(B)--(A)--cycle;
        \draw[side,blueH] (0,.74)--(1.64,.74) (C)--(A);
        \draw[side,redH] (B)--(A) (\bx,\by-\gap)--(1.64,-\gap);
        \draw[side] (C)--(B);
        \foreach \pos in {.44,.82,1.20}
          \draw[glue,blueH!78] (\pos,.72)--(\pos,.02);
        \foreach \pos in {.27,.50,.73}
          \draw[glue,redH!78] ($(B)!\pos!(A)+(0,-.015)$)--++(0,-\gap+.03);
        \foreach \pointname in {A,B,C}
          \node[dot] at (\pointname) {};
        \node at (1.98,.08) {$P_1$};
        \node at (-.16,.33) {$P_3$};
        \node at (-.185,-1.112) {$P_2$};
        \node at (-.282,-.396) {$a$};
      \or
        \draw[side] (0,.74)--(\bx,.74);
        \draw[side,redH] (\bx,.74)--(1.64,.74) (\bx,-.74)--(1.64,-.74);
        \foreach \pos in {1.115,1.345}
          \draw[glue,redH!78] (\pos,.72)--(\pos,-.72);
        \node[dot] at (\bx,.74) {};
        \node at (-.03,.36) {$P_3$};
        \node at (.72,.36) {$P_2$};
        \node at (1.75,.36) {$P_1$};
        \node at (.41,1.06) {$a$};
        \node[redH] at (1.23,-1.10) {$c$};
      \fi

      \ifnum\i>0
        \node[blueH] at (-.5*\leftlen,1.06) {$b$};
        \node[blueH] at ({.5*(1.64+\rt)},1.06) {$b$};
      \fi
      \ifnum\i<2
        \node[redH] at ({.5*(\bx-\leftlen)},{.5*(\yl+\by-\gap)-.36}) {$c\!-\!1$};
        \node[redH] at ({.5*(\rt+1.64)},{.5*(\yr-\gap)-.36}) {$c\!-\!1$};
      \fi
      \foreach \coord in {(0,.74),(1.64,.74),(\bx,\by-\gap),(1.64,-\gap)}
        \node[dot] at \coord {};
    \end{scope}
  }

  \node at (2.07,-2.735) {$(0,0,\pi)$};
  \node at (7.77,-2.735) {$(\alpha_1,\alpha_2,\alpha_3)$};
  \node at (13.47,-2.735) {$(0,\pi,0)$};

  \draw[turn] (5.47,-.51) arc[start angle=-65,end angle=-155,radius=.89];
  \draw[turn] (10.07,-.51) arc[start angle=-115,end angle=-25,radius=.89];
\end{tikzpicture}
\caption{The dotted lines indicate the gluing. The triples give the angles of the grey triangle and their limits in the order $P_1,P_2,P_3$.}
\label{fig:flat_attachment_transfer_I}
\end{figure}
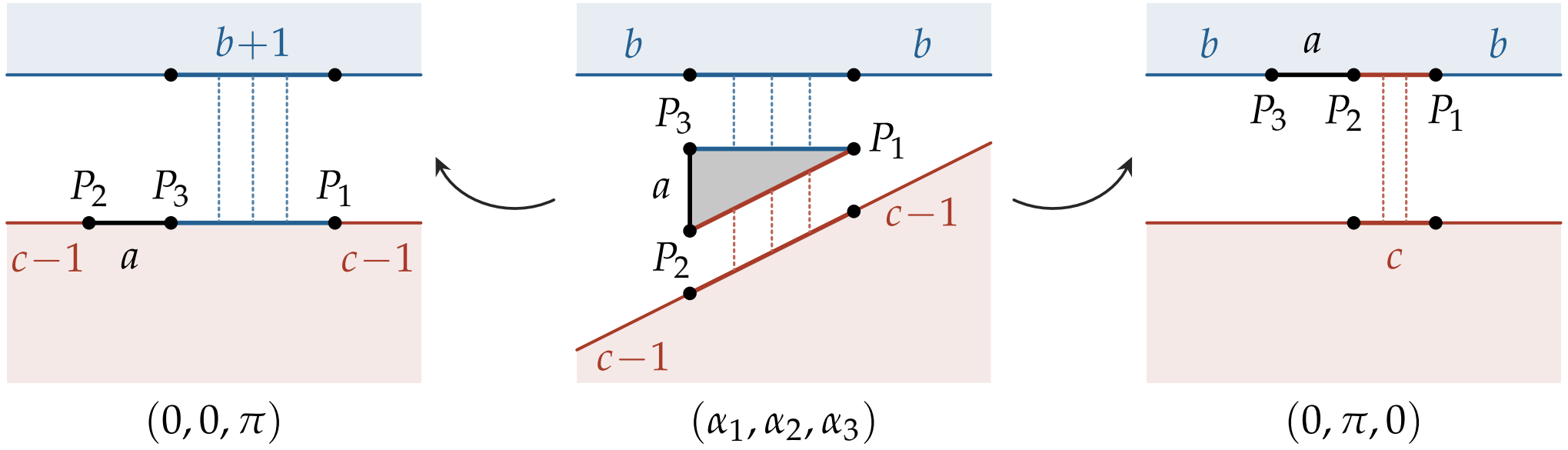

\begin{center}
\begin{minipage}{\linewidth}
\centering
\begin{tikzpicture}[x=.78cm,y=.78cm,font=\small,
    line cap=round,line join=round,
    side/.style={line width=1.08pt},
    glue/.style={densely dotted,black!48,line width=.6pt},
    turn/.style={-{Stealth[length=4.5pt,width=4.1pt]},black!85,line width=.7pt}]
  \definecolor{blueH}{HTML}{235F91}
  \definecolor{redH}{HTML}{A83B29}
  \foreach \i/\X/\L/\R in {0/0/1.25/2.89,1/5.70/1.13/2.77,2/11.40/.82/3.28}{
    \begin{scope}[shift={(\X,0)}]
      \fill[blueH!11] (0,.74) rectangle (4.14,2.30);
      \fill[redH!11] (0,-.74) rectangle (4.14,-1.50);
      \draw[blueH,line width=.76pt] (0,.74)--(\L,.74) (\R,.74)--(4.14,.74);
      \draw[redH,line width=.76pt] (0,-.74)--(4.14,-.74);
      \foreach \t in {.18,.49}{
        \draw[glue] ({\t*\L},.72)--++(0,-1.44);
        \draw[glue] ({4.14-\t*(4.14-\R)},.72)--++(0,-1.44);
      }
      \ifnum\i<2
        \draw[side,redH] (\L,-.74)--(\R,-.74);
        \node[redH] at ({.5*\L},-1.11) {$b$};
        \node[redH] at ({.5*(4.14+\R)},-1.11) {$b$};
      \fi
      \ifcase\i
        \draw[side] (\L,.74)--(2.07,.74);
        \draw[side,blueH] (2.07,.74)--(\R,.74);
        \fill (2.07,.74) circle[radius=1.655pt];
        \foreach \x/\j in {1.25/3,2.07/2,2.89/1}
          \node at (\x,.36) {$P_{\j}$};
        \node at (1.61,1.11) {$a$};
        \node[blueH] at (2.52,1.11) {$c$};
        \node at (2.07,-1.895) {$(0,\pi,0)$};
      \or
        \fill[black!22] (\L,.74)--(\L,1.56)--(\R,.74)--cycle;
        \draw[side] (\L,.74)--(\L,1.56);
        \draw[side,blueH] (\L,1.56)--(\R,.74);
        \fill (\L,1.56) circle[radius=1.655pt];
        \node at (\L,1.97) {$P_2$};
        \node at (1.19,.36) {$P_3$};
        \node at (2.71,.36) {$P_1$};
        \node at (.84,1.15) {$a$};
        \node[blueH] at (1.90,1.49) {$c$};
        \node at (2.07,-1.895) {$(\alpha_1,\alpha_2,\alpha_3)$};
      \or
        \draw[side,blueH] (\L,.74)--(\R,.74);
        \draw[side] (\L,-.74)--(1.64,-.74);
        \draw[side,redH] (1.64,-.74)--(\R,-.74);
        \fill (1.64,-.74) circle[radius=1.655pt];
        \foreach \x/\j in {.82/2,1.64/3,3.28/1}
          \node at (\x,-.36) {$P_{\j}$};
        \node at (1.23,-1.11) {$a$};
        \node[redH] at (2.46,-1.11) {$b\!-\!1$};
        \foreach \x in {.53,3.61}
          \node[blueH] at (\x,1.11) {$c\!+\!1$};
        \node at (2.07,-1.895) {$(0,0,\pi)$};
      \fi
      \foreach \x in {\L,\R}
        \foreach \y in {-.74,.74}
          \fill (\x,\y) circle[radius=1.655pt];
    \end{scope}
  }
  \draw[turn] (5.47,-.51) arc[start angle=-65,end angle=-155,radius=.89];
  \draw[turn] (10.07,-.51) arc[start angle=-115,end angle=-25,radius=.89];
  \pgfresetboundingbox
  \path[use as bounding box] (-.15,-2.33) rectangle (15.69,2.38);
\end{tikzpicture}

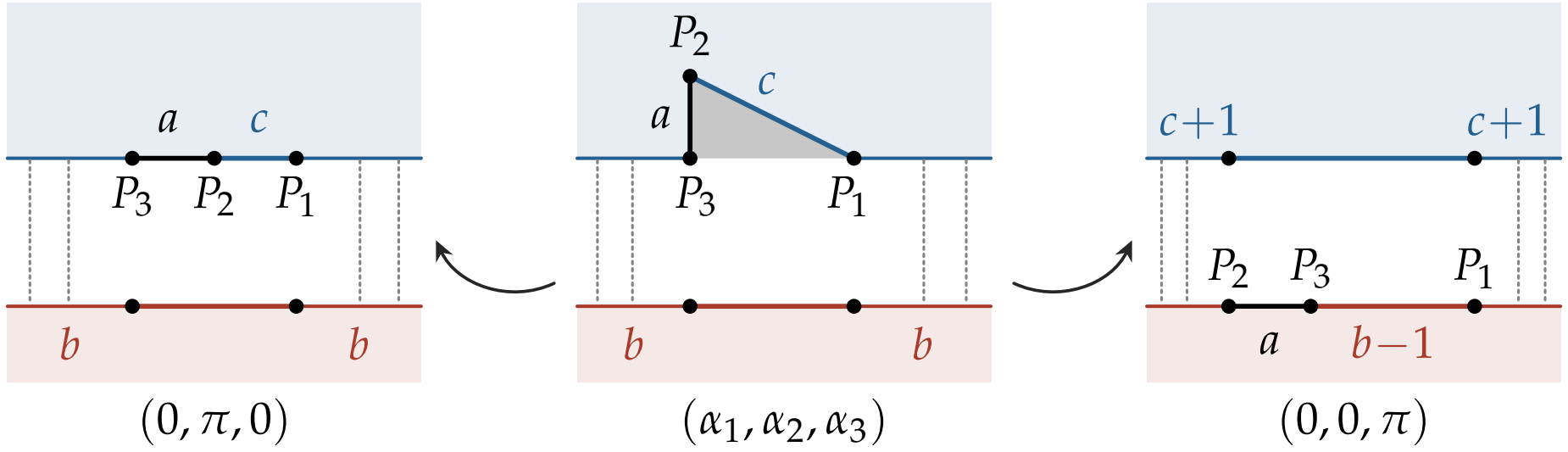
\captionof{figure}{A half-turn of $P_2$ around $P_3$ through the upper half-plane. In the middle panel, gluing along the dotted lines gives the exterior of the grey triangle. The attachment numbers include the displayed half-plane. The angle triples are as in Figure~\ref{fig:flat_attachment_transfer_I}.}\label{fig:flat_attachment_transfer_II}
\end{minipage}
\end{center}

The first half-turn ends and the second begins with the attachment $(a,b,c)$. Let $\alpha_i$ be the angle of the grey triangle at $P_i$. In Figure~\ref{fig:flat_attachment_transfer_I}, the two coloured half-planes are attached to the grey triangle. In Figure~\ref{fig:flat_attachment_transfer_II}, they form its exterior. Including the additional attachments $(a,b,c-1)$ and $(a,b-1,c)$, respectively, we obtain
\[
\begin{aligned}
   \text{Figure~\ref{fig:flat_attachment_transfer_I}:}\quad
   \pi(\theta_1,\theta_2,\theta_3)
   &=\pi(b+c+1,a+c,a+b+1)+(\alpha_1,\alpha_2,\alpha_3),\\[5pt]
   \text{Figure~\ref{fig:flat_attachment_transfer_II}:}\quad
   \pi(\theta_1,\theta_2,\theta_3)
   &=\pi(b+c+1,a+c+2,a+b+1)-(\alpha_1,\alpha_2,\alpha_3).
\end{aligned}
\]

Taking the limits indicated in the figures, we see that each half-turn increases $\theta_2$ by one and decreases $\theta_3$ by one. Since $\theta_2=n-b$ and $\theta_3=n-c$ at each crossing, the attachment changes by
\[
   (a,b,c)\longmapsto(a,b-1,c+1).
\]

Moreover, since $|w|<1$ near the cusp, (5.3) identifies negative and positive real values of $w$ with $\mathrm{LW}^{\infty0}$ and $\mathrm{LW}^{1\infty}$, respectively. Thus the superscripts alternate under successive half-turns.

For example, when $a=n-3$, the following diagram illustrates the two possible alternating sequences.
\[
\setlength{\arraycolsep}{2pt}
\begin{array}{@{}ccccccccc@{}}
\{x=0\}
&\to&
\mathrm{LW}^{\infty0}_{(a,2,0)}
&\xrightarrow{\text{Fig.~\ref{fig:flat_attachment_transfer_I}}}&
\mathrm{LW}^{1\infty}_{(a,1,1)}
&\xrightarrow{\text{Fig.~\ref{fig:flat_attachment_transfer_II}}}&
\mathrm{LW}^{\infty0}_{(a,0,2)}
&\to&
\{x=1\}
\\[12pt]
\{x=0\}
&\to&
\mathrm{LW}^{1\infty}_{(a,2,0)}
&\xrightarrow{\text{Fig.~\ref{fig:flat_attachment_transfer_II}}}&
\mathrm{LW}^{\infty0}_{(a,1,1)}
&\xrightarrow{\text{Fig.~\ref{fig:flat_attachment_transfer_I}}}&
\mathrm{LW}^{1\infty}_{(a,0,2)}
&\to&
\{x=1\}
\\[10pt]
\theta_3=n+\tfrac12
&&\theta_3=n
&&\theta_3=\theta_2=n-1
&&\theta_2=n
&&\theta_2=n+\tfrac12
\end{array}
\]
More generally, it takes exactly $b+c$ half-turns to pass from $(a,b+c,0)$ to $(a,0,b+c)$. By Lemma~6.6, the two quarter-turns at the marginal triangles together contribute one more half-turn in the limit as $y\to\infty$, giving $b+c+1$ half-turns in total.
\end{remark}

\subsection{The maximum number of solutions on a fixed torus}\label{subsec:maximal_solution_count}

For $\tau\in\mathcal F_0$, let $N_n(\tau)$ count the distinct accessory parameters $B$ for which the Lam\'e equation has unitary monodromy. By the classification of attachments and Theorem~\ref{thm:branchwise_global_injectivity},
\[
    N_n(\tau)=\#\{(a,b,c)\in\mathcal A_n:\tau\in\Omega_{(a,b,c)}\},\qquad M_n=\max_{\tau\in\mathcal F_0}N_n(\tau).
\]
Thus $N_n(\tau)$ counts the moduli triangles containing $\tau$. In Figures~\ref{fig:lame_overlap_even_odd} and~\ref{fig:lame_solution_multiplicity}, the dots lie on the symmetry line ${\rm Re}\,\tau=1/2$.

\emph{Counting at the dot.} In each panel, the moduli triangles containing the dot have labels
\[
    (n-2,1,0),\qquad (n-2,0,1),\qquad (n-1-2b,b,b),
\]
where $1\leq b\leq\lfloor(n-1)/2\rfloor$. Counting these labels gives $2+\lfloor(n-1)/2\rfloor$ solution families, precisely the maximum proposed in Conjecture~\ref{conj:maximal_solution_count}.

\enlargethispage{\baselineskip}
\par\smallskip\noindent\begin{minipage}{\linewidth}
\centering
\includegraphics[width=.97\linewidth]{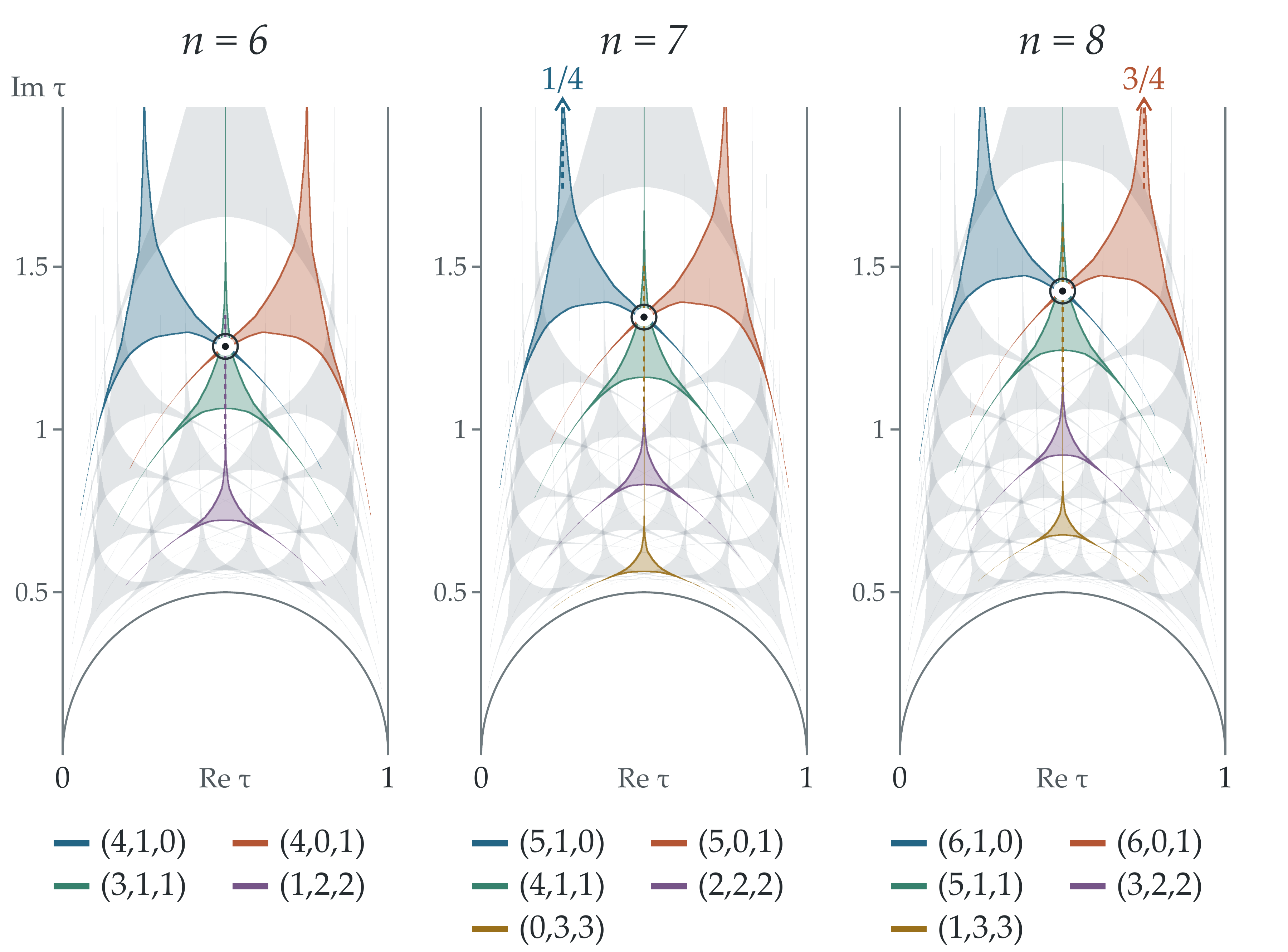}
\captionof{figure}{Sampled attachment regions for $n=6,7,8$ in the
fundamental domain for $\Gamma_0(2)$. Each key lists the attachments
through the dot. A dotted stroke locates the narrowest sampled branch.
The arrows in the last two panels mark horizontal cusp limits,
as in Figure~\ref{fig:lame_overlap_even_odd}.}
\label{fig:lame_solution_multiplicity}
\end{minipage}\par\smallskip

\begin{example}[The equianharmonic torus]\label{ex:equianharmonic_count}
At $\rho=(1+i\sqrt3)/2$, we propose that, up to cyclic permutation, the regions containing $\rho$ have precisely the labels $(a,b,b)$ with $0\leq a\leq b$ and $a+2b=n-1$.

Each such label gives three distinct cyclic permutations, except for $(k,k,k)$. Thus for $n\geq2$ we predict
\[
   N_n(\rho)=
   \begin{cases}
      3\left\lfloor\tfrac{k+1}{2}\right\rfloor,
      & n=3k,\ 3k+2,\\[4pt]
      1+3\left\lfloor\tfrac{k}{2}\right\rfloor,
      & n=3k+1.
   \end{cases}
\]
The predicted count reaches the maximum $2+\lfloor(n-1)/2\rfloor$ in Conjecture~\ref{conj:maximal_solution_count} exactly when $n\equiv3\pmod6$.
\end{example}


\begin{thebibliography}{99}

\bibitem{CLW15}
C.-L.~Chai, C.-S.~Lin, and C.-L.~Wang,
\emph{Mean field equations, hyperelliptic curves and modular forms: I},
Camb. J. Math. \textbf{3} (2015), no.~1--2, 127--274.
\href{https://doi.org/10.4310/CJM.2015.v3.n1.a3}{doi:10.4310/CJM.2015.v3.n1.a3}.

\bibitem{CL15}
C.-C.~Chen and C.-S.~Lin,
\emph{Mean field equation of Liouville type with singular data:
Topological degree},
Comm. Pure Appl. Math. \textbf{68} (2015), no.~6, 887--947.
\href{https://doi.org/10.1002/cpa.21532}{doi:10.1002/cpa.21532}.

\bibitem{CL26}
Z.~Chen and C.-S.~Lin,
\emph{Structure of critical points of multiple Green functions on flat torus and applications},
\href{https://arxiv.org/abs/2610.07830}{arXiv:2610.07830} (2026).

\bibitem{CWW25}
Y.-C.~Chou, C.-L.~Wang, and P.-S.~Wu,
\emph{Characterization and enumeration on Lam\'e equations with finite monodromy},
Trans. Amer. Math. Soc. \textbf{378} (2025), no.~8, 5279--5304.
\href{https://doi.org/10.1090/tran/9195}{doi:10.1090/tran/9195}.

\bibitem{CWW26}
Y.-C.~Chou, C.-L.~Wang, and P.-S.~Wu,
\emph{A theory of generalized Lam\'e curves},
\href{https://arxiv.org/abs/2604.21880v3}{arXiv:2604.21880v3} (2026).

\bibitem{EGMP22}
A.~Eremenko, A.~Gabrielov, G.~Mondello, and D.~Panov,
\emph{Moduli spaces for Lam\'e functions and Abelian differentials of the second kind},
Commun. Contemp. Math. \textbf{24} (2022), no.~2, Paper No.~2150028, 68~pp.
\href{https://doi.org/10.1142/S0219199721500280}{doi:10.1142/S0219199721500280}.

\bibitem{EMP23}
A.~Eremenko, G.~Mondello, and D.~Panov,
\emph{Moduli of spherical tori with one conical point},
Geom. Topol. \textbf{27} (2023), no.~9, 3619--3698.
\href{https://doi.org/10.2140/gt.2023.27.3619}{doi:10.2140/gt.2023.27.3619}.

\bibitem{Goldman84}
W.~M.~Goldman,
\emph{The symplectic nature of fundamental groups of surfaces},
Adv. Math. \textbf{54} (1984), no.~2, 200--225.
\href{https://doi.org/10.1016/0001-8708(84)90040-9}{doi:10.1016/0001-8708(84)90040-9}.

\bibitem{KZ22}
M.~Karpukhin and X.~Zhu,
\emph{Spherical conical metrics and harmonic maps to spheres},
Trans. Amer. Math. Soc. \textbf{375} (2022), no.~5, 3325--3350.
\href{https://doi.org/10.1090/tran/8578}{doi:10.1090/tran/8578}.

\bibitem{Kawai96}
S.~Kawai,
\emph{The symplectic nature of the space of projective connections on Riemann surfaces},
S\=urikaisekikenky\=usho K\=oky\=uroku \textbf{955} (1996), 16--27.
\href{https://www.kurims.kyoto-u.ac.jp/~kyodo/kokyuroku/contents/pdf/0955-3.pdf}{RIMS report}.

\bibitem{Kawai03}
S.~Kawai,
\emph{Isomonodromic deformation of Fuchsian projective connections on elliptic curves},
Nagoya Math. J. \textbf{171} (2003), 127--161.
\href{https://doi.org/10.1017/S002776300002554X}{doi:10.1017/S002776300002554X}.

\bibitem{Lin26}
C.-S.~Lin,
\emph{Spherical metrics with one singularity and odd integer angle on flat tori, I},
J. Differential Geom. \textbf{132} (2026), no.~2, 321--382.
\href{https://doi.org/10.4310/jdg/1767814855}{doi:10.4310/jdg/1767814855}.

\bibitem{LW10}
C.-S.~Lin and C.-L.~Wang,
\emph{Elliptic functions, Green functions and the mean field equations on tori},
Ann. of Math. (2) \textbf{172} (2010), no.~2, 911--954.
\href{https://doi.org/10.4007/annals.2010.172.911}{doi:10.4007/annals.2010.172.911}.

\bibitem{LW17}
C.-S.~Lin and C.-L.~Wang,
\emph{Mean field equations, hyperelliptic curves and modular forms: II, with an appendix by Y.-C.~Chou},
J. de l'\'Ecole Polytechnique -- Math\'ematiques {\bf 4} (2017), 557--593. 

\bibitem{LW20}
C.-S.~Lin and C.-L.~Wang,
\emph{Geometric quantities arising from bubbling analysis of mean field equations},
Comm. Anal. Geom. \textbf{28} (2020), no.~6, 1289--1313.
\href{https://doi.org/10.4310/CAG.2020.v28.n6.a2}{doi:10.4310/CAG.2020.v28.n6.a2}.

\bibitem{Tak03}
K.~Takemura,
\emph{The Heun equation and the Calogero--Moser--Sutherland system I:
the Bethe Ansatz method},
Comm. Math. Phys. \textbf{235} (2003), 467--494.
\href{https://doi.org/10.1007/s00220-002-0784-2}{doi:10.1007/s00220-002-0784-2}.

\bibitem{Wang21}
C.-L.~Wang,
\emph{Algebraic methods in periodic singular Liouville equations},
in ``Proceeding of the International Consortium of Chinese Mathematicians 2017'', International Press 2021, Boston, 51--101. 
\href{https://arxiv.org/abs/2604.22175}{arXiv:2604.22175}.

\bibitem{WW27}
E.~T.~Whittaker and G.~N.~Watson,
\emph{A Course of Modern Analysis},
4th ed., Cambridge University Press, Cambridge, 1927.

\bibitem{Wu22}
P.-S.~Wu,
\emph{A simple proof of Dahmen's conjectures},
\href{https://arxiv.org/abs/2211.03067}{arXiv:2211.03067} (2022).

\bibitem{OAI}
OpenAI, \emph{Monodromy and algebraic relations among periods}, OpenAI Math Release preprint, December 2026,
\href{https://github.com/openai/math/blob/main/preprints/Monodromy-and-algebraic-relations-among-periods-December-11-2026/paper.pdf}{available online}.

\end{thebibliography}
\end{document}